\documentclass{scrartcl}

\usepackage[backend=biber,style=numeric,url=false,giveninits=true,sorting=anyt]{biblatex}
\AtBeginBibliography{\sloppy}

\usepackage{amsmath,amssymb,amsthm}
\usepackage{mathtools,thmtools}

\usepackage[svgnames]{xcolor}
\usepackage{graphicx}
\usepackage{array}
\usepackage{tikz}
\usetikzlibrary{arrows.meta}
\usepackage[shortlabels]{enumitem}
\renewcommand{\textbf}[1]{\begingroup\bfseries\mathversion{bold}#1\endgroup}
\usepackage{float}
\usepackage{placeins}

\usepackage[colorlinks=true, linkcolor=black]{hyperref}

\numberwithin{equation}{section}

\declaretheorem[name=Theorem,within=section]{thm}
\declaretheorem[name=Lemma,numberlike=thm]{lemma}
\declaretheorem[name=Proposition,numberlike=thm]{proposition}
\declaretheorem[name=Corollary,numberlike=thm]{corollary}
\declaretheorem[name=Definition,numberlike=thm,style=definition]{dfn}
\declaretheorem[name=Question,numberlike=thm,style=remark]{question}

\declaretheorem[name=Example,numberlike=thm,style=remark]{example}
\declaretheorem[name=Remark,numberlike=thm,style=remark]{remark}

\allowdisplaybreaks

\title{Lin--Lu--Yau Curvature by Counting: Closed Formulas at Pairs of Vertices}
\date{\today}

\begin{document}

\author{V\'ictor Mijailovic%
\thanks{Facultad de Matem\'aticas, Pontificia Universidad Cat\'olica de Chile, Santiago, Chile.
  Email: \texttt{vctor.mijailovic@uc.cl}}
\and Mircea Petrache%
\thanks{Facultad de Matem\'aticas and Instituto de Ingenier\'ia Matem\'atica y Computacional (IMC),
  Pontificia Universidad Cat\'olica de Chile, Santiago, Chile;
  Centro Nacional de Inteligencia Artificial (CenIA), Santiago, Chile.
  Email: \texttt{mpetrache@uc.cl}}}

\maketitle

\begin{abstract}
Closed formulas for the Lin--Lu--Yau curvature were known essentially only for adjacent vertices. We show that, at arbitrary pairs of vertices satisfying combinatorial conditions on their neighbourhoods, the optimal transport problem that defines the curvature reduces to counting. Writing the curvature as an explicit term plus a maximum-weight matching between the two neighbourhoods, we split each neighbourhood into six layers according to distances and introduce \emph{tame} and \emph{strongly tame} pairs: at strongly tame pairs the curvature is a linear expression in the sizes of the layers, and at tame pairs this expression is a lower bound. For distance-regular graphs, under conditions that we verify for several classical families, this gives a formula in terms of the intersection numbers. It recovers in a unified way the curvature at all pairs of the Hamming graphs, the Johnson graphs and the halved cubes, and gives new formulas for the folded cubes, the Grassmann graphs, the Kneser graphs $K(n,2)$ and the non-adjacent pairs of Paley graphs, where the curvature equals $\frac34$ for every $q$. Beyond distance-regular graphs, we determine the curvature at all pairs of the Kneser graphs $K(n,k)$ with $n\geq3k$. Finally, strong tameness is preserved by Cartesian products, by a tree-attachment construction and, under explicit conditions, by lexicographic products, and we compute the curvature of the resulting graphs.
\end{abstract}

\noindent\textbf{AMS Classification:} Primary 05C12, 05C81; Secondary 05C70, 05C76, 05E30, 49Q22, 51F99.\\
{\raggedright\textbf{Keywords:} Lin--Lu--Yau curvature, Ollivier--Ricci curvature, long-scale curvature, optimal transport, bipartite matching, distance-regular graphs, Kneser graphs, Grassmann graphs, Paley graphs, graph products.\par}

\newpage

\tableofcontents
\medskip\newpage

\section{Introduction}

Ollivier~\cite{ollivier2009ricci} introduced a notion of Ricci curvature for metric spaces equipped with a random walk, defined at every pair of points by comparing the Wasserstein distance between the random walks with the distance between the points; on Riemannian manifolds, with the uniform measures on small balls, it recovers the Ricci curvature up to normalisation. On graphs, Lin, Lu and Yau~\cite{lin2011ricci} modified this definition by letting the idleness of the random walk tend to $1$, which gives the Lin--Lu--Yau curvature $\kappa_{\mathrm{LLY}}(x,y)$. Although it is defined at every pair of vertices, most of the literature concerns adjacent pairs, partly because a lower bound on the edges propagates to all pairs (Proposition~\ref{prop:mono}).

Adjacent pairs, however, do not record all the information carried by $\kappa_{\mathrm{LLY}}$. The flat hexagonal tiling $\{6,3\}$ of the plane and the $3$-regular tree both have $\kappa_{\mathrm{LLY}}(x,y)=-\frac23$ at every pair of neighbours $x,y$, and as observed by Cushing and Kamtue~\cite[\S7.1]{cushing2019long}, non-adjacent pairs distinguish the two graphs: the tiling has pairs of positive curvature, for instance two opposite vertices of a hexagon (Table~\ref{tab:examples}), whereas every pair of vertices of the tree has negative curvature (Corollary~\ref{thm:trees}).
Some care is needed in interpreting such differences. At a pair at distance $d$ one always has $-\frac2d<\kappa_{\mathrm{LLY}}(x,y)\leq\frac2d$ (Section~\ref{sec:setup} and Remark~\ref{rem:savings}(c)), so the curvature of distant pairs tends to zero in every graph, and by Theorem~\ref{thm:savings} the rescaled quantity $d(x,y)\,\kappa_{\mathrm{LLY}}(x,y)$ is determined by the mutual distances of the vertices of $\{x,y\}\cup\Gamma(x)\cup\Gamma(y)$. It is therefore a two-point invariant, describing how the geodesics between $x$ and $y$ start and end, rather than a measure of volume growth: the tiling also has pairs at distance $3$ with the curvature $-\frac29$ of the tree (Table~\ref{tab:examples}), and the graph $T_3\square C_4$, where $T_3$ is the $3$-regular tree, has exponential growth but curvature $\frac25$ at the pairs $((t,0),(t,2))$ (Theorem~\ref{thm:tame-product}). What non-adjacent pairs provide is thus a finer, pair-dependent picture of the curvature. Such information enters lower bounds at long scales and diameter estimates~\cite{cushing2019long,chenliu2024drg} and rigidity results involving all pairs of vertices~\cite{cushing2020bonnet,munch2022betweenness}.

Non-adjacent pairs are also harder to handle: computing $\kappa_{\mathrm{LLY}}(x,y)$ requires solving an optimal transport problem between measures supported on the neighbourhoods of $x$ and $y$, whose structure depends on the mutual distances of all these vertices. Such pairs have been studied under the name of long-scale curvature~\cite{cushing2019long}, and limit-free descriptions of $\kappa_{\mathrm{LLY}}$ at arbitrary pairs are known~\cite{munch2019laplacian,bai2021star}. However, exact values at non-adjacent pairs were available only for a few families: regular trees and Cartesian products of regular graphs~\cite{cushing2019long}, and graphs with a rigid structure, such as the self-centred Bonnet--Myers sharp graphs~\cite{cushing2020bonnet} and the reflective graphs~\cite{munch2022betweenness}.

The aim of this paper is to understand when $\kappa_{\mathrm{LLY}}(x,y)$ is given by a closed formula at an arbitrary pair, and in particular at a non-adjacent one. We compare every transport plan with a simple base plan and record the savings obtained by moving mass directly between the two neighbourhoods; this expresses the curvature as an explicit term plus the value of a weighted matching problem between $\Gamma(x)$ and $\Gamma(y)$ (Theorem~\ref{thm:savings}). Splitting each neighbourhood into six layers according to distances, we identify combinatorial conditions under which this problem is solved by matching each layer with the corresponding layer on the other side, so that the curvature reduces to counting the vertices of the layers (Theorem~\ref{thm:control} and Corollary~\ref{cor:tame-curvature}). Counting can be carried out uniformly in the parameters of a family of graphs, which yields closed formulas for infinite families, and it still gives explicit lower bounds when the conditions are only partially satisfied. A second aim is to show that these conditions are stable under natural graph operations, namely the Cartesian product, a tree-attachment construction and the lexicographic product, and to compute the curvature of the resulting graphs (Propositions~\ref{prop:tame-product} and~\ref{prop:tame-hyperbolic} and Theorems~\ref{thm:lex} and~\ref{thm:lex-curv}).

\subsection{Summary of Results}

\paragraph{Main contributions.}
Our main results are the following.
\begin{enumerate}[(i)]
\item \emph{Curvature by counting.} We introduce tame and strongly tame pairs of vertices. At strongly tame pairs, $\kappa_{\mathrm{LLY}}$ is an explicit linear expression in the cardinalities of six neighbourhood layers, and at tame pairs this expression is a lower bound (Corollary~\ref{cor:tame-curvature}); strong tameness is decided by a covering condition that can be checked in polynomial time. A second closed formula, valid also for non-regular graphs, holds at well-separated and controlled pairs (Theorem~\ref{thm:control}).
\item \emph{One formula for distance-regular graphs.} If the layers of a pair at distance $j$ of a distance-regular graph consist only of $\Gamma^g$, $\Gamma^{-1}$ and $\Gamma^0$ and admit perfect matchings, the curvature equals $\frac{d_G+c_j-b_j}{d_G\cdot j}$ (Proposition~\ref{prop:drg}), and we verify these conditions for several classical families (Section~\ref{sec:drg}). This gives new closed formulas at all pairs of vertices for the Grassmann graphs and the Kneser graphs $K(n,2)$, $n\geq6$, and at all non-adjacent pairs of the folded cubes and the crown graphs, whose edge curvatures were known~\cite{cushing2021products} (Theorems~\ref{thm:grassmann}, \ref{thm:kneser2}, \ref{thm:folded} and~\ref{thm:crown}); the edges of $K(5,2)$, where the hypotheses of Proposition~\ref{prop:drg} fail, are treated directly, as are the non-regular windmill graphs, to which Theorem~\ref{thm:control} applies (Theorem~\ref{thm:windmill}). It also recovers in a unified way the Hamming formula and the constant curvatures $\frac1k+\frac1{n-k}$ of the Johnson graphs and $\frac4n$ of the halved cubes (Theorems~\ref{thm:johnson} and~\ref{thm:halved}), which had been obtained through a product formula~\cite{cushing2019long} and through rigidity theorems~\cite{cushing2020bonnet,munch2022betweenness}. In every case the optimal transport plan is explicit. The same formula shows that every pair of non-adjacent vertices of a Paley graph has curvature $\frac34$ (Theorem~\ref{thm:paley}). Beyond distance-regular graphs, the Kneser graphs $K(n,k)$ with $n\geq3k$ are strongly tame, with explicit curvature at every pair, whereas $K(3k-1,k)$ has pairs which are not tame for  $k\geq3$ (Theorem~\ref{thm:kneser} and Proposition~\ref{prop:kneser-not-tame}).
\item \emph{Stability.} Strong tameness is preserved by Cartesian products, by a tree-attachment construction (the hyperbolic representation) and, under explicit conditions, by lexicographic products (Propositions~\ref{prop:tame-product} and~\ref{prop:tame-hyperbolic} and Theorem~\ref{thm:lex}). We also compute the curvature of the resulting graphs (Theorems~\ref{thm:tame-product}, \ref{thm:tame-hyperbolic} and~\ref{thm:lex-curv}); for the first two constructions, these identities do not require any tameness assumption.
\end{enumerate}
All these results rest on Theorem~\ref{thm:savings}, which expresses the curvature at an arbitrary pair as an explicit term plus a maximum-weight matching in a bipartite savings graph. By linear programming duality, this is a reformulation of known limit-free descriptions of the curvature~\cite{cushing2019long,munch2019laplacian,bai2021star}; its role here is to make the dependence on the neighbourhood layers explicit.

\begin{figure}[ht]
\centering
\includegraphics[width=8cm]{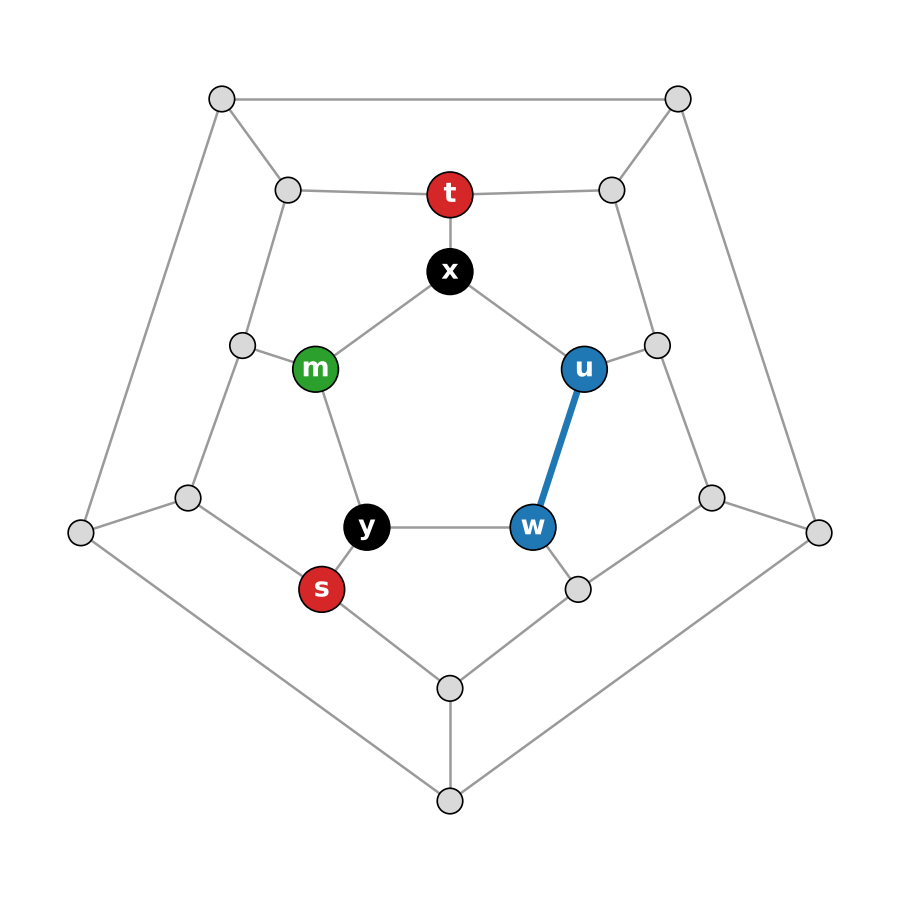}
\caption{Two vertices $x$ and $y$ at distance $2$ in the dodecahedron and the layers of their neighbourhoods: $\Gamma^g$ (the common neighbour $m$), $\Gamma^{-1}$ (the adjacent vertices $u$ and $w$) and $\Gamma^h$ (the vertices $t$ and $s$).}\label{fig:first-example}
\end{figure}

\paragraph{A first example.}
Let $x$ and $y$ be two vertices at distance $2$ in the dodecahedron, with common neighbour $m$, and let $x,m,y,w,u$ be the pentagon through them (Figure~\ref{fig:first-example}). Each of $x$ and $y$ has three neighbours, which fall into three layers:
\begin{itemize}
\item $m$ lies on the geodesic from $x$ to $y$; it is the only vertex of $\Gamma^g_y(x)$ and of $\Gamma^g_x(y)$;
\item $u$ is at distance $2$ from $y$ but adjacent to the neighbour $w$ of $y$, and symmetrically, so that $\Gamma^{-1}_y(x)=\{u\}$ and $\Gamma^{-1}_x(y)=\{w\}$;
\item the third neighbours $t$ of $x$ and $s$ of $y$ point away from each other: $d(t,y)=d(x,s)=3$ and $d(t,s)=4$, so that $\Gamma^h_y(x)=\{t\}$ and $\Gamma^h_x(y)=\{s\}$.
\end{itemize}
Neighbours on geodesics and pairs of neighbours that are close to each other bring the two random walks closer together, while neighbours pointing away from each other push them apart. The pair is strongly tame, so Corollary~\ref{cor:tame-curvature} turns this into an exact count: vertices of $\Gamma^g$ and matched pairs of $\Gamma^{-1}$ count $+1$, vertices of $\Gamma^h$ count $-1$, and the total is divided by $d_G\cdot d(x,y)=3\cdot2$, giving
\[
\kappa_{\mathrm{LLY}}(x,y)=\frac{(1+1)+1-(1+1)}{3\cdot 2}=\frac16 ,
\]
without solving any transport problem. The count is not always exact: at distance $3$ the pairs of the dodecahedron are still tame, but the count gives $0$ while $\kappa_{\mathrm{LLY}}=\frac29$, because of savings between two layers that the count does not see (Example~\ref{ex:dodecahedron}). Deciding when the count is exact, and showing that this happens for large families of graphs, is the content of this paper.

\paragraph{The results in more detail.}
For two vertices $x\neq y$, the neighbourhood $\Gamma(x)$ is split into six layers $\Gamma^g_y(x)$, $\Gamma^{-1}_y(x)$, $\Gamma^R_y(x)$, $\Gamma^0_y(x)$, $\Gamma^1_y(x)$ and $\Gamma^h_y(x)$, according to the distances from its elements to $y$ and to $\Gamma(y)$, and similarly for $\Gamma(y)$ (Section~\ref{sec:savings}). Theorem~\ref{thm:savings} states that, for every locally finite graph and every pair $x\neq y$,
\[
\kappa_{\mathrm{LLY}}(x,y)=\frac{1}{d(x,y)}\biggl(\frac{|\Gamma^g_y(x)|-|\Gamma^+_y(x)|}{d_x}+\frac{|\Gamma^g_x(y)|-|\Gamma^+_x(y)|}{d_y}+\mathfrak M(x,y)\biggr),
\]
where $\Gamma^+=\Gamma^0\sqcup\Gamma^1\sqcup\Gamma^h$ and $\mathfrak M(x,y)$ is the maximal weight of a fractional matching in the \emph{savings graph}, a bipartite graph between $\Gamma(x)$ and $\Gamma(y)$ whose edges carry the savings. The positive savings are recorded by the layers $\Gamma^{-1}$, $\Gamma^0$ and $\Gamma^1$, with one exception, the \emph{mixed pairs} (Lemma~\ref{lem:savings}). If the layers on opposite sides are sufficiently far apart and, within each layer, the mass of the lighter side can be transported to the other side (\emph{well-separated} and \emph{controlled} pairs), then $\mathfrak M(x,y)$ is computed layer by layer and the curvature is a closed expression in the layer cardinalities, also for non-regular graphs (Theorem~\ref{thm:control}). If $d_x=d_y=:d_G$ and the layers admit perfect matchings (\emph{tame} pairs), the layer-by-layer coupling gives
\[
\kappa_{\mathrm{LLY}}(x,y)\geq\widehat\kappa(x,y):=\frac{|\Gamma^g_y(x)|+|\Gamma^g_x(y)|-|\Gamma^h_y(x)|-|\Gamma^h_x(y)|+|\Gamma^{-1}|-|\Gamma^1|}{d_G\cdot d(x,y)},
\]
where $|\Gamma^i|$ denotes the common cardinality of $\Gamma^i_y(x)$ and $\Gamma^i_x(y)$, with equality precisely at \emph{strongly tame} pairs, which are characterised by a covering condition on the mixed pairs (Corollary~\ref{cor:tame-curvature}).

Three constructions, studied in Section~\ref{sec:constructions}, preserve strong tameness and have explicit curvatures. For the Cartesian product, whenever the degrees agree at the pairs under consideration,
$$\kappa_{\mathrm{LLY}}^{G\square H}((x_1,y_1),(x_2,y_2))
=\frac{d_G\cdot d_G(x_1,x_2)\cdot\kappa_{\mathrm{LLY}}^G(x_1,x_2)+d_H\cdot d_H(y_1,y_2)\cdot\kappa_{\mathrm{LLY}}^H(y_1,y_2)}{(d_G+d_H)\cdot d_{G\square H}((x_1,y_1),(x_2,y_2))}$$
where the term of a factor is set to zero if the corresponding coordinates coincide (Theorem~\ref{thm:tame-product}); for regular factors this is due to Cushing and Kamtue~\cite[Theorem~6.2]{cushing2019long}. For the hyperbolic representation $\mathcal H^n(G)$ of a $d_G$-regular graph $G$, obtained by attaching trees so that the degree increases by $n$, one has $\kappa_{\mathrm{LLY}}^{\mathcal H^n(G)}(x,y)=\bigl(d_G\,\kappa_{\mathrm{LLY}}^G(x,y)-2n/d(x,y)\bigr)/(d_G+n)$ for all $x\neq y\in V_G$ (Theorem~\ref{thm:tame-hyperbolic}); as a consequence, every regular graph embeds in a regular graph that is negatively curved at every pair of vertices (Corollary~\ref{cor:negative}). For the lexicographic product $G\circ H$ of a tame graph $G$ with a disjoint union $H$ of $n$-tame graphs of diameter at most $2$, the curvature is given, under explicit conditions, by three formulas according to whether $d_G(x_1,x_2)\geq2$, $d_G(x_1,x_2)=1$ or $x_1=x_2$ (Theorems~\ref{thm:lex} and~\ref{thm:lex-curv}); for instance, in the first case $\kappa_{\mathrm{LLY}}^{G\circ H}((x_1,y_1),(x_2,y_2))=\frac{d_G|V_H|}{N}\,\kappa_{\mathrm{LLY}}^{G}(x_1,x_2)$, where $N=n+d_G|V_H|$ is the degree of $G\circ H$.

Section~\ref{sec:drg} applies the method to classical families: an automorphism exchanging $x$ and $y$ balances the layers (Lemma~\ref{lem:swap}), and Proposition~\ref{prop:drg} turns the count into a formula in terms of the intersection numbers whenever the layers admit suitable perfect matchings, which we verify for the families listed above.

The examples of Section~\ref{sec:examples} show that strong tameness is much more frequent than well-separation, that tameness alone does not suffice, and that the hexagonal lattice has curvatures of both signs.

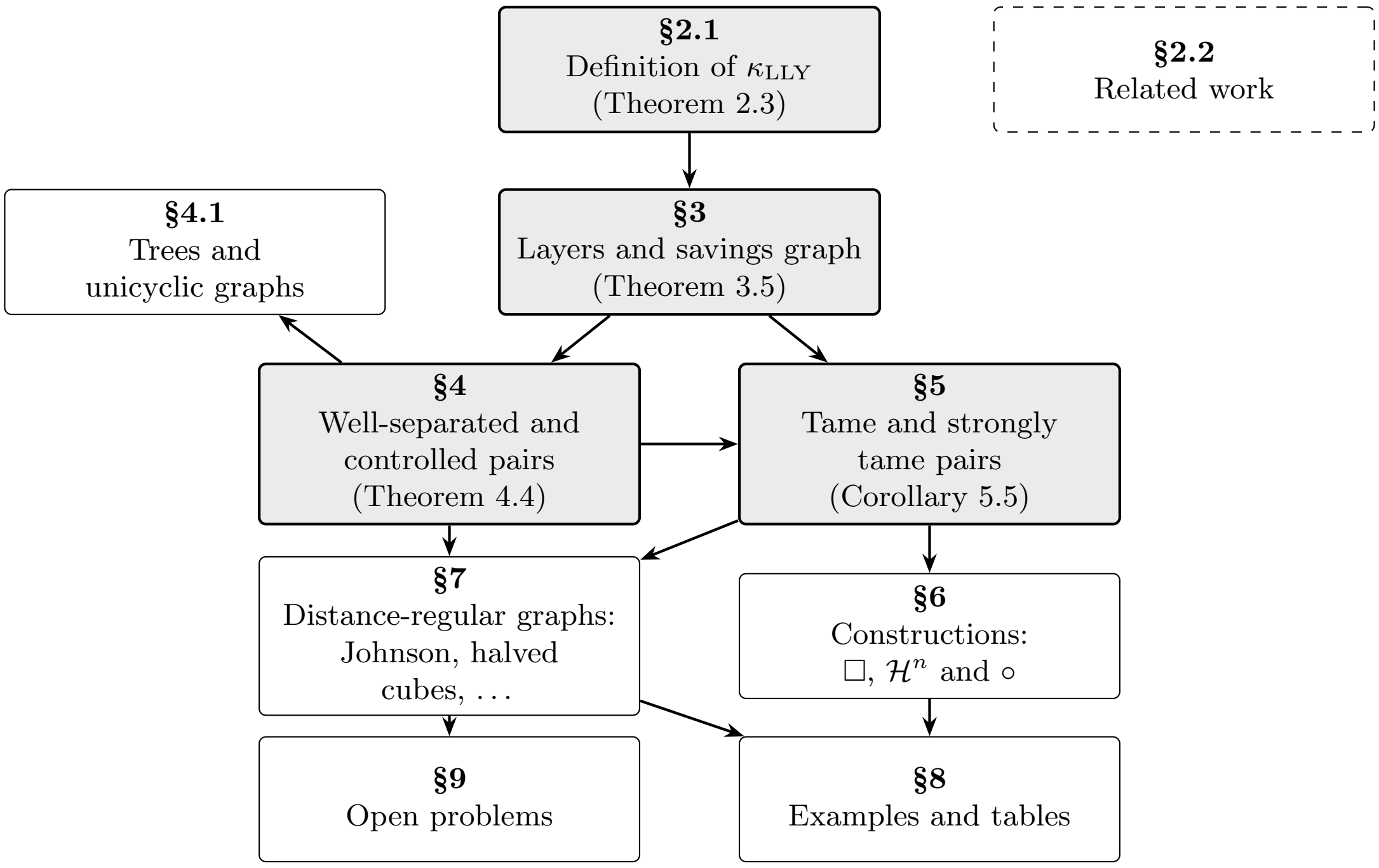
\begin{figure}[!t]
\centering
\begin{tikzpicture}[
  font=\footnotesize,
  >={Stealth[length=2mm]},
  box/.style={draw, rounded corners=2pt, align=center, text width=3.75cm, minimum height=1.3cm, inner sep=3pt},
  core/.style={box, fill=black!8, thick},
  aux/.style={box, dashed},
  dep/.style={->, thick},
  use/.style={->, dashed},
]
\node[core] (setup) at ( 0,   0)    {\textbf{\S\ref{sec:setup}}\\ Definition of $\kappa_{\mathrm{LLY}}$\\ (Theorem~\ref{thm:constancy})};
\node[aux]  (rel)   at ( 5.15, 0)    {\textbf{\S\ref{sec:relwork}}\\ Related work};
\node[core] (sav)   at ( 0,  -1.9)  {\textbf{\S\ref{sec:savings}}\\ Layers and savings graph\\ (Theorem~\ref{thm:savings})};
\node[core] (ctrl)  at (-2.5,-3.9) {\textbf{\S\ref{sec:controlled}}\\ Well-separated and\\ controlled pairs\\ (Theorem~\ref{thm:control})};
\node[core] (tame)  at ( 2.5,-3.9) {\textbf{\S\ref{sec:tame-pairs}}\\ Tame and strongly\\ tame pairs\\ (Corollary~\ref{cor:tame-curvature})};
\node[box]  (first) at (-5.15,-1.9) {\textbf{\S\ref{sec:firstex}}\\ Trees and\\ unicyclic graphs};
\node[box]  (drg)   at (-2.5,-5.9) {\textbf{\S\ref{sec:drg}}\\ Distance-regular graphs:\\ Johnson, halved cubes, \dots};
\node[box]  (constr) at ( 2.5,-5.9) {\textbf{\S\ref{sec:constructions}}\\ Constructions:\\ $\square$, $\mathcal H^n$ and $\circ$};
\node[box]  (open)  at (-2.5,-7.6) {\textbf{\S\ref{sec:open}}\\ Open problems};
\node[box]  (ex)    at ( 2.5,-7.6) {\textbf{\S\ref{sec:examples}}\\ Examples and tables};
\draw[dep] (setup) -- (sav);
\draw[dep] (sav) -- (ctrl);
\draw[dep] (sav) -- (tame);
\draw[dep] (ctrl) -- (tame);
\draw[dep] (ctrl) -- (first);
\draw[dep] (tame) -- (constr);
\draw[dep] (ctrl) -- (drg);
\draw[dep] (tame) -- (drg);
\draw[dep] (drg) -- (open);
\draw[dep] (drg) -- (ex);
\draw[dep] (constr) -- (ex);
\end{tikzpicture}
\caption{Structure of the paper. Shaded boxes form the logical core, solid boxes contain applications and dashed boxes contain complementary material. Arrows indicate logical dependence.}\label{fig:reading-guide}
\end{figure}

\paragraph{How to read this paper.}
The logical core of the paper is short: the definition of $\kappa_{\mathrm{LLY}}$ and the constancy of $\kappa_\alpha(x,y)/(1-\alpha)$ on $[\frac12,1)$ (Section~\ref{sec:setup}), the formula of Theorem~\ref{thm:savings} in terms of the savings graph (Section~\ref{sec:savings}), and its two layer-counting consequences, Theorem~\ref{thm:control} and Corollary~\ref{cor:tame-curvature} (Sections~\ref{sec:controlled} and~\ref{sec:tame-pairs}). The remaining sections apply these results. Depending on their interests, readers may follow one of these routes (see also Figure~\ref{fig:reading-guide}):
\begin{itemize}
\item \emph{Main results.} Sections~\ref{sec:setup}, \ref{sec:savings}, \ref{sec:controlled} and~\ref{sec:tame-pairs}. Readers familiar with the Lin--Lu--Yau curvature may skim Section~\ref{sec:setup}, which mostly fixes notation.
\item \emph{Explicit formulas.} Section~\ref{sec:firstex} for trees and unicyclic graphs, Section~\ref{sec:constructions} for the three constructions (with the proof for lexicographic products in Appendix~\ref{app:lex}), Section~\ref{sec:drg} for classical families such as the Johnson, Grassmann, Kneser and Paley graphs, and Section~\ref{sec:examples} for further examples.
\item \emph{Computing the curvature of a given pair.} First determine the layers of the pair. If the pair is strongly tame, Corollary~\ref{cor:tame-curvature} gives the curvature by counting; if it is well-separated and controlled, Theorem~\ref{thm:control} applies; otherwise, the curvature is obtained by solving the matching problem of Theorem~\ref{thm:savings}.
\item \emph{Context and open questions.} Section~\ref{sec:relwork} compares our results with the literature, and Section~\ref{sec:open} collects the questions suggested by our computations.
\end{itemize}

\section{Lin--Lu--Yau Curvature}\label{sec:lly}

\subsection{Setup and Definitions}\label{sec:setup}
Throughout the paper, $G=(V,E)$ denotes a simple, connected, locally
finite, undirected graph, with $V$ the vertex set and $E$ the edge set.
Adjacent vertices are written $x\sim y$ or $xy\in E$. We use the \emph{geodesic distance}
$d(x,y)$, defined as the minimum number of edges in a path from $x$ to $y$
(and $d(x,y)=\infty$ if no such path exists).

For each vertex $x\in V$, its \emph{neighbourhood} is
$\Gamma(x):=\{v\in V:v\sim x\}$, with degree $d_x:=|\Gamma(x)|$. When a graph $G$ is regular, $d_G$ denotes its common degree, while $d_G(x,y)$, always written with its arguments, denotes the distance in $G$.

A \emph{transport plan} between two finitely supported probability
distributions $m_1,m_2$ on $V$ is a function $\pi:V\times V\to[0,1]$ with
finite support satisfying
\[
\sum_{y\in V}\pi(x,y)=m_1(x)\quad\text{and}\quad\sum_{x\in V}\pi(x,y)=m_2(y).
\]
The \emph{Wasserstein distance} between $m_1$ and $m_2$ is
\[
W(m_1,m_2) := \inf_\pi \sum_{x,y\in V}\pi(x,y)\,d(x,y),
\]
where the infimum is over all transport plans; this is the $1$-Wasserstein distance of optimal transport, for whose general theory we refer to~\cite{villani2009optimal,figalli2021invitation}. Since $m_1$ and $m_2$ are finitely supported, this is a finite-dimensional linear programme, and by linear programming duality (the discrete form of Kantorovich duality~\cite{villani2009optimal}; see also~\cite{lin2011ricci}) it equals
\[
W(m_1,m_2) = \sup_\phi \sum_{x\in V}\phi(x)(m_1(x)-m_2(x)),
\]
where the supremum is over all $1$-Lipschitz functions $\phi:V\to\mathbb{R}$
(i.e., $|\phi(x)-\phi(y)|\leq d(x,y)$ for all $x,y$).

For each $\alpha\in[0,1]$ and $x\in V$, define the probability measure
\[
m_x^\alpha(v) := \begin{cases}
\alpha & v=x,\\
\tfrac{1-\alpha}{d_x} & v\in\Gamma(x),\\
0 & \text{otherwise}.
\end{cases}
\]
Thus $m_x^\alpha$ is the simple random walk at $x$ with \emph{idleness} $\alpha$, and the following is Ollivier's coarse Ricci curvature~\cite{ollivier2009ricci} for this random walk.

\begin{dfn}[$\alpha$-Ricci curvature]
For $x,y\in V$, the \emph{$\alpha$-Ricci curvature} is
\[
\kappa_\alpha(x,y) := 1 - \frac{W(m_x^\alpha,m_y^\alpha)}{d(x,y)}.
\]
\end{dfn}

Lin, Lu and Yau~\cite{lin2011ricci} showed that $\kappa_\alpha(x,y)$ is concave in $\alpha$ on $[0,1]$ and that $\kappa_\alpha(x,y)\leq 2(1-\alpha)/d(x,y)$ for all $\alpha\in[0,1]$. Since $\kappa_1(x,y)=0$, the first fact implies that $\kappa_\alpha(x,y)/(1-\alpha)=(\kappa_\alpha(x,y)-\kappa_1(x,y))/(1-\alpha)$ is non-decreasing in $\alpha$ on $[0,1)$, and the second that it is bounded above by $2/d(x,y)$. Hence the following limit exists.

\begin{dfn}[Lin--Lu--Yau curvature]
The \emph{Lin--Lu--Yau curvature} of $G$ at a pair $x,y\in V$ is
\[
\kappa_{\mathrm{LLY}}(x,y) := \lim_{\alpha\to 1}
\frac{\kappa_\alpha(x,y)}{1-\alpha}.
\]
\end{dfn}

One observes that $\kappa_{\mathrm{LLY}}\in(-2,2]$ always (for the lower bound, see Remark~\ref{rem:savings}(c)). The upper bound $2$
is achieved on the complete graph $K_2$. The lower bound $-2$ is approached (but
not attained) by trees (Corollary~\ref{thm:trees}).

The following theorem, due to Cushing and Kamtue for arbitrary pairs (for adjacent pairs see also~\cite{bourne2018idleness}), shows that the quotient
$\kappa_\alpha(x,y)/(1-\alpha)$ is constant for $\alpha\in[\frac12,1)$, so that the limit in the definition is attained.

\begin{thm}[{cf.~\cite[Corollary~3.4]{cushing2019long}}]\label{thm:constancy}
Let $G=(V,E)$ and $x\neq y\in V$. Then
\[
\kappa_{\mathrm{LLY}}(x,y) = \frac{\kappa_\alpha(x,y)}{1-\alpha}
\quad\text{for all } \alpha\in\bigl[\tfrac{1}{2},1\bigr).
\]
\end{thm}

We include a short self-contained proof, valid for arbitrary pairs $x\neq y$, in Remark~\ref{rem:savings}(a): it follows from Theorem~\ref{thm:savings} below, which shows that $W(m_x^\alpha,m_y^\alpha)$ is an affine function of $\alpha$ on $[\frac12,1)$.

In particular, we may freely take $\alpha$ sufficiently close to $1$ in all
subsequent computations, and this value of $\alpha$ will be fixed whenever
convenient. The following monotonicity result reduces the global problem to
adjacent pairs.

\begin{proposition}[\cite{lin2011ricci}]\label{prop:mono}
If $\kappa_{\mathrm{LLY}}(x,y)\geq\kappa_0$ for all $x\sim y$, then
$\kappa_{\mathrm{LLY}}(x,y)\geq\kappa_0$ for all $x,y\in V$. In particular,
\[
\inf_{x,y\in V}\kappa_{\mathrm{LLY}}(x,y)
= \inf_{x\sim y}\kappa_{\mathrm{LLY}}(x,y).
\]
\end{proposition}

\begin{figure}[H]
\centering
\includegraphics[width=5cm]{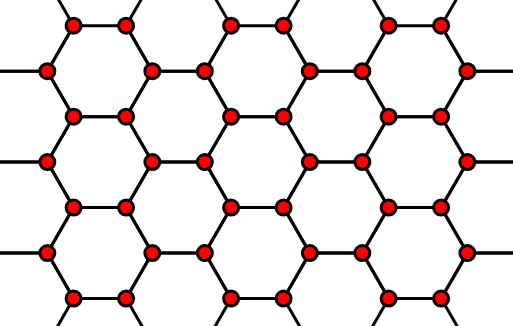}\qquad
\includegraphics[width=3cm]{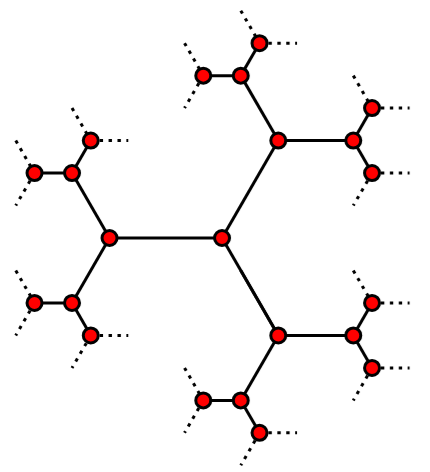}
\caption{The hexagonal tiling $\{6,3\}$ (left) and the $3$-regular tree (right).}\label{fig:hex-tree}
\end{figure}

Because of this, many authors restrict attention to adjacent pairs. However, as explained in the introduction, the curvature of adjacent pairs cannot distinguish the hexagonal tiling $\{6,3\}$ from the $3$-regular tree, although the two graphs are very different (see the discussion in the introduction for what non-adjacent pairs do and do not detect). The framework developed in subsequent sections computes
$\kappa_{\mathrm{LLY}}(x,y)$ for arbitrary pairs, revealing this distinction: for instance, two opposite vertices of a hexagon of the tiling have $\kappa_{\mathrm{LLY}}=\frac29>0$, whereas every pair of vertices of the $3$-regular tree has negative curvature (Corollary~\ref{thm:trees}). This phenomenon was first pointed out by Cushing and Kamtue~\cite[\S7.1]{cushing2019long}, who computed the curvatures $\pm\frac{2}{21}$ at distance $7$ in the hexagonal tiling (see Figure~\ref{fig:hex-tree}).

\subsection{Related Work}\label{sec:relwork}

Ollivier-type Ricci curvature on graphs has developed rapidly since the foundational work of Ollivier~\cite{ollivier2009ricci}, Lin--Yau~\cite{linyau2010ricci}, Lin--Lu--Yau~\cite{lin2011ricci} and Jost--Liu~\cite{jost2014ollivier}. Ollivier's coarse Ricci curvature is defined for arbitrary pairs of points, but most of the subsequent literature on graphs concerns adjacent pairs of vertices. Other discrete notions of Ricci curvature include the Bakry--\'Emery curvature~\cite{bakryemery1985,linyau2010ricci,cushing2020bakry}, the entropic curvature of Erbar and Maas~\cite{erbar2012entropic} and Forman's curvature~\cite{forman2003bochner}, which, together with Ollivier's, is also used in network science~\cite{sreejith2016forman,samal2018comparative}.

\emph{Exact formulas on edges.} Closed-form formulas were known for trees and, more generally, for edges contained in no cycle of length $3$, $4$ or $5$~\cite{jost2014ollivier,linluyau2014ricciflat}, for strongly regular graphs of girth $4$ and $5$~\cite{bonini2020condensed}, and for conference graphs, as conjectured in~\cite{bonini2020condensed} and proved in~\cite{chen2024curvature} (see also~\cite{chenhuliuzhang2024amply}). For Ollivier's curvature $\kappa_0$, Cho and Paeng~\cite[Theorem~2]{cho2013} showed that, if every vertex has degree at least~$3$, then $\kappa_0(x,y)=\frac{2}{d_x}+\frac{2}{d_y}-2$ at every edge if and only if the girth is at least~$6$. The strand closest to ours is the optimal-assignment approach to regular graphs, in which edge curvatures are computed through perfect matchings between neighbourhoods~\cite{bourne2018idleness,hehl2024ollivier,hehl2025bone,mou2025strong}, extended by Li and Lu~\cite{li2024ricciformula} to edges joining vertices of different degrees; our layer-wise bipartite graphs $B^i(x,y)$ and the tame condition refine this idea. Bhattacharya and Mukherjee~\cite{bhattacharya2015exact} studied the Ollivier curvature $\kappa_0$ of edges of bipartite graphs and of graphs of girth at least~$5$ through a refined partition of the neighbourhoods, obtaining upper bounds and a general matching lower bound (see also~\cite{kelly2019exact}). For adjacent pairs of bipartite graphs, their partition corresponds to our layers $\Gamma^0$ and $\Gamma^h$.

\emph{Arbitrary pairs.} Non-adjacent pairs were studied by Cushing and Kamtue~\cite{cushing2019long} under the name of \emph{long-scale} curvature: they proved that the idleness function is concave and piecewise linear with at most three linear pieces, the last one containing $[\frac12,1]$, extended the Lin--Lu--Yau product formula to arbitrary pairs of Cartesian products of regular graphs, computed curvatures of both signs in the hexagonal tiling, and related the sign of the curvature to the finiteness of the graph. Limit-free descriptions of $\kappa_{\mathrm{LLY}}$ at arbitrary pairs were given by Münch and Wojciechowski~\cite{munch2019laplacian}, in dual form, and by Bai, Huang, Lu and Yau~\cite{bai2021star}, in terms of $*$-couplings; Theorem~\ref{thm:savings} below reformulates these descriptions as a matching problem between the two neighbourhoods.

\emph{Products and global questions.} The curvature of Cartesian and strong products has been studied in~\cite{lin2011ricci,cushing2019long,cushing2021products,mou2025strong}; for the lexicographic product of two regular graphs, Zhang and Fang~\cite{zhang2023lexicographic} obtained a lower bound on the curvature. Positively curved and Ricci-flat graphs, as well as the graphs attaining the Bonnet--Myers bound, have been studied and partially classified~\cite{cushing2020bonnet,linluyau2014ricciflat,cushing2021erratum,bailuyau2021,brooks2024outerplanar,chen2025halin,lin2024c4free}, and explicit curvatures have been computed for circulants and Cayley graphs~\cite{smith2014ricci,cushing2025raach,mizukai2022ollivier}.

\emph{Distance-regular graphs and rigidity.} Beyond edges, Cushing, Kamtue, Koolen, Liu, Münch and Peyerimhoff~\cite{cushing2020bonnet} classified the self-centred Bonnet--Myers sharp graphs, which include the hypercubes, the cocktail-party graphs, the Johnson graphs $J(2m,m)$, the even halved cubes and the Gosset graph; these graphs have constant curvature $2/\operatorname{diam}(G)$, and the same paper lists the curvature of the edges of Johnson graphs and halved cubes, with proofs in its arXiv version~\cite{cushing2018bonnetarxiv}. Münch~\cite{munch2022reflective} showed that equality in an effective-diameter bound holds exactly for the reflective graphs of constant curvature, the reflective graphs being the Cartesian products of cocktail-party, Johnson, halved-cube, Schläfli and Gosset graphs, and showed in~\cite{munch2022betweenness} that the reflective graphs are exactly the graphs attaining equality in an upper bound for the average distance in terms of the average curvature weighted by edge betweenness. Equality there forces $\kappa_{\mathrm{LLY}}(x,y)\,d(x,y)$ to equal the sum of the curvatures of the edges of every geodesic from $x$ to $y$~\cite[proof of Theorem~3.1 and Lemma~3.2]{munch2022betweenness}; since Johnson graphs and halved cubes are edge-transitive, this implies that their curvature is constant at all pairs of distinct vertices. For distance-regular graphs of girth $4$, Cushing, Kamtue, Kangaslampi, Liu and Peyerimhoff proved that every edge has curvature $\frac{2}{d_G}$~\cite[Theorem~6.2]{cushing2021products}, which covers the edges of folded cubes and crown graphs. Chen and Liu~\cite{chenliu2024drg} bounded the long-scale curvature of distance-regular graphs from below in terms of their intersection numbers, constructing regular bipartite graphs between parts of the two neighbourhoods and applying König's theorem; their matchings are close in spirit to our layer matchings, but they lead to lower bounds and diameter estimates rather than exact values. Amply regular graphs were studied through local matchings in~\cite{huang2024amply,li2021amply,chenhuliuzhang2024amply,chen2024curvature}, where the upper bound $\frac{2+\lambda}{d_G}$ for the curvature of an edge whose endpoints have $\lambda$ common neighbours plays a central role. For $j=1$, the formula of Proposition~\ref{prop:drg} reads $\frac{2+a_1}{d_G}$ with $a_1=\lambda$, so this bound is attained at every edge where the proposition applies; this covers the Hamming, Johnson, Grassmann, crown and folded-cube graphs and the halved cubes, and the bound is also attained by the Kneser graphs $K(n,k)$ with $n\geq3k$ (Theorem~\ref{thm:kneser}; see also Remarks~\ref{rem:johnson-known} and~\ref{rem:grassmann}). Lichnerowicz sharp distance-regular graphs were classified in~\cite{cushing2020bonnet} under an additional spectral condition and in general by Münch~\cite{munch2022reflective}, with a different proof in~\cite{chenliuzhang2026lichnerowicz}. The curvature of the edges of conference graphs, and in particular of Paley graphs, was conjectured in~\cite{bonini2020condensed} and determined in~\cite{chen2024curvature} (see also~\cite{chenhuliuzhang2024amply}, and~\cite{bonini2026paley} for certain Paley graphs and their generalisations). Finally, the friendship graphs with positive curvature were identified in the classification of $C_4$-free positively curved graphs~\cite{lin2024c4free}.

In summary, exact closed-form formulas were previously known essentially only for \emph{adjacent} pairs, with the exception of regular trees, Cartesian products of regular graphs~\cite{cushing2019long}, the self-centred Bonnet--Myers sharp graphs~\cite{cushing2020bonnet} and the reflective graphs, for which this can be derived from~\cite{munch2022betweenness}. Our results give closed-form formulas at every pair of vertices under structural conditions, apply them to classical families such as the folded cubes, the Grassmann graphs and the Kneser graphs, recover the Johnson graphs and the halved cubes by a direct argument, show that the corresponding classes are stable under several constructions, and give exact formulas for the lexicographic product and for a tree-attachment construction.

\section{Neighbourhood Layers and the Savings Graph}\label{sec:savings}

We establish a structural framework to compute the curvature of graphs satisfying specific neighbourhood proximity conditions. Let $x\neq y\in V$. We define the following subsets of the neighbourhood $\Gamma(y)$, which depends on a reference vertex $x$ and its neighbourhood $\Gamma(x)$:
$$\Gamma_{x}^{g}(y):=\{u\in\Gamma(y):d(u,x)=d(x,y)-1\},$$
$$\Gamma_{x}^{*}(y):=\{u\in \Gamma(y):d(u,x)=d(x,y)\},$$
$$\Gamma_{x}^{+}(y):=\{u\in \Gamma(y):d(u,x)=d(x,y)+1\},$$
$$\Gamma_{x}^{-1}(y):=\{u\in \Gamma_{x}^{*}(y):\exists\ v\in \Gamma_{y}^{*}(x): d(u,v)=d(x,y)-1\},$$
$$\Gamma_{x}^{0}(y):=\{u\in \Gamma_{x}^{+}(y):\exists\ v\in \Gamma_{y}^{+}(x): d(u,v)=d(x,y)\},$$
$$\Gamma_{x}^{1}(y):=\{u\in \Gamma_{x}^{+}(y)\setminus\Gamma_{x}^{0}(y):\exists\ v\in \Gamma_{y}^{+}(x)\setminus \Gamma_{y}^{0}(x): d(u,v)=d(x,y)+1\},$$
$$\Gamma_{x}^{R}(y):=\Gamma_{x}^{*}(y)\setminus\Gamma_{x}^{-1}(y),$$
$$\Gamma_{x}^{h}(y):=\Gamma_{x}^{+}(y)\setminus(\Gamma_{x}^{0}(y)\cup\Gamma_{x}^{1}(y)).$$

Here a vertex of $\Gamma_x^+(y)$ that admits witnesses at \emph{both}
distance $d(x,y)$ and distance $d(x,y)+1$ is assigned to $\Gamma_x^0(y)$ by
convention; the explicit removal of $\Gamma_x^0(y)$ in the definition of
$\Gamma_x^1(y)$ enforces this. With this convention the six sets
$\Gamma_x^g,\Gamma_x^{-1},\Gamma_x^R,\Gamma_x^0,\Gamma_x^1,\Gamma_x^h$ are
pairwise disjoint.

\begin{remark}\label{rem:witness}
    The vertices named $v$ utilized in the definition of the sets $\Gamma_{x}^{-1}(y)$, $\Gamma_{x}^{0}(y)$, and $\Gamma_{x}^{1}(y)$ reside in $\Gamma_{y}^{-1}(x)$, $\Gamma_{y}^{0}(x)$, and $\Gamma_{y}^{1}(x)$, respectively, provided they exist.
\end{remark}

\begin{figure}[H]
\centering
\includegraphics[width=12cm]{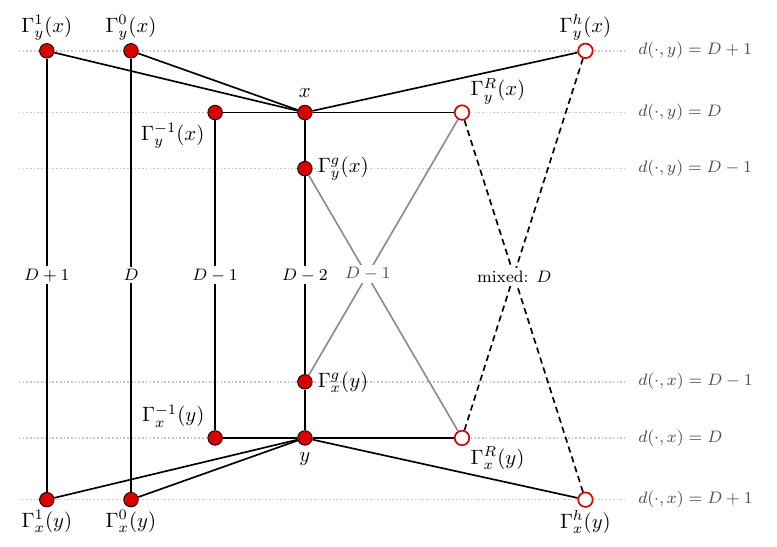}
\caption{The partition of the neighbourhoods of two vertices $x,y$ at distance $D=d(x,y)$, drawn for $D\geq3$. The neighbours of $x$ are placed according to their distance to $y$ (dotted horizontal levels), and those at distance $D$ or $D+1$ are further divided according to the existence of witnesses; similarly for $y$. Segments incident to $x$ or $y$ are edges, and the other segments represent shortest paths, labelled with their lengths: the vertical segments join the layers $\Gamma^i_y(x)$ and $\Gamma^i_x(y)$, $i\in\{-1,0,1\}$, to their witnesses, and the middle one runs along a geodesic. The white vertices form the layers $\Gamma^R$ and $\Gamma^h$, which have no witness; each vertex of $\Gamma^R$ is at distance $D-1$ from a vertex of $\Gamma^g$ on the other side (grey segments). The dashed segments represent mixed pairs, at distance $D$, which are not recorded by the layers.}\label{fig:layers}
\end{figure}

The partition is obtained in two steps (Figure~\ref{fig:layers}). First, the neighbours of $y$ are divided according to their distance to $x$, which differs from $d(x,y)$ by at most one, into $\Gamma^g_x(y)$, $\Gamma^*_x(y)$ and $\Gamma^+_x(y)$; the vertices of $\Gamma^g_x(y)$ are those lying on geodesics between $x$ and $y$. Second, $\Gamma^*_x(y)$ and $\Gamma^+_x(y)$ are refined according to the existence of a \emph{witness} in $\Gamma(x)$: for each $u\in\Gamma^i_x(y)$, $i\in\{-1,0,1\}$, there is $v\in\Gamma^i_y(x)$ with $d(u,v)=d(x,y)+i$ (Remark~\ref{rem:witness}), whereas the vertices of $\Gamma^R_x(y)$ and $\Gamma^h_x(y)$ have no witness. Geometrically, the elements of $\Gamma^R$ act as a structural remainder that does not enter the layer formulas of Theorem~\ref{thm:control} and Corollary~\ref{cor:tame-curvature}, while $\Gamma^h$ captures vertices that contribute negatively to the curvature, accentuating the hyperbolic character of the graph.

By Lemma~\ref{lem:savings} below, the positive savings of the transport problem come from a vertex of $\Gamma^{-1}$, $\Gamma^0$ or $\Gamma^1$ and its witnesses, from pairs at distance $d(x,y)+1$ formed by a vertex of $\Gamma^0$ and a vertex of $\Gamma^+$ on the other side, and from \emph{mixed pairs}, formed by a vertex of $\Gamma^*$ and a vertex of $\Gamma^+$ on the other side at distance $d(x,y)$ (the dashed segments in Figure~\ref{fig:layers}); only the last ones are not recorded by the layers. A vertex of $\Gamma^R_y(x)$ is at distance $d(x,y)-1$ from some vertex of $\Gamma^g_x(y)$ (the grey segments in Figure~\ref{fig:layers}), since the last vertex before $y$ on a geodesic from it to $y$ cannot lie in $\Gamma^*_x(y)$, as it would then be a witness, nor in $\Gamma^+_x(y)$, by the triangle inequality; and a vertex of $\Gamma^h_y(x)$ is at distance $d(x,y)+2$ from every vertex of $\Gamma^1_x(y)\cup\Gamma^h_x(y)$ and at distance at least $d(x,y)+1$ from every vertex of $\Gamma^0_x(y)$.

\paragraph{The savings graph.}

Throughout this section and Section~\ref{sec:controlled} we fix $x\neq y$ and write $d:=d(x,y)$ and $\varepsilon:=1-\alpha$ (degrees are always denoted $d_x$, $d_y$). The layers above record how each neighbour of $x$ (respectively of $y$) relates to the other neighbourhood. The quantity that actually governs the transport problem is the following.

\begin{dfn}[Savings]\label{dfn:savings}
For $u\in\Gamma(x)$ and $w\in\Gamma(y)$ we define the \emph{saving}
\[
S(u,w)=S_{x,y}(u,w):=d(u,y)+d(x,w)-d(x,y)-d(u,w).
\]
\end{dfn}

The name is explained as follows. For $\alpha\geq\frac12$ there is a \emph{base plan} that ignores the mutual position of the two neighbourhoods: every neighbour $u$ of $x$ sends its mass to $y$, the vertex $x$ sends to every neighbour $w$ of $y$ the mass of $w$, and the remaining mass is sent from $x$ to $y$. Sending instead a unit of mass directly from $u$ to $w$ (and one more unit from $x$ to $y$) changes the cost by $-S(u,w)$. The next lemma shows that three of the layers defined above are precisely the bookkeeping of the positive savings, with one exception.

\begin{lemma}\label{lem:savings}
Let $u\in\Gamma(x)$ and $w\in\Gamma(y)$. Then $S(u,w)\leq 2$, and $S(u,w)\leq 0$ whenever $u\in\Gamma^g_y(x)$ or $w\in\Gamma^g_x(y)$. Moreover, $S(u,w)>0$ if and only if one of the following holds:
\begin{enumerate}[(i)]
\item $u\in\Gamma^*_y(x)$, $w\in\Gamma^*_x(y)$ and $d(u,w)=d-1$; then $S(u,w)=1$, $u\in\Gamma^{-1}_y(x)$ and $w\in\Gamma^{-1}_x(y)$;
\item $u\in\Gamma^+_y(x)$, $w\in\Gamma^+_x(y)$ and $d(u,w)=d$; then $S(u,w)=2$, $u\in\Gamma^{0}_y(x)$ and $w\in\Gamma^{0}_x(y)$;
\item $u\in\Gamma^+_y(x)$, $w\in\Gamma^+_x(y)$ and $d(u,w)=d+1$; then $S(u,w)=1$, and either one of $u,w$ belongs to $\Gamma^0$, or $u\in\Gamma^1_y(x)$ and $w\in\Gamma^1_x(y)$;
\item $u\in\Gamma^*_y(x)$ and $w\in\Gamma^+_x(y)$, or $u\in\Gamma^+_y(x)$ and $w\in\Gamma^*_x(y)$, and in both cases $d(u,w)=d$; then $S(u,w)=1$.
\end{enumerate}
\end{lemma}

\begin{proof}
Write $d(u,y)=d+r_u$ and $d(x,w)=d+r_w$ with $r_u,r_w\in\{-1,0,1\}$, so that $S(u,w)=d+r_u+r_w-d(u,w)$. Since $u\sim x$ and $w\sim y$, the triangle inequality gives $d(u,w)\geq d(x,w)-1=d+r_w-1$ and $d(u,w)\geq d(u,y)-1=d+r_u-1$. Hence $S(u,w)\leq \min\{r_u,r_w\}+1\leq 2$, and $S(u,w)\leq 0$ if $r_u=-1$ or $r_w=-1$. Assume now that $r_u,r_w\geq 0$.
If $r_u=r_w=0$, then $d(u,w)\geq d-1$, and $S(u,w)>0$ if and only if $d(u,w)=d-1$; in this case $S(u,w)=1$, and $u$ and $w$ are witnesses of each other in the definition of $\Gamma^{-1}$.
If $r_u=r_w=1$, then $d(u,w)\geq d$, so that $S(u,w)=2$ if $d(u,w)=d$ (and then $u,w\in\Gamma^0$ by definition), $S(u,w)=1$ if $d(u,w)=d+1$, and $S(u,w)\leq 0$ otherwise; when $d(u,w)=d+1$ and neither $u$ nor $w$ lies in $\Gamma^0$, they are witnesses of each other in the definition of $\Gamma^1$.
Finally, if $\{r_u,r_w\}=\{0,1\}$, then $d(u,w)\geq d$ and $S(u,w)=1+d-d(u,w)$ is positive if and only if $d(u,w)=d$.
\end{proof}

The pairs in (iv) are the mixed pairs represented by the dashed segments in Figure~\ref{fig:layers}.

\begin{dfn}[Savings graph]\label{dfn:savings-graph}
The \emph{savings graph} $\mathcal S(x,y)$ is the bipartite graph whose two sides are (disjoint copies of) $\Gamma(x)$ and $\Gamma(y)$, with an edge $uw$ of weight $S(u,w)$ whenever $S(u,w)>0$. We set
\[
\begin{aligned}\mathfrak M(x,y):=\max\Bigl\{\sum_{uw}S(u,w)f(u,w)\ :\ &f\geq 0,\ \sum_{w}f(u,w)\leq\tfrac{1}{d_x}\ \forall u\in\Gamma(x),\\ &\sum_{u}f(u,w)\leq\tfrac{1}{d_y}\ \forall w\in\Gamma(y)\Bigr\},\end{aligned}
\]
where $f$ ranges over functions on the edges of $\mathcal S(x,y)$; that is, $\mathfrak M(x,y)$ is the maximal weight of a fractional matching of $\mathcal S(x,y)$ with capacities $1/d_x$ on $\Gamma(x)$ and $1/d_y$ on $\Gamma(y)$.
\end{dfn}

\begin{thm}\label{thm:savings}
Let $G=(V,E)$ be a locally finite graph and $x\neq y\in V$. For every $\alpha\in[\frac12,1)$,
\[
\begin{aligned}W(m_x^\alpha,m_y^\alpha)=d(x,y)-(1-\alpha)\biggl(\frac{|\Gamma^g_y(x)|-|\Gamma^+_y(x)|}{d_x}+\frac{|\Gamma^g_x(y)|-|\Gamma^+_x(y)|}{d_y}+\mathfrak M(x,y)\biggr).\end{aligned}
\]
Consequently,
\[
\begin{aligned}\kappa_{\mathrm{LLY}}(x,y)=\frac{1}{d(x,y)}\biggl(\frac{|\Gamma^g_y(x)|-|\Gamma^+_y(x)|}{d_x}+\frac{|\Gamma^g_x(y)|-|\Gamma^+_x(y)|}{d_y}+\mathfrak M(x,y)\biggr)\end{aligned}.
\]
\end{thm}

By linear programming duality, Theorem~\ref{thm:savings} is equivalent to known limit-free descriptions of the curvature (see Remark~\ref{rem:savings}(d)); we include the short proof, since the explicit form is used throughout.

\begin{proof}
Let $\varepsilon=1-\alpha\leq\frac12$. The measure $m_x^\alpha$ is supported on $\{x\}\cup\Gamma(x)$ and $m_y^\alpha$ on $\{y\}\cup\Gamma(y)$; note that $x\notin\Gamma(x)$, so these are lists of distinct vertices, although the two lists may intersect. Let $\pi$ be a transport plan and put $f(u,w):=\pi(u,w)/\varepsilon$ for $u\in\Gamma(x)$, $w\in\Gamma(y)$. The marginal constraints determine the remaining entries of $\pi$:
\[
\pi(u,y)=\varepsilon\Bigl(\tfrac1{d_x}-\sum_w f(u,w)\Bigr),\qquad \pi(x,w)=\varepsilon\Bigl(\tfrac1{d_y}-\sum_u f(u,w)\Bigr),
\]
\[
\pi(x,y)=\alpha-\varepsilon+\varepsilon\sum_{u,w}f(u,w),
\]
so $f$ satisfies the capacity constraints of Definition~\ref{dfn:savings-graph}. Conversely, every $f\geq0$ satisfying these constraints defines, through these formulas, a transport plan, because $\pi(x,y)\geq\alpha-\varepsilon\geq0$. The cost of $\pi$ is
\[
\sum_{s,t} \pi(s,t)\,d(s,t)=(\alpha-\varepsilon)\,d+\varepsilon\sum_{u}\frac{d(u,y)}{d_x}+\varepsilon\sum_{w}\frac{d(x,w)}{d_y}-\varepsilon\sum_{u,w}S(u,w)f(u,w).
\]
Since $d(u,y)$ equals $d-1$, $d$ or $d+1$ according to whether $u\in\Gamma^g_y(x)$, $\Gamma^*_y(x)$ or $\Gamma^+_y(x)$, we have $\sum_{u}d(u,y)/d_x=d-(|\Gamma^g_y(x)|-|\Gamma^+_y(x)|)/d_x$, and similarly for $y$. Using $\alpha+\varepsilon=1$, the cost equals
\[
\begin{aligned}d-\varepsilon\biggl(\frac{|\Gamma^g_y(x)|-|\Gamma^+_y(x)|}{d_x}+\frac{|\Gamma^g_x(y)|-|\Gamma^+_x(y)|}{d_y}+\sum_{u,w}S(u,w)f(u,w)\biggr).\end{aligned}
\]
Minimising the cost over $\pi$ is therefore the same as maximising $\sum Sf$ over admissible $f$; pairs with $S(u,w)\leq0$ can be discarded, and the maximum is $\mathfrak M(x,y)$. The formula for $\kappa_{\mathrm{LLY}}$ follows from $\kappa_\alpha=1-W(m^\alpha_x,m^\alpha_y)/d$.
\end{proof}

\begin{remark}\label{rem:savings}
We call the first two summands in the bracket of Theorem~\ref{thm:savings} the \emph{radial term}, and $\mathfrak M(x,y)$ the \emph{matching term}.
\begin{enumerate}[(a)]
\item \emph{Proof of Theorem~\ref{thm:constancy}.} By Theorem~\ref{thm:savings}, $\kappa_\alpha(x,y)=1-W(m^\alpha_x,m^\alpha_y)/d(x,y)=(1-\alpha)K(x,y)$ for every $\alpha\in[\frac12,1)$, where $K(x,y)$ denotes the right-hand side of the formula for $\kappa_{\mathrm{LLY}}$ in Theorem~\ref{thm:savings}, which does not depend on $\alpha$. Hence $\kappa_\alpha(x,y)/(1-\alpha)=K(x,y)$ is constant on $[\frac12,1)$, and it equals its limit $\kappa_{\mathrm{LLY}}(x,y)$.
\item If $d_x=d_y=:\delta$, then $\delta\,\mathfrak M(x,y)$ is the optimal value of a linear programme with a totally unimodular constraint matrix~\cite{schrijver2003combinatorial}, so it equals the maximum weight of a matching of $\mathcal S(x,y)$; since the weights $S(u,w)$ are integers, the dual programme
\[
\begin{aligned}\min\Bigl\{\sum_{u\in\Gamma(x)}p_u+\sum_{w\in\Gamma(y)}q_w\ :\ &p,q\geq0,\\ &p_u+q_w\geq S(u,w)\ \text{for every edge } uw \text{ of } \mathcal S(x,y)\Bigr\}\end{aligned}
\]
has an integer optimal solution. For adjacent pairs of regular graphs this recovers the optimal-assignment description of~\cite{bourne2018idleness,hehl2024ollivier}.
\item Since $|\Gamma^g_y(x)|\geq1$ for $x\neq y$, the radial term satisfies $\frac{|\Gamma^g_y(x)|-|\Gamma^+_y(x)|}{d_x}\geq\frac{1-(d_x-1)}{d_x}>-1$, and similarly for $y$. As $\mathfrak M(x,y)\geq0$, we obtain $\kappa_{\mathrm{LLY}}(x,y)>-2/d(x,y)$ for every pair $x\neq y$ of every graph; in particular $\kappa_{\mathrm{LLY}}>-2$.
\item \emph{Relation to the literature.} Exact descriptions of $\kappa_{\mathrm{LLY}}(x,y)$ at arbitrary pairs are known: in dual form, as a supremum over integer-valued $1$-Lipschitz functions $\phi$ with $\phi(x)-\phi(y)=d(x,y)$~\cite[Proposition~2.5, Lemma~3.1 and Remark~3.3]{cushing2019long} (for adjacent pairs, see~\cite{bourne2018idleness}) or via the graph Laplacian~\cite{munch2019laplacian}, and in primal form via $*$-couplings~\cite{bai2021star}; for adjacent pairs, Li and Lu~\cite{li2024ricciformula} express the curvature as the cost of an optimal bijection between blow-ups of the two neighbourhoods. By linear programming duality, Theorem~\ref{thm:savings} is equivalent to these results. Its contribution is the explicit primal form on the bipartite graph between $\Gamma(x)$ and $\Gamma(y)$, with weights given by the savings, which is what allows the comparison with the layers carried out below.
\end{enumerate}
\end{remark}

\begin{lemma}[Pendant branches]\label{lem:branch}
Let $u\in\Gamma(x)$ be such that every path from $u$ to $y$ passes through $x$. Then $u\in\Gamma^+_y(x)$, and $S(u,w)=0$ for every $w\in\Gamma(y)$. The same holds with the roles of $x$ and $y$ exchanged.
\end{lemma}

\begin{proof}
Clearly $d(u,y)=1+d(x,y)$. Let $w\in\Gamma(y)$. If $w=x$, then $d(u,w)=1=1+d(x,w)$. Otherwise, every path from $u$ to $w$ passes through $x$, since a path from $u$ to $w$ avoiding $x$, followed by the edge $wy$, would be a path from $u$ to $y$ avoiding $x$. Hence $d(u,w)=1+d(x,w)$ in all cases, and $S(u,w)=(1+d(x,y))+d(x,w)-d(x,y)-(1+d(x,w))=0$.
\end{proof}

Thus, neighbours lying on pendant branches only contribute to the radial term of Theorem~\ref{thm:savings}. Lemma~\ref{lem:branch} will be used for trees and unicyclic graphs in Section~\ref{sec:firstex} and for the hyperbolic representation in Section~\ref{sec:hyperbolic}.

\section{Well-Separated and Controlled Pairs}\label{sec:controlled}

\begin{dfn}\label{dfn:wellsep}
    Given $x\neq y\in V$, we say that a graph $G=(V,E)$ is \emph{well-separated at $(x,y)$} if the following conditions hold for all $u\in\Gamma(x)$ and $w\in\Gamma(y)$:
    \begin{enumerate}
    \item $d(u,w)=d(x,y)+1$ whenever $(u,w)\in\Gamma^*_y(x)\times\Gamma^+_x(y)$ or $(u,w)\in\Gamma^+_y(x)\times\Gamma^*_x(y)$;
    \item $d(u,w)=d(x,y)+2$ whenever $(u,w)\in\Gamma^0_y(x)\times\Gamma^1_x(y)$ or $(u,w)\in\Gamma^1_y(x)\times\Gamma^0_x(y)$;
    \item $d(u,w)=d(x,y)+2$ whenever $(u,w)\in\Gamma^0_y(x)\times\Gamma^h_x(y)$ or $(u,w)\in\Gamma^h_y(x)\times\Gamma^0_x(y)$.
    \end{enumerate}
    We say that $G$ is a \emph{well-separated graph} if it is well-separated at every pair of vertices.
\end{dfn}
In terms of Lemma~\ref{lem:savings} and Figure~\ref{fig:layers}, condition~1 says that there are no mixed pairs (no dashed segments in the figure), while conditions~2 and~3 say that no edge of type (iii) joins a vertex of $\Gamma^0$ to a vertex of $\Gamma^1\cup\Gamma^h$ on the other side, that is, that these vertices are as far as possible from each other, at distance $d(x,y)+2$. Well-separation is a restrictive condition (Table~\ref{tab:examples}); Section~\ref{sec:tame-pairs} introduces a weaker condition under which the curvature is still obtained by counting.

Now, consider the following construction: given $x,y\in V$ and $i\in \{-1,0,1\}$, let $\Gamma_y^i(x) = \{x_{1}^i,\ldots,x_{m}^{i}\}$ and $\Gamma_x^i(y) = \{y_{1}^{i},\ldots,y_{n}^{i}\}$. We define the bipartite graphs $B^i(x,y)=(L^{i}\cup R^{i},E^{i})$, where $L^i=\{a_{1}^i,\ldots,a_{m}^{i}\}$, $R^i=\{b_{1}^i,\ldots,b_{n}^{i}\}$, and the edge set is defined by
$$a_{j}^ib_{k}^i\in E^i\Leftrightarrow d(x_{j}^{i},y_{k}^{i})=d(x,y)+i.$$

These bipartite graphs isolate the underlying distance distributions between $\Gamma_{y}^{i}(x)$ and $\Gamma_{x}^{i}(y)$, decoupling them from the absolute distance $d(x,y)$ and the internal connectivity of the graph. By Lemma~\ref{lem:savings}, $B^{-1}(x,y)$, $B^0(x,y)$ and $B^1(x,y)$ are subgraphs of the savings graph $\mathcal S(x,y)$, all of whose edges have weight $1$, $2$ and $1$, respectively.

\begin{dfn}\label{dfn:controlled}
    We say that a graph $G=(V,E)$ is \emph{controlled at $(x,y)$}, for $x\neq y\in V$, if, for each $i\in\{-1,0,1\}$, there exists a \emph{partial transport plan} on $B^i(x,y)$, that is, a function $\pi^i\geq0$ on the edge set $E^i$ of $B^i(x,y)$, such that one of the following conditions holds:
        \begin{enumerate}
            \item $$\sum_{b_k^i\in R^i}\pi^i(a_j^i,b_k^i)=\frac{1}{d_x}\ \forall a_j^i\in L^i\ \text{and} \sum_{a_j^i \in L^i}\pi^i(a_j^i,b_k^i)\geq\frac{1}{d_y}\ \forall b_k^i\in R^i.$$
            \item $$\sum_{a_j^i\in L^i}\pi^i(a_j^i,b_k^i)=\frac{1}{d_y}\ \forall b_k^i\in R^i\ \text{and} \sum_{b_k^i \in R^i}\pi^i(a_j^i,b_k^i)\geq\frac{1}{d_x}\ \forall a_j^i\in L^i.$$
        \end{enumerate}
    We say that $G$ is a \emph{controlled graph} if it is controlled at every pair of vertices $x,y\in V$.
\end{dfn}

\begin{remark}[Interpretation and an equivalent formulation]\label{rem:controlled-simple}
For each $i\in\{-1,0,1\}$, write $\mu_i:=|L^i|/d_x$ and $\nu_i:=|R^i|/d_y$ for the total masses of the two sides of $B^i(x,y)$. Definition~\ref{dfn:controlled} expresses that, in each matching layer, the mass of the lighter side can be transported entirely to the heavier side along the edges of $B^i(x,y)$, that is, at the cost $d(x,y)+i$. More precisely, $G$ is controlled at $(x,y)$ if and only if, for each $i$, there is a partial transport plan $\pi^i\geq0$ on $E^i$ which \emph{saturates the lighter side}: if $\mu_i\geq \nu_i$, every $b\in R^i$ receives exactly $1/d_y$ and every $a\in L^i$ sends at most $1/d_x$, and symmetrically if $\mu_i\leq \nu_i$. Indeed, condition~1 forces $\mu_i\geq \nu_i$, and reducing $\pi^i$ on the edges entering each $b\in R^i$ until $b$ receives exactly $1/d_y$ yields such a plan; condition~2 is symmetric. Conversely, given such a plan with $\mu_i\geq \nu_i$, every $a\in L^i$ has at least one neighbour in $B^i(x,y)$, namely a witness (Remark~\ref{rem:witness}), and sending the remaining mass of each $a$ along any edge at $a$ produces a plan as in condition~1, since the vertices of $R^i$ may receive more than $1/d_y$. In particular, the definition is symmetric in $x$ and $y$. Combined with well-separation, this ensures that mass discrepancies do not leak between different layers.
\end{remark}

With these structural notions established, we present the main theorem of this section, which yields an explicit formula for the Lin--Lu--Yau curvature $\kappa_{\mathrm{LLY}}$ based purely on the cardinalities of the sets $\Gamma^i$.

\begin{thm}\label{thm:control}
Let $x\neq y\in V$, and suppose that $G$ is well-separated and controlled at $(x,y)$. Then
\begin{align*}
    \kappa_{\mathrm{LLY}}(x,y)&=\frac{1}{d(x,y)}\left(\frac{|\Gamma_{y}^{g}(x)|-|\Gamma_{y}^{h}(x)|}{d_x}+\frac{|\Gamma_{x}^{g}(y)|-|\Gamma_{x}^{h}(y)|}{d_y}+\min\left\{\frac{|\Gamma_{y}^{-1}(x)|}{d_x},\frac{|\Gamma_{x}^{-1}(y)|}{d_y}\right\}\right.\\
    &\qquad\qquad \left.-\left|\frac{|\Gamma_{y}^{0}(x)|}{d_x}-\frac{|\Gamma_{x}^{0}(y)|}{d_y}\right|-\max\left\{\frac{|\Gamma_{y}^{1}(x)|}{d_x},\frac{|\Gamma_{x}^{1}(y)|}{d_y}\right\}\right).
\end{align*}
In particular, this formula holds at every pair of vertices of a well-separated and controlled graph.
\end{thm}

\begin{proof}
Write $\mu_i:=|\Gamma^i_y(x)|/d_x$ and $\nu_i:=|\Gamma^i_x(y)|/d_y$ for $i\in\{-1,0,1\}$. By Theorem~\ref{thm:savings} and the decomposition $\Gamma^+=\Gamma^0\sqcup\Gamma^1\sqcup\Gamma^h$ on both sides, it suffices to show that
\begin{equation}\label{eq:M-blocks}
\mathfrak M(x,y)=\min\{\mu_{-1},\nu_{-1}\}+2\min\{\mu_0,\nu_0\}+\min\{\mu_1,\nu_1\},
\end{equation}
because
\[
-(\mu_0+\nu_0)+2\min\{\mu_0,\nu_0\}=-|\mu_0-\nu_0|\quad\text{and}\quad-(\mu_1+\nu_1)+\min\{\mu_1,\nu_1\}=-\max\{\mu_1,\nu_1\}.
\]

\emph{Step 1: the savings graph splits into three blocks.} We claim that every edge $uw$ of $\mathcal S(x,y)$ satisfies $u\in\Gamma^i_y(x)$ and $w\in\Gamma^i_x(y)$ for some $i\in\{-1,0,1\}$. We go through the cases of Lemma~\ref{lem:savings}. Edges of type (i) join $\Gamma^{-1}$ to $\Gamma^{-1}$, and edges of type (ii) join $\Gamma^0$ to $\Gamma^0$. Mixed pairs (iv) do not exist, by condition~1. Consider an edge of type (iii). If $u\in\Gamma^0_y(x)$, then $w\in\Gamma^+_x(y)$ and $d(u,w)=d+1$, so conditions~2 and~3 force $w\notin\Gamma^1_x(y)\cup\Gamma^h_x(y)$, i.e.\ $w\in\Gamma^0_x(y)$; symmetrically, if $w\in\Gamma^0_x(y)$, then $u\in\Gamma^0_y(x)$ by conditions~2 and~3; otherwise $u,w\in\Gamma^1$. Hence $\mathcal S(x,y)$ is the disjoint union of three subgraphs $\mathcal S^{-1},\mathcal S^0,\mathcal S^1$ with vertex sets $\Gamma^i_y(x)\sqcup\Gamma^i_x(y)$, and $\mathfrak M(x,y)=\mathfrak M_{-1}+\mathfrak M_0+\mathfrak M_1$, where $\mathfrak M_i$ denotes the maximal weight of an admissible fractional matching of $\mathcal S^i$.

\emph{Step 2: each block.} The total mass of an admissible $f$ supported on $\mathcal S^i$ is at most $\min\{\mu_i,\nu_i\}$, and the weights are $1$ on $\mathcal S^{\pm1}$ and at most $2$ on $\mathcal S^0$; hence
\[
\mathfrak M_{\pm1}\leq\min\{\mu_{\pm1},\nu_{\pm1}\}\quad\text{and}\quad\mathfrak M_0\leq 2\min\{\mu_0,\nu_0\}.
\]
Conversely, the edges of $B^i(x,y)$ are edges of $\mathcal S^i$ of weight $1,2,1$ for $i=-1,0,1$, respectively. By Remark~\ref{rem:controlled-simple}, the controlled condition provides an admissible $f$ supported on $E^i$ of total mass $\min\{\mu_i,\nu_i\}$. This gives the reverse inequalities and proves~\eqref{eq:M-blocks}.
\end{proof}

\begin{remark}[An explicit optimal coupling]
Unwinding the proofs of Theorems~\ref{thm:savings} and~\ref{thm:control}, an optimal plan is obtained as follows: the mass of $\Gamma^g_y(x)$, $\Gamma^R_y(x)$ and $\Gamma^h_y(x)$ goes to $y$; the vertex $x$ sends mass to $\Gamma^g_x(y)$, $\Gamma^R_x(y)$ and $\Gamma^h_x(y)$; inside each layer $i\in\{-1,0,1\}$, the lighter side is transported to the heavier side along $B^i(x,y)$, the surplus of the heavier side being exchanged with $x$ or $y$; and the remaining mass goes from $x$ to $y$.
\end{remark}

\subsection{Trees and unicyclic graphs}\label{sec:firstex}

The computations for trees and unicyclic graphs were the starting point of this work: the formula of Theorem~\ref{thm:control} arose as an extension of them, and both now follow directly from it. We use the following consequence of Lemma~\ref{lem:branch}: if every path from $u\in\Gamma(x)$ to $y$ passes through $x$, then $d(u,w)=d(x,w)+1$ for every $w\in\Gamma(y)$; hence $u\in\Gamma^h_y(x)$, and no pair containing $u$ violates the conditions of Definition~\ref{dfn:wellsep}. We call such a neighbour \emph{separated from $y$}.

\begin{corollary}\label{thm:trees}
Let $G=(V,E)$ be a tree. Then $G$ is well-separated and controlled, and for any $x\neq y\in V$,
\[
\kappa_{\mathrm{LLY}}(x,y) = \frac{1}{d(x,y)}
\!\left(-2+\frac{2}{d_x}+\frac{2}{d_y}\right).
\]
\end{corollary}

\begin{proof}
The vertex $x$ has exactly one neighbour on the geodesic from $x$ to $y$ (possibly $y$ itself), which lies in $\Gamma^g_y(x)$, and every other neighbour of $x$ is separated from $y$; the same holds for $y$. Thus all layers other than $\Gamma^g$ and $\Gamma^h$ are empty, $G$ is well-separated and controlled at $(x,y)$, and Theorem~\ref{thm:control} gives $\kappa_{\mathrm{LLY}}(x,y)=\frac{1}{d(x,y)}\bigl(\frac{2-d_x}{d_x}+\frac{2-d_y}{d_y}\bigr)$.
\end{proof}

For adjacent pairs this formula follows from~\cite[Lemma~1]{linluyau2014ricciflat} (see also~\cite{jost2014ollivier}), and for regular trees at arbitrary pairs it is due to Cushing and Kamtue~\cite[Example~7.3]{cushing2019long}. The curvature of a tree is negative if and only if $\frac1{d_x}+\frac1{d_y}<1$, vanishes if and only if both vertices have degree $2$, is positive when one of the vertices is a leaf, and approaches $-2/d(x,y)$ as the degrees grow, in accordance with the hyperbolic character of trees.

We now consider graphs $G=(V,E)$ with exactly one cycle, of length $n\geq 3$.
Define the \emph{cycle} by
\[
\mathcal{C} := \{x\in V : \exists\,\{x_i\}_{i=0}^n \text{ with }
x_0=x_n=x,\; x_i\sim x_{i+1},\; x_i\neq x_j\;\forall\,i<j<n\},
\]
and the \emph{root} of $x\in\mathcal{C}$ by
\[
\mathcal{R}(x,\mathcal{C}) := \{y\in V\setminus\mathcal{C} :
d(y,x)<d(y,z)\;\forall\,z\in\mathcal{C}\setminus\{x\}\}.
\]
Since the cycle is unique, $V=\mathcal{C}\sqcup\bigsqcup_{x\in\mathcal{C}}
\mathcal{R}(x,\mathcal{C})$. We equip the cycle with an orientation, so each
$x\in\mathcal{C}$ has a clockwise neighbour $x_h$ and counterclockwise
neighbour $x_a$ within $\mathcal{C}$. When $x,y\in\mathcal C$, we choose the orientation so that $d(x_a,y_h)\leq d(x_h,y_a)$.

\begin{corollary}\label{1ciclo}
Let $G=(V,E)$ be a unicyclic graph with cycle $\mathcal{C}$, and let
$x\neq y\in V$. In Cases~5 and~6 we assume $x\in\mathcal{C}$ and $y\notin\mathcal{C}$; if instead $x\notin\mathcal{C}$ and $y\in\mathcal{C}$, the same formulas hold with the roles of $x$ and $y$ (and of $d_x$ and $d_y$) exchanged. Then $G$ is well-separated and controlled at $(x,y)$, and $\kappa_{\mathrm{LLY}}(x,y)$ is given as follows.
\begin{enumerate}
\item[Case 1:] $|\mathcal{C}|=2k$, $k\geq 2$, $d(x,y)=k$, $x,y\in\mathcal{C}$:\quad
$$\displaystyle\kappa_{\mathrm{LLY}}(x,y)=\frac{1}{d(x,y)}\!\left(-2+\frac{4}{d_x}+\frac{4}{d_y}\right).$$

\item[Case 2:] $|\mathcal{C}|=2k+1$, $k\geq 1$, $d(x,y)=k$, $x,y\in\mathcal{C}$:\quad
$$\displaystyle\kappa_{\mathrm{LLY}}(x,y)=\frac{1}{d(x,y)}\!\left(-2+\frac{3}{d_x}+\frac{3}{d_y}
+\min\!\left\{\frac{1}{d_x},\frac{1}{d_y}\right\}\right).$$

\item[Case 3:] $|\mathcal{C}|=2k$, $k\geq 2$, $d(x,y)=k-1$, $x,y\in\mathcal{C}$:\quad
$$\displaystyle\kappa_{\mathrm{LLY}}(x,y)=\frac{1}{d(x,y)}\!\left(-2+\frac{3}{d_x}+\frac{3}{d_y}
-\left|\frac{1}{d_x}-\frac{1}{d_y}\right|\right).$$

\item[Case 4:] $|\mathcal{C}|=2k+1$, $k\geq 2$, $d(x,y)=k-1$, $x,y\in\mathcal{C}$:\quad
$$\displaystyle\kappa_{\mathrm{LLY}}(x,y)=\frac{1}{d(x,y)}\!\left(-2+\frac{3}{d_x}+\frac{3}{d_y}
-\max\!\left\{\frac{1}{d_x},\frac{1}{d_y}\right\}\right).$$

\item[Case 5:] $|\mathcal{C}|=2k$, $k\geq 2$, $x\in\mathcal{C}$,
$y\in\mathcal{R}(z,\mathcal{C})$ with $d(x,z)=k$:\quad
$$\displaystyle\kappa_{\mathrm{LLY}}(x,y)=\frac{1}{d(x,y)}\!\left(-2+\frac{4}{d_x}+\frac{2}{d_y}\right).$$

\item[Case 6:] $|\mathcal{C}|=2k+1$, $k\geq 1$, $x\in\mathcal{C}$,
$y\in\mathcal{R}(z,\mathcal{C})$ with $d(x,z)=k$:\quad
$$\displaystyle\kappa_{\mathrm{LLY}}(x,y)=\frac{1}{d(x,y)}\!\left(-2+\frac{3}{d_x}+\frac{2}{d_y}\right).$$

\item[Case 7:] All other cases:\quad
$$\displaystyle\kappa_{\mathrm{LLY}}(x,y)=\frac{1}{d(x,y)}\!\left(-2+\frac{2}{d_x}+\frac{2}{d_y}\right).$$
\end{enumerate}
\end{corollary}

\begin{proof}
Every neighbour of $x$ which is neither on a geodesic from $x$ to $y$ nor a cycle neighbour of $x$ is separated from $y$, and similarly for $y$. It therefore suffices to locate the cycle neighbours in the layers. Writing $d:=d(x,y)$, we find the following.
\begin{itemize}
\item Case 1: both cycle neighbours of $x$, and both of $y$, lie on geodesics, so $|\Gamma^g_y(x)|=|\Gamma^g_x(y)|=2$.
\item Case 2: $x_a$ and $y_h$ lie on the geodesic, while $d(x_h,y)=d(x,y_a)=k$ and $d(x_h,y_a)=k-1$; thus $\Gamma^{-1}_y(x)=\{x_h\}$ and $\Gamma^{-1}_x(y)=\{y_a\}$ if $k\geq2$. If $k=1$, the cycle is a triangle $x,y,z$; the cycle neighbours of $x$ are $y\in\Gamma^g_y(x)$ and $z$, and since $z$ is a common neighbour of $x$ and $y$, we have $\Gamma^{-1}_y(x)=\Gamma^{-1}_x(y)=\{z\}$, which gives the same layer cardinalities.
\item Case 3: $d(x_h,y)=d(x,y_a)=k=d+1$ and $d(x_h,y_a)=k-1=d$; thus $\Gamma^0_y(x)=\{x_h\}$ and $\Gamma^0_x(y)=\{y_a\}$.
\item Case 4: $d(x_h,y)=d(x,y_a)=k=d+1$ and $d(x_h,y_a)=k=d+1$; thus $\Gamma^1_y(x)=\{x_h\}$ and $\Gamma^1_x(y)=\{y_a\}$.
\item Case 5: both cycle neighbours of $x$ lie on geodesics, and $y$ has one neighbour on the geodesic, all others being separated from $x$.
\item Case 6: one cycle neighbour of $x$ lies on the geodesic, and the other one, $x_h$, satisfies $d(x_h,y)=d$; since all neighbours of $y$ other than the one on the geodesic are separated from $x$, we have $\Gamma^*_x(y)=\emptyset$, so $x_h\in\Gamma^R_y(x)$.
\item Case 7: each of $x$ and $y$ has a unique neighbour on geodesics, and a cycle neighbour not on a geodesic is at distance $d+1$ from the other vertex and at distance $d+2$ from the corresponding cycle neighbour of the other vertex, so it lies in $\Gamma^h$.
\end{itemize}
In Cases~2 and~6, the vertices of $\Gamma^+$ on the opposite side are separated, hence at distance $d+1$ from the vertices of $\Gamma^*$; in Case~3, $\Gamma^1=\emptyset$ and the vertices of $\Gamma^h$ are separated, hence at distance $d+2$ from the vertices of $\Gamma^0$ on the other side. Thus $G$ is well-separated at $(x,y)$. The layers $\Gamma^{-1}$, $\Gamma^0$ and $\Gamma^1$ contain at most one vertex on each side, joined by an edge of the corresponding $B^i(x,y)$ whenever both are non-empty, so $G$ is controlled at $(x,y)$. Theorem~\ref{thm:control} now gives the seven formulas; the computation also applies when $d(x,y)=1$.
\end{proof}

   \section{Tame and Strongly Tame Pairs}\label{sec:tame}\label{sec:tame-pairs}

The formula of Theorem~\ref{thm:control} simplifies when the masses of matching layers balance, and this leads to the class of tame graphs introduced below. Balancing the layers $\Gamma^{-1}$, $\Gamma^0$, $\Gamma^1$ removes the $\min$, $\max$ and absolute-value terms, but it gives no control on the layers $\Gamma^R$ and $\Gamma^h$, whose sizes may differ on the two sides and which may be joined by mixed pairs of the savings graph. For this reason, for tame pairs the layer formula is in general only a lower bound for $\kappa_{\mathrm{LLY}}$, and it is exact precisely under a combinatorial covering condition, which is weaker than well-separation (Corollary~\ref{cor:tame-curvature} and Example~\ref{ex:dodecahedron}). The purpose of these notions is to replace the matching problem of Theorem~\ref{thm:savings} by a counting problem (Remark~\ref{rem:certificate}).

The class of controlled graphs is not stable under the Cartesian product. (Theorem~\ref{thm:tame-product} below computes the curvature of a product without any structural assumption on the factors, but only when the degrees agree at the pairs under consideration; what is lost in the following example, where $d_x\neq d_y$, is the controlled structure, and with it the possibility of applying Theorem~\ref{thm:control}.) Let $G=K_{2,3}$, with parts $\{x,y_1\}$ and $\{x_1,x_2,y\}$, and consider the edge $xy$, so that $d_x=3$ and $d_y=2$. Then $\Gamma^0_y(x)=\{x_1,x_2\}$ and $\Gamma^0_x(y)=\{y_1\}$, and $G$ is controlled at $(x,y)$: $x_1$ and $x_2$ send their masses $\frac13$ to $y_1$, which receives $\frac23\geq\frac12$. In $G\square K_2$, with $K_2=\{0,1\}$, the vertices $(x,0)$ and $(y,0)$ have degrees $4$ and $3$, and
\[
\Gamma^0_{(y,0)}((x,0))=\{(x_1,0),(x_2,0),(x,1)\},\qquad \Gamma^0_{(x,0)}((y,0))=\{(y_1,0),(y,1)\}.
\]
Since $d((x_i,0),(y,1))=3$, the only witness of $(y,1)$ is $(x,1)$. Hence the first condition of Definition~\ref{dfn:controlled} fails, because $(x,1)$ can send only $\frac14<\frac13$ to $(y,1)$, and so does the second, because the three vertices on the left would have to send at least $\frac34$ in total, while the right side receives exactly $\frac23$. Thus $G\square K_2$ is not controlled at $((x,0),(y,0))$.

This motivates requiring equal layer masses, leading to the following class, in which the curvature is given by a formula that is linear in the layer cardinalities, and which is stable under the constructions studied below.

\begin{dfn}[Tame graph]\label{dfn:tame}
A graph $G=(V,E)$ is \emph{tame at} $(x,y)$ if:
\begin{enumerate}
\item $G$ is controlled at $(x,y)$;
\item $|\Gamma^i_x(y)|=|\Gamma^i_y(x)|$ for each $i\in\{-1,0,1\}$;
\item $d_x=d_y$.
\end{enumerate}
$G$ is \emph{tame} if it is tame at every pair of distinct vertices $x,y\in V$.
\end{dfn}

Any tame graph is regular. If the common degree is $d_G$, we say $G$ is
\emph{$d_G$-tame}. Tameness admits the following equivalent reformulation.

\begin{lemma}[Equivalent form of tameness]\label{lem:tame2}
A graph $G=(V,E)$ is tame at $(x,y)$ if and only if $d_x=d_y$ and the bipartite
graph $B^i(x,y)$ admits a perfect matching between $L^i$ and $R^i$ for each
$i\in\{-1,0,1\}$.
\end{lemma}

\begin{proof}
Assume that $d_x=d_y=:\delta$ and that each $B^i(x,y)$ has a perfect matching. Then $|L^i|=|R^i|$, and the function $\pi^i$ equal to $1/\delta$ on the edges of the matching and to $0$ elsewhere satisfies condition~1 of Definition~\ref{dfn:controlled}; hence $G$ is tame at $(x,y)$.
Conversely, let $G$ be tame at $(x,y)$, put $\delta:=d_x=d_y$, fix $i\in\{-1,0,1\}$ and let $\pi^i$ be as in Definition~\ref{dfn:controlled}, say satisfying condition~1 (condition~2 is symmetric). Every vertex of $L^i$ sends exactly $1/\delta$, so the total mass is $|L^i|/\delta=|R^i|/\delta$; since every vertex of $R^i$ receives at least $1/\delta$, every vertex of $R^i$ receives exactly $1/\delta$. For $S\subseteq L^i$, the mass $|S|/\delta$ sent by $S$ is received by the neighbourhood $N(S)$ of $S$ in $B^i(x,y)$, which receives at most $|N(S)|/\delta$; hence $|N(S)|\geq|S|$, and Hall's Marriage Theorem~\cite{hall1935representatives} yields a perfect matching of $B^i(x,y)$.
\end{proof}

Regularity is necessary but not sufficient for tameness; for instance, the edges of the $4$-regular circulant graph $C_{12}(1,5)$ are not tame (Table~\ref{tab:examples}). Here $C_n(a_1,\dots,a_r)$ denotes the graph with vertex set $\mathbb Z_n$ in which two elements are adjacent when their difference is $\pm a_i$ for some $i$.

For tame pairs, the $\min$ and $\max$ terms of Theorem~\ref{thm:control} reduce to the common value of the two sides, and the absolute-value term vanishes. This motivates the following definition. For a pair $(x,y)$ at which $G$ is tame, with $d_G:=d_x=d_y$ and $|\Gamma^i|:=|\Gamma^i_y(x)|=|\Gamma^i_x(y)|$ for $i\in\{-1,0,1\}$, we define the \emph{layer curvature}
\[
\widehat\kappa(x,y):=\frac{|\Gamma^g_y(x)|+|\Gamma^g_x(y)|-|\Gamma^h_y(x)|-|\Gamma^h_x(y)|+|\Gamma^{-1}|-|\Gamma^1|}{d_G\cdot d(x,y)}.
\]

Before stating the condition, we explain the idea behind it. At a tame pair, sending the mass of each vertex of $\Gamma^{-1}$, $\Gamma^0$ and $\Gamma^1$ to its partner in a perfect matching of the corresponding layer is a feasible plan, with savings $1$, $2$ and $1$ per matched pair, and its value is $\widehat\kappa(x,y)$; hence $\kappa_{\mathrm{LLY}}(x,y)\geq\widehat\kappa(x,y)$ (Corollary~\ref{cor:tame-curvature}). By Lemma~\ref{lem:savings}, this plan can only be improved by using mixed pairs. To decide whether this is possible, we assign the saving of each matched pair to its endpoints: the saving $2$ of a pair in $\Gamma^0$ is split between both endpoints, while the saving $1$ of a pair in $\Gamma^{\pm1}$ is assigned to one of them, which amounts to choosing a minimum vertex cover of $B^{\pm1}(x,y)$. If an endpoint of a mixed pair has been assigned a saving, rerouting its mass along the mixed pair gains $1$ but loses at least as much; if neither endpoint has, the mixed pair yields a saving for free, and the plan is not optimal. The covering condition asks that the savings can be assigned so that every mixed pair has an endpoint with an assigned saving; this assignment is then a certificate of optimality (Remark~\ref{rem:certificate}).

\begin{dfn}[Covering condition; strongly tame graphs]\label{dfn:strongly-tame}
Let $G$ be tame at $(x,y)$. We identify the vertices of $B^{i}(x,y)$ with the corresponding vertices of $\Gamma^i_y(x)\sqcup\Gamma^i_x(y)$. We say that $(x,y)$ satisfies the \emph{covering condition} if there exist minimum vertex covers $C^{-1}$ of $B^{-1}(x,y)$ and $C^{1}$ of $B^{1}(x,y)$ such that every mixed pair $(u,w)$ (Lemma~\ref{lem:savings}(iv)) with $u\notin\Gamma^0_y(x)$ and $w\notin\Gamma^0_x(y)$ has an endpoint in $C^{-1}\cup C^{1}$. We say that $G$ is \emph{strongly tame at $(x,y)$} if it is tame at $(x,y)$ and the covering condition holds there, and that $G$ is \emph{strongly tame} if it is strongly tame at every pair of vertices.
\end{dfn}

\begin{remark}\label{rem:covering}
\begin{enumerate}[(a)]
\item By K\"onig's theorem~\cite{schrijver2003combinatorial}, a minimum vertex cover of $B^i(x,y)$ has $|\Gamma^i|$ elements and contains exactly one endpoint of each edge of any perfect matching. Fixing one perfect matching, the covering condition is therefore a $2$-SAT problem, with one Boolean variable per matched pair, and it can be decided in polynomial time~\cite{aspvall1979linear}.
\item The covering condition holds if there are no mixed pairs, i.e.\ if condition~1 of Definition~\ref{dfn:wellsep} holds. In particular, it holds if $\Gamma^*_y(x)=\Gamma^*_x(y)=\emptyset$.
\item It also holds if $\Gamma^R_y(x)=\Gamma^R_x(y)=\Gamma^h_y(x)=\Gamma^h_x(y)=\emptyset$: take $C^{\pm1}:=\Gamma^{\pm1}_y(x)$. Indeed, every mixed pair then has its endpoint in $\Gamma(x)$ in $\Gamma^{-1}_y(x)\cup\Gamma^0_y(x)\cup\Gamma^1_y(x)$. Since $\Gamma^R=\emptyset$ for adjacent vertices, this applies in particular to adjacent pairs with $\Gamma^h_y(x)=\Gamma^h_x(y)=\emptyset$.
\item A mixed pair both of whose endpoints lie outside $\Gamma^{-1}\cup\Gamma^0\cup\Gamma^1$ can never be covered. In particular, the covering condition fails as soon as a vertex of $\Gamma^R_y(x)$ is at distance $d(x,y)$ from a vertex of $\Gamma^h_x(y)$, or vice versa.
\end{enumerate}
\end{remark}

\begin{corollary}\label{cor:tame-curvature}
Let $G$ be tame at $(x,y)$. Then
\[
\kappa_{\mathrm{LLY}}(x,y)\ \geq\ \widehat\kappa(x,y),
\]
with equality if and only if $G$ is strongly tame at $(x,y)$. In particular, if $G$ is strongly tame and $x\neq y$, then, writing $|\Gamma^i|:=|\Gamma^i_x(y)|=|\Gamma^i_y(x)|$,
\[
\kappa_{\mathrm{LLY}}(x,y) = \frac{1}{d_G\cdot d(x,y)}
\bigl(|\Gamma^g_y(x)|+|\Gamma^g_x(y)|-|\Gamma^h_y(x)|-|\Gamma^h_x(y)|
+|\Gamma^{-1}|-|\Gamma^1|\bigr).
\]
\end{corollary}

\begin{proof}
Put $\delta:=d_G$ and $\mathfrak M_\ast:=(|\Gamma^{-1}|+2|\Gamma^0|+|\Gamma^1|)/\delta$. Since $|\Gamma^+|=|\Gamma^0|+|\Gamma^1|+|\Gamma^h|$ on each side, Theorem~\ref{thm:savings} gives
\[
\kappa_{\mathrm{LLY}}(x,y)-\widehat\kappa(x,y)=\frac{\mathfrak M(x,y)-\mathfrak M_\ast}{d(x,y)},
\]
so we must show that $\mathfrak M(x,y)\geq\mathfrak M_\ast$, with equality if and only if the covering condition holds. By Remark~\ref{rem:savings}(b), $\delta\,\mathfrak M(x,y)$ is the common optimal value of
\[
\max\Bigl\{\sum S(u,w)g(u,w):\ g\geq0,\ \sum_w g(u,w)\leq1,\ \sum_u g(u,w)\leq1\Bigr\}
\]
and
\[
\min\Bigl\{\sum_{u}p_u+\sum_{w}q_w:\ p,q\geq0,\ p_u+q_w\geq S(u,w)\Bigr\},
\]
where the constraints $p_u+q_w\geq S(u,w)$ are imposed on the edges of $\mathcal S(x,y)$, and the minimum is attained at integer potentials~\cite{schrijver2003combinatorial}.

\emph{Lower bound.} By Lemma~\ref{lem:tame2}, we may choose perfect matchings of $B^{-1}(x,y)$, $B^0(x,y)$ and $B^1(x,y)$; let $g^\ast$ be the indicator function of their edges. These edges have savings $1,2,1$, respectively, and every vertex lies on at most one of them, so $g^\ast$ is admissible with value $\delta\mathfrak M_\ast$. Hence $\mathfrak M\geq\mathfrak M_\ast$, i.e.\ $\kappa_{\mathrm{LLY}}(x,y)\geq\widehat\kappa(x,y)$.

\emph{The covering condition implies equality.} Let $C^{\pm1}$ be as in Definition~\ref{dfn:strongly-tame}. Put $p_u=1$ if $u\in\Gamma^0_y(x)\cup C^{-1}\cup C^1$ and $p_u=0$ otherwise, and define $q_w$ in the same way on $\Gamma(y)$. We check $p_u+q_w\geq S(u,w)$ using Lemma~\ref{lem:savings}. Edges of type (i) are edges of $B^{-1}(x,y)$, hence have an endpoint in $C^{-1}$. Edges of type (ii) join two vertices of $\Gamma^0$, so $p_u+q_w=2$. Edges of type (iii) either have an endpoint in $\Gamma^0$ or are edges of $B^1(x,y)$, which have an endpoint in $C^1$. Mixed pairs either have an endpoint in $\Gamma^0$ or have an endpoint in $C^{-1}\cup C^1$ by assumption. The value of these potentials is $2|\Gamma^0|+|C^{-1}|+|C^1|=\delta\mathfrak M_\ast$ by Remark~\ref{rem:covering}(a), so $\mathfrak M\leq\mathfrak M_\ast$.

\emph{Equality implies the covering condition.} Assume that $\mathfrak M=\mathfrak M_\ast$, so that $g^\ast$ is optimal, and let $(p,q)$ be an integer optimal dual solution. By complementary slackness~\cite{schrijver2003combinatorial}, $p_u=0$ for every $u\in\Gamma(x)$ which is not saturated by $g^\ast$, i.e.\ for $u\in\Gamma^g_y(x)\cup\Gamma^R_y(x)\cup\Gamma^h_y(x)$, and similarly for $q$; moreover $p_u+q_w=S(u,w)$ on every edge of the three perfect matchings. Modify $(p,q)$ by setting all potentials of vertices of $\Gamma^0_y(x)\cup\Gamma^0_x(y)$ equal to $1$. The total value does not change, since matched pairs in $\Gamma^0$ had $p_u+q_w=2$, and feasibility is preserved, because an edge with exactly one endpoint in $\Gamma^0$ has saving $1$ by Lemma~\ref{lem:savings}. On every matched edge of $B^{\pm1}(x,y)$ one potential equals $1$ and the other equals $0$; let $C^{\pm1}$ be the set of vertices of $B^{\pm1}(x,y)$ whose potential is $1$. Every edge of $B^{\pm1}(x,y)$ has saving $1$, so it has an endpoint in $C^{\pm1}$, and $|C^{\pm1}|=|\Gamma^{\pm1}|$; hence $C^{\pm1}$ is a minimum vertex cover. Finally, a mixed pair with no endpoint in $\Gamma^0$ has saving $1$, while all potentials outside $\Gamma^0$ lie in $\{0,1\}$ and vanish outside $\Gamma^{-1}\cup\Gamma^1$; so it has an endpoint in $C^{-1}\cup C^{1}$.
\end{proof}

\begin{remark}[Strong tameness as a certificate of optimality]\label{rem:certificate}
The proof of Corollary~\ref{cor:tame-curvature} shows that, at a tame pair, the perfect matchings of the layers form a feasible solution of the matching problem of Theorem~\ref{thm:savings}, and that, at a strongly tame pair, the covering condition provides a dual solution of the same value. Strong tameness is thus a combinatorial certificate of optimality, which can be verified uniformly for infinite families of graphs (Section~\ref{sec:drg}).
\end{remark}

\begin{example}[The dodecahedron]\label{ex:dodecahedron}
The $1$-skeleton of the regular dodecahedron is distance-transitive, that is, any pair of vertices can be mapped by an automorphism to any other pair at the same distance, and a direct check shows that it is tame at every pair of vertices. Let $x,y$ be at distance $3$. Each of $x$ and $y$ has exactly one neighbour in each of $\Gamma^g$, $\Gamma^R$ and $\Gamma^h$, and $\Gamma^{-1}=\Gamma^0=\Gamma^1=\emptyset$, so $\widehat\kappa(x,y)=\frac{1+1-1-1}{9}=0$. However, the vertex of $\Gamma^R_y(x)$ is at distance $3$ from the vertex of $\Gamma^h_x(y)$, and symmetrically, so the savings graph consists of two mixed pairs of weight $1$, which cannot be covered (Remark~\ref{rem:covering}(d)). Theorem~\ref{thm:savings} gives $\mathfrak M(x,y)=\frac23$ and
\[
\kappa_{\mathrm{LLY}}(x,y)=\frac29>\widehat\kappa(x,y)=0.
\]
At the other distances the covering condition holds, and the curvatures of the dodecahedron at distances $1,2,3,4,5$ are $0,\ \frac16,\ \frac29,\ \frac13,\ \frac25$, respectively.
\end{example}

\section{Constructions}\label{sec:constructions}
We now study three constructions: the Cartesian product, a tree-attachment operation and the lexicographic product. For the first two, the curvature of the new graph is determined by the curvatures and degrees of the original graphs for \emph{arbitrary} graphs (with a condition on the degrees), and (strong) tameness is not needed for the curvature identities. Its role is different: (strong) tameness is preserved by these constructions (Propositions~\ref{prop:tame-product} and~\ref{prop:tame-hyperbolic}), so that the curvature of the resulting graphs can again be read off by counting layers, and the lexicographic product is a construction in which tameness hypotheses are used to obtain closed formulas (Theorems~\ref{thm:lex} and~\ref{thm:lex-curv}). When several graphs are involved, $\Gamma_G(g)$ denotes the neighbourhood of a vertex $g$ in $G$ and $d_G(\cdot,\cdot)$ the distance in $G$, while $d_G$ without arguments denotes the common degree of the relevant vertices of $G$. The closure properties allow one to combine the constructions, for instance to form lexicographic products $G\circ H$ in which $G$ is a Cartesian product or a hyperbolic representation of strongly tame graphs.

\subsection{Cartesian products}\label{sec:cartesian}

Recall that the Cartesian product $G\square H$ has a vertex set
$V_G\times V_H$, with $(x_1,y_1)(x_2,y_2)\in E_{G\square H}$ iff ($x_1x_2\in E_G$ and
$y_1=y_2$) or ($x_1=x_2$ and $y_1y_2\in E_H$).

\begin{lemma}[\cite{hammack2011handbook}]\label{lem:cart-dist}
For $(g,h),(g',h')\in V_{G\square H}$,
\[
d_{G\square H}((g,h),(g',h')) = d_G(g,g')+d_H(h,h').
\]
\end{lemma}

\begin{thm}\label{thm:tame-product}
Let $G$ and $H$ be graphs, $x_1,x_2\in V_G$ and $y_1,y_2\in V_H$ with $(x_1,y_1)\neq(x_2,y_2)$, and assume that $d_{x_1}=d_{x_2}=:d_G$ and $d_{y_1}=d_{y_2}=:d_H$. Then
$$
\kappa_{\mathrm{LLY}}^{G\square H}((x_1,y_1),(x_2,y_2))
= \frac{d_G\cdot d_G(x_1,x_2)\cdot\kappa_{\mathrm{LLY}}^G(x_1,x_2)
+ d_H\cdot d_H(y_1,y_2)\cdot\kappa_{\mathrm{LLY}}^H(y_1,y_2)}
{(d_G+d_H)\cdot d_{G\square H}((x_1,y_1),(x_2,y_2))},
$$
where, in the degenerate cases $x_1=x_2$ or $y_1=y_2$, the corresponding term is set to zero.
\end{thm}

\begin{remark}
For regular factors, Theorem~\ref{thm:tame-product} is due to Cushing and Kamtue~\cite[Theorem~6.2]{cushing2019long}, who also proved the corresponding identity for $\kappa_\alpha$, $\alpha\in[\frac12,1)$; for adjacent pairs it reduces to the formula of Lin, Lu and Yau~\cite{lin2011ricci}. Our version only requires the degrees to agree at the pairs under consideration, and its proof, based on Theorem~\ref{thm:savings}, is different.
\end{remark}

\begin{proof}[Proof of Theorem~\ref{thm:tame-product}]
Write $X:=(x_1,y_1)$, $Y:=(x_2,y_2)$ and $D:=d_{G\square H}(X,Y)=d_G(x_1,x_2)+d_H(y_1,y_2)$ (Lemma~\ref{lem:cart-dist}). The neighbourhood of $(g,h)$ is $\Gamma_G(g)\times\{h\}\cup\{g\}\times\Gamma_H(h)$; we call these two parts the $G$-part and the $H$-part of the neighbourhood. In particular $d_X=d_Y=d_G+d_H$, and all capacities in Definition~\ref{dfn:savings-graph} equal $c:=1/(d_G+d_H)$.

\emph{Step 1: savings in the product.} Let $a=(u',y_1)$ with $u'\in\Gamma_G(x_1)$. If $b=(u'',y_2)$ with $u''\in\Gamma_G(x_2)$, then each of $d(a,Y)$, $d(X,b)$, $D$ and $d(a,b)$ contains the summand $d_H(y_1,y_2)$, and these summands cancel in $S_{X,Y}(a,b)$; hence $S_{X,Y}(a,b)=S_{x_1,x_2}(u',u'')$ if $x_1\neq x_2$, while for $x_1=x_2$ the same computation gives $S_{X,Y}(a,b)=2-d_G(u',u'')$. If instead $b=(x_2,v'')$ with $v''\in\Gamma_H(y_2)$, then
\[
\begin{aligned}
d(a,b)&=d_G(u',x_2)+d_H(y_1,v''),\\ d(a,Y)&=d_G(u',x_2)+d_H(y_1,y_2),\\ d(X,b)&=d_G(x_1,x_2)+d_H(y_1,v''),
\end{aligned}
\]
so that $S_{X,Y}(a,b)=0$. The symmetric statements hold for the $H$-parts. Moreover, since $d(a,Y)-D=d_G(u',x_2)-d_G(x_1,x_2)$, if $x_1\neq x_2$, the vertex $a$ lies in $\Gamma^g_Y(X)$, $\Gamma^*_Y(X)$ or $\Gamma^+_Y(X)$ according as $u'$ lies in $\Gamma^g_{x_2}(x_1)$, $\Gamma^*_{x_2}(x_1)$ or $\Gamma^+_{x_2}(x_1)$; if $x_1=x_2$, every vertex of the $G$-parts lies in $\Gamma^+$.

\emph{Step 2: the curvature identity.} Assume first that $x_1\neq x_2$ and $y_1\neq y_2$. By Step~1, the edges of $\mathcal S(X,Y)$ are those of a copy of $\mathcal S(x_1,x_2)$ on the $G$-parts and of a copy of $\mathcal S(y_1,y_2)$ on the $H$-parts, with the same weights. Since the maximisation problem of Definition~\ref{dfn:savings-graph} is homogeneous in the capacities, which equal $c$ in the product and $1/d_G$ (resp.\ $1/d_H$) in the factors, we get $\mathfrak M(X,Y)=c\,d_G\,\mathfrak M(x_1,x_2)+c\,d_H\,\mathfrak M(y_1,y_2)$. By the last statement of Step~1, the radial term of Theorem~\ref{thm:savings} at $(X,Y)$ is likewise $c\,d_G$ times the radial term at $(x_1,x_2)$ plus $c\,d_H$ times the radial term at $(y_1,y_2)$. Applying Theorem~\ref{thm:savings} to the three pairs yields
\[
D\,\kappa_{\mathrm{LLY}}^{G\square H}(X,Y)=c\,d_G\,d_G(x_1,x_2)\,\kappa_{\mathrm{LLY}}^G(x_1,x_2)+c\,d_H\,d_H(y_1,y_2)\,\kappa_{\mathrm{LLY}}^H(y_1,y_2),
\]
which is the claim. If $x_1=x_2$, the $G$-parts consist of $d_G$ vertices of $\Gamma^+$ on each side, which contribute $-2c\,d_G$ to the radial term. Within them, the pairs $(u',y_1),(u',y_2)$ have saving $2$, all savings are at most $2$, and the total mass on each $G$-part is $c\,d_G$; hence their maximal contribution to $\mathfrak M(X,Y)$ is exactly $2c\,d_G$. These two contributions cancel, and the $H$-parts are treated as before; this gives the formula with the $G$-term equal to zero. The case $y_1=y_2$ is symmetric.
\end{proof}

\begin{proposition}\label{prop:tame-product}
Let $G,H$ and $x_1,x_2,y_1,y_2$ be as in Theorem~\ref{thm:tame-product}. If each factor is tame (respectively, strongly tame) at its pair whenever the two vertices of that pair are distinct, then $G\square H$ is tame (respectively, strongly tame) at $((x_1,y_1),(x_2,y_2))$, and the identity of Theorem~\ref{thm:tame-product} also holds for $\widehat\kappa$. In particular, the classes of tame graphs and of strongly tame graphs are closed under the Cartesian product.
\end{proposition}
\begin{proof}
We use the notation of the proof of Theorem~\ref{thm:tame-product}. If $x_1=x_2$, we set $\Gamma^0_{x_2}(x_1):=\Gamma_G(x_1)$, all other layers being empty, and match each vertex with itself; this is consistent with Step~1 of that proof, since then every vertex of the $G$-parts lies in $\Gamma^+$, and $(u',y_1)$ and $(u',y_2)$ are at distance $D$. Similarly if $y_1=y_2$. By Step~1, a vertex of a part lies in $\Gamma^g$, $\Gamma^*$ or $\Gamma^+$ according as the corresponding vertex lies in $\Gamma^g$, $\Gamma^*$ or $\Gamma^+$ in its factor, two vertices of the same part have the same saving as in that factor whenever the two vertices of its pair are distinct (the degenerate case being described by the convention above), and two vertices of different parts have saving $0$. Since witnesses and mixed pairs have positive saving (Lemma~\ref{lem:savings}), vertices of different parts are never witnesses of each other, nor a mixed pair. Hence
\begin{equation}\label{eq:product-layers}
\Gamma^i_Y(X)=\Gamma^i_{x_2}(x_1)\times\{y_1\}\ \cup\ \{x_1\}\times\Gamma^i_{y_2}(y_1)\qquad\text{for every }i\in\{g,-1,R,0,1,h\},
\end{equation}
$B^i(X,Y)$ is the disjoint union of $B^i(x_1,x_2)$ and $B^i(y_1,y_2)$, and every mixed pair of $G\square H$ is a mixed pair of one of the factors. Therefore perfect matchings and minimum vertex covers of the factors combine into perfect matchings and minimum vertex covers of the product, which gives tameness and strong tameness. The identity for $\widehat\kappa$ follows from~\eqref{eq:product-layers}, $d_X=d_Y=d_G+d_H$ and $D=d_G(x_1,x_2)+d_H(y_1,y_2)$.
\end{proof}

\subsection{The hyperbolic representation}\label{sec:hyperbolic}

\begin{dfn}[$k$-centred tree]
For $k\geq 2$, a \emph{$k$-centred tree} rooted at a vertex $r$ is an (infinite) tree
$T=(V_T,E_T)$ in which every vertex has degree $k$ except $r$, which has degree
$k-1$.
\end{dfn}

\begin{figure}[H]
    \centering
    \begin{minipage}{0.3\textwidth}
        \centering
        \includegraphics[width=\linewidth]{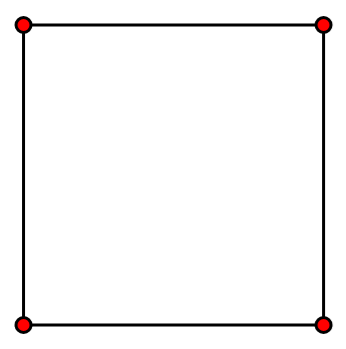}
        \vspace{5pt}
        $C_4$
    \end{minipage}\hfill
    \begin{minipage}{0.3\textwidth}
        \centering
        \includegraphics[width=\linewidth]{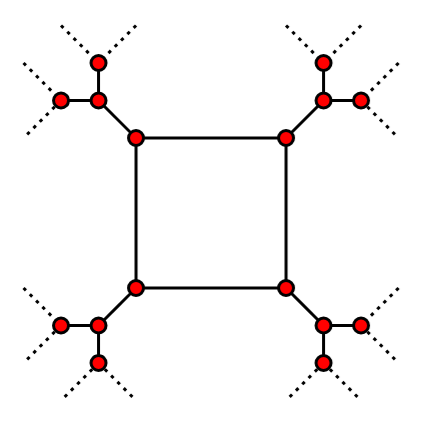}
        \vspace{5pt}
        $\mathcal{H}(C_4)$
    \end{minipage}\hfill
    \begin{minipage}{0.3\textwidth}
        \centering
        \includegraphics[width=\linewidth]{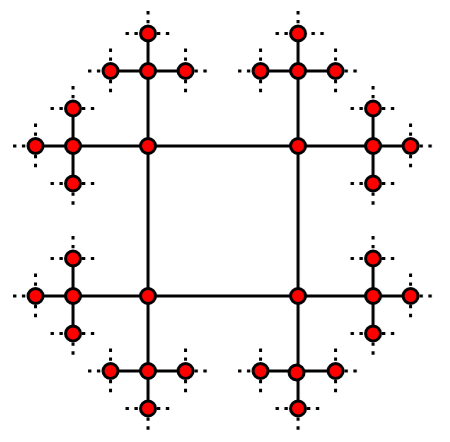}
        \vspace{5pt}
        $\mathcal{H}^2(C_4)$
    \end{minipage}
    \caption{The cycle $C_4$ and the first two steps $\mathcal H(C_4)$ and $\mathcal H^2(C_4)$ of its hyperbolic representation.}\label{fig:hyperbolic}
\end{figure}

Let us consider a $d$-regular graph $G=(V_G,E_G)$, and for each $g\in V_G$, let us consider a $(d+1)$-centred tree rooted at a new vertex $x_{g}$, which we denote as $T^g=(V^g,E^g)$. We construct the graph $\mathcal{H}(G)=\left(V_{\mathcal{H}(G)},E_{\mathcal{H}(G)}\right)$, where $V_{\mathcal{H}(G)}=V_G\cup\bigcup_{g\in V_G}V^g$, and we consider $xy\in E_{\mathcal{H}(G)}$ if one of the following three conditions holds: $xy\in E_G$, $xy\in E^g$, or $x=x_g$ and $y=g$. This construction yields a $(d+1)$-regular graph $\mathcal{H}(G)$; consequently, this process can be repeated inductively, and we denote
$$\mathcal{H}^n(G):=\mathcal{H}(\mathcal{H}(\ldots\mathcal{H}(G)\ldots)),$$
where the composition is applied $n$ times.  We shall refer to this class of graphs as the \emph{hyperbolic representation} of $G$; see Figure~\ref{fig:hyperbolic} for the case $G=C_4$.

\begin{thm}\label{thm:tame-hyperbolic}
    Let $G=(V_G,E_G)$ be a $d_G$-regular graph and $n\in\mathbb{N}$. Then, for all $x\neq y\in V_G$,
    $$\kappa_{\mathrm{LLY}}^{\mathcal{H}^n(G)}(x,y)=\frac{d_G\cdot \kappa_{\mathrm{LLY}}^G(x,y)-\frac{2n}{d(x,y)}}{d_G+n}.$$
\end{thm}

\begin{proof}
    By composition, it suffices to consider $n=1$ and then argue by induction, since $\mathcal H^{k}(G)$ is $(d_G+k)$-regular and contains $V_G$, and the distances between vertices of $V_G$ are the same in $G$ and in $\mathcal H^k(G)$ (the attached trees are pendant). Let $\Gamma(u)$ denote the neighbours of $u$ in $G$ and $\tilde{\Gamma}(u)$ denote the neighbours of $u$ in $\mathcal{H}(G)$; for $u\in V_G$ we have $\tilde\Gamma(u)=\Gamma(u)\cup\{x_u\}$.

    \emph{Curvature.} Let $u\neq v\in V_G$ and $d:=d(u,v)$. Every path from $x_u$ to $v$ passes through $u$, so by Lemma~\ref{lem:branch}, $x_u\in\tilde\Gamma^+_v(u)$ and $x_u$ has zero savings with every vertex of $\tilde\Gamma(v)$; the same holds for $x_v$. All other distances between vertices of $\{u,v\}\cup\Gamma(u)\cup\Gamma(v)$ are unchanged. Hence the savings graph of $\mathcal H(G)$ at $(u,v)$ is that of $G$ together with two isolated vertices, while the capacities change from $1/d_G$ to $1/(d_G+1)$; by homogeneity, $\mathfrak M^{\mathcal H(G)}(u,v)=\frac{d_G}{d_G+1}\mathfrak M^G(u,v)$. Since $|\Gamma^+|$ increases by one on each side, the radial term at $(u,v)$ in $\mathcal H(G)$ equals $\frac{1}{d_G+1}$ times the quantity ($d_G$ times the radial term in $G$, minus $2$). Theorem~\ref{thm:savings} gives
    $$\kappa_{\mathrm{LLY}}^{\mathcal{H}(G)}(u,v)=\frac{d_G\cdot \kappa_{\mathrm{LLY}}^G(u,v)-\frac{2}{d}}{d_G+1},$$
    and the formula for $\mathcal{H}^n(G)$ follows by induction.
\end{proof}

\begin{proposition}\label{prop:tame-hyperbolic}
    Let $G$ be a tame graph and $n\in\mathbb{N}$. Then $\mathcal{H}^n(G)$ is tame, and the identity of Theorem~\ref{thm:tame-hyperbolic} also holds for the layer curvatures $\widehat\kappa$. If $G$ is strongly tame, then so is $\mathcal{H}^n(G)$.
\end{proposition}

\begin{proof}
    By composition, it suffices to consider $\mathcal H(G)$. We use the notation of the proof of Theorem~\ref{thm:tame-hyperbolic}, and let $u,v\in V_{\mathcal{H}(G)}$. We shall repeatedly use the following observation: every vertex $w\notin V_G$ lies on one of the attached trees, so removing $w$ disconnects its neighbours from each other; hence, if $a$ is any vertex and $t$ is a neighbour of $w$ which does not lie in the component of $\mathcal H(G)\setminus\{w\}$ containing $a$, then $d(a,t)=d(a,w)+1$. Similarly, every vertex $g\in V_G$ separates its new neighbour $x_g$ (and the tree attached to it) from the rest of the graph. We split the proof into the following cases for $u$ and $v$:
    \begin{enumerate}
        \item $u,v\notin V_G$: In this case, we have
        $$\tilde{\Gamma}(u)=\tilde{\Gamma}_v^g(u)\cup \tilde{\Gamma}_v^h(u),\quad \tilde{\Gamma}(v)=\tilde{\Gamma}_u^g(v)\cup \tilde{\Gamma}_u^h(v).$$
        Consequently, the sets $\tilde{\Gamma}^i$, $i\in\{-1,0,1\}$, and the sets $\tilde\Gamma^*$ are all empty, meaning that the tameness properties follow immediately and there are no mixed pairs.
        
        \item $u,v\in V_G$: In this case, we have
        $$\tilde{\Gamma}_v^i(u)=\Gamma_v^i(u)\quad \forall i\in\{g,R,-1,0,1\},\qquad |\tilde{\Gamma}_v^h(u)|=|\Gamma_v^h(u)|+1.$$
        Analogously for the vertices in $\tilde{\Gamma}(v)$. Indeed, the new neighbour $x_u$ of $u$ satisfies $d(x_u,w)=d(u,w)+1$ for every $w\in\tilde\Gamma(v)$ (and $d(x_u,x_v)=d(u,v)+2$), so it lies in $\tilde\Gamma^h_v(u)$, it is not a witness for any vertex of $\tilde\Gamma(v)$, and it belongs to no mixed pair. Since the sets $\Gamma^i$ are not modified for $i\in\{-1,0,1\}$, the graph remains tame at $(u,v)$, and minimum vertex covers witnessing the covering condition for $G$ also witness it for $\mathcal H(G)$.

        \item $u\in V_G$, $v\notin V_G$: We have
        $$\tilde{\Gamma}(v)=\tilde{\Gamma}_u^g(v)\cup \tilde{\Gamma}_u^h(v).$$
        Thus, the sets $\tilde{\Gamma}^i$, $i\in\{-1,0,1\}$, are all empty (by symmetry), and the tameness properties follow immediately. Moreover $\tilde\Gamma^*_u(v)=\emptyset$, and every vertex $a\in\tilde\Gamma^*_v(u)$ satisfies $d(a,t)=d(a,v)+1=d(u,v)+1$ for every $t\in\tilde\Gamma^h_u(v)$ by the observation above; hence there are no mixed pairs.
    \end{enumerate}

    Hence, we conclude that the graph $\mathcal{H}(G)$ is tame, and that it is strongly tame if $G$ is.
    The identity for the layer curvatures follows from Case 2, since $|\tilde{\Gamma}_v^h(u)|=|\Gamma_v^h(u)|+1$ for $u,v\in V_G$ while the remaining layers are unchanged.
\end{proof}

\begin{corollary}\label{cor:negative}
    Let $G=(V_G,E_G)$ be a $d_G$-regular graph. Then $G$ is a subgraph of a regular graph $\widetilde G=(V_{\widetilde G},E_{\widetilde G})$ such that $\kappa_{\mathrm{LLY}}^{\widetilde G}(x,y)<0$ for all $x\neq y\in V_{\widetilde G}$; one can take $\widetilde G=\mathcal H^n(G)$ for any $n\geq\max\{d_G+1,3\}$. If $G$ is strongly tame, then so is $\widetilde G$.
\end{corollary}

\begin{proof}
    Let $n\geq\max\{d_G+1,3\}$ and $\widetilde G:=\mathcal{H}^n(G)$, which contains $G$ as a subgraph, is $\Delta$-regular with $\Delta:=d_G+n$, and is strongly tame if $G$ is (Proposition~\ref{prop:tame-hyperbolic}). Let $x\neq y\in V_{\widetilde G}$. If $x,y\in V_G$, then by Theorem~\ref{thm:tame-hyperbolic} and the upper bound $\kappa_\alpha(x,y)\leq2(1-\alpha)/d(x,y)$ of Section~\ref{sec:setup}, which gives $d(x,y)\,\kappa^G_{\mathrm{LLY}}(x,y)\leq 2$,
    $$\kappa_{\mathrm{LLY}}^{\widetilde G}(x,y)=\frac{d_G\,d(x,y)\,\kappa_{\mathrm{LLY}}^{G}(x,y)-2n}{(d_G+n)\,d(x,y)}\leq\frac{2d_G-2n}{(d_G+n)\,d(x,y)}<0.$$
    Suppose now that $y\notin V_G$; the case $x\notin V_G$ is symmetric. Then $y$ lies on one of the attached trees, so every neighbour of $y$ other than the one towards $x$ (which lies in $\tilde\Gamma^g_x(y)$) is separated from $x$ by $y$. By Lemmas~\ref{lem:savings} and~\ref{lem:branch}, no vertex of $\tilde\Gamma(y)$ has a positive saving, so that $\mathfrak M(x,y)=0$, $|\tilde\Gamma^g_x(y)|=1$ and $|\tilde\Gamma^+_x(y)|=\Delta-1$. Moreover, $|\tilde\Gamma^+_y(x)|\geq n-1$: if $x\notin V_G$, all $\Delta-1\geq n-1$ neighbours of $x$ other than the one towards $y$ are separated from $y$ by $x$; if $x\in V_G$, then $x$ has $n$ neighbours in the attached trees, at most one of which lies in the same component of $\widetilde G\setminus\{x\}$ as $y$, and the others are separated from $y$ by $x$. In both cases these neighbours belong to $\tilde\Gamma^+_y(x)$ by Lemma~\ref{lem:branch}. Since $|\tilde\Gamma^g_y(x)|\leq \Delta-|\tilde\Gamma^+_y(x)|$, Theorem~\ref{thm:savings} gives
    $$\begin{aligned}d(x,y)\,\kappa_{\mathrm{LLY}}^{\widetilde G}(x,y)&=\frac{|\tilde\Gamma^g_y(x)|-|\tilde\Gamma^+_y(x)|}{\Delta}+\frac{1-(\Delta-1)}{\Delta}\\&\leq\frac{\Delta-2(n-1)+2-\Delta}{\Delta}=\frac{4-2n}{\Delta}<0.\end{aligned}$$
\end{proof}

\subsection{The lexicographic product}\label{sec:lexicographic}

The lexicographic product $G\circ H$ of two graphs $G$ and $H$ has vertex set $V_G\times V_H$, two vertices $(g,h)$ and $(g',h')$ being adjacent if $gg'\in E_G$, or if $g=g'$ and $hh'\in E_H$. Its distance is given as follows.

\begin{lemma}[\cite{hammack2011handbook}]\label{lem:lex-dist}
    Let $(g,h)$ and $(g',h')$ be two vertices in $G\circ H$. Then,
    $$d_{G\circ H}((g,h),(g',h'))= \begin{cases}
        d_G(g,g') & \text{if } g\neq g',\\
        d_H(h,h') & \text{if } g=g' \text{ and $g$ is an isolated vertex of $G$},\\
        \min\{d_H(h,h'),2\} & \text{if } g=g' \text{ and $g$ is not isolated}.
    \end{cases}$$
\end{lemma}

Throughout, $H=\bigsqcup_{j=1}^m H_j$ denotes a finite disjoint union of $n$-tame graphs $H_j$ with $\operatorname{diam}(H_j)\leq 2$; we allow $n=0$, in which case $H=\overline{K_m}$ is the graph with $m$ vertices and no edges. In this section $H$ may be disconnected, as an exception to the standing assumption of Section~\ref{sec:setup}. For this reason we also require $G$ to have at least one edge, that is, $G\neq K_1$: for $G=K_1$ the product $G\circ H\cong H$ may be disconnected, whereas otherwise $G\circ H$ is connected by Lemma~\ref{lem:lex-dist}. We shall use the following two alternative conditions on $G$ and $H$:
\begin{enumerate}[label=(L\arabic*)]
\item $H=K_{n+1}$;
\item $\Gamma^1_{x_2}(x_1)=\Gamma^h_{x_2}(x_1)=\emptyset$ for every edge $x_1x_2$ of $G$.
\end{enumerate}

\begin{thm}\label{thm:lex}
    Let $G$ be a tame graph with at least one edge, let $H$ be as above, and assume (L1) or (L2). Then the lexicographic product $G\circ H$ is an $N$-tame graph, where $N:=n+d_G\cdot|V_H|$, and it is strongly tame if $G$ is strongly tame.
\end{thm}

\begin{thm}\label{thm:lex-curv}
    Let $G$ be a graph with at least one edge, let $H$ be as above, let $(x_1,y_1)\neq(x_2,y_2)$ be vertices of $G\circ H$ with $d_{x_1}=d_{x_2}=:d_G$, and put $N:=n+d_G\cdot|V_H|$.
    \begin{enumerate}[(a)]
    \item If $d_G(x_1,x_2)\geq 2$, then
    \begin{equation}\label{eq:lex-a}
    \kappa_{\mathrm{LLY}}^{G\circ H}((x_1,y_1),(x_2,y_2))=\frac{d_G\cdot|V_H|}{N}\,\kappa_{\mathrm{LLY}}^{G}(x_1,x_2).
    \end{equation}
    This holds more generally for every finite $n$-regular graph $H$.
    \item If $d_G(x_1,x_2)=1$, $G$ is tame at $(x_1,x_2)$, and either $\Gamma^1_{x_2}(x_1)=\Gamma^h_{x_2}(x_1)=\emptyset$, or $H=K_{n+1}$ and $G$ is strongly tame at $(x_1,x_2)$, then
    \begin{equation}\label{eq:lex-b}
    \kappa_{\mathrm{LLY}}^{G\circ H}((x_1,y_1),(x_2,y_2))=\frac{d_G\cdot|V_H|\cdot\kappa_{\mathrm{LLY}}^{G}(x_1,x_2)+2(n+1-|V_H|)}{N}.
    \end{equation}
    \item If $x_1=x_2$, then
    \begin{equation}\label{eq:lex-c}
    \kappa_{\mathrm{LLY}}^{G\circ H}((x_1,y_1),(x_2,y_2))=\frac{n\cdot\kappa_{\mathrm{LLY}}^{H}(y_1,y_2)+d_G\cdot|V_H|}{N}.
    \end{equation}
    Here $\kappa_{\mathrm{LLY}}^H(y_1,y_2):=0$ if $y_1$ and $y_2$ lie in different components of $H$. This holds more generally for every finite disjoint union $H$ of $n$-regular graphs of diameter at most $2$, which need not be tame.
    \end{enumerate}
\end{thm}

\begin{remark}
    For $H=\overline{K_m}$ (that is, $n=0$ and $|V_H|=m$), the formulas of Theorem~\ref{thm:lex-curv} read
    $$\kappa^{G\circ\overline{K_m}}_{\mathrm{LLY}}=\kappa^G_{\mathrm{LLY}}(x_1,x_2),\qquad \kappa^{G\circ\overline{K_m}}_{\mathrm{LLY}}=\kappa^G_{\mathrm{LLY}}(x_1,x_2)-\frac{2(m-1)}{d_G\cdot m},\qquad \kappa^{G\circ\overline{K_m}}_{\mathrm{LLY}}=1$$
    in the cases \eqref{eq:lex-a}, \eqref{eq:lex-b} and \eqref{eq:lex-c}, respectively. For $m\geq2$, \eqref{eq:lex-b} requires $\Gamma^1_{x_2}(x_1)=\Gamma^h_{x_2}(x_1)=\emptyset$.
\end{remark}

The proof of Theorems~\ref{thm:lex} and~\ref{thm:lex-curv} consists of an explicit identification of the layers of $G\circ H$ in each of the three cases, and is given in Appendix~\ref{app:lex}.

\begin{remark}
The condition $\operatorname{diam}(H_j)\leq2$ cannot be dropped. If $d_{H_j}(y_1,y_2)=3$, then $\Gamma^{-1}_{(x,y_1)}(x,y_2)=\{x\}\times\Gamma^g_{y_1}(y_2)$ for every $x\in V_G$, and the corresponding bipartite graph $B^{-1}$ is given by adjacency in $H_j$, on which tameness of $H_j$ imposes no condition. For instance, if $H$ is the Franklin graph, which is $3$-tame of diameter $3$, then $K_2\circ H$ is not tame. Moreover, even when $G\circ H$ is tame, \eqref{eq:lex-c} may fail: $K_2\circ C_7$ is tame, but its curvatures at the pairs $((x,y_1),(x,y_2))$ with $d_{C_7}(y_1,y_2)=1,2,3$ are $\frac89,\frac89,\frac56$, whereas \eqref{eq:lex-c} gives $\frac79,\frac56,\frac89$.
\end{remark}

\begin{remark}[Why conditions (L1) or (L2) are needed]\label{rem:lex-conditions}
Conditions (L1) and (L2) only concern adjacent pairs $x_1\sim x_2$, and they cannot be removed: if $|V_H|>n+1$, the vertices of $\bigl(\Gamma^1_{x_2}(x_1)\cup\Gamma^h_{x_2}(x_1)\bigr)\times V_H$ are absorbed into the layer $\Gamma^0$ of the product, where they have too few possible witnesses (see the end of Appendix~\ref{app:lex}). For instance, $C_5\circ\overline{K_3}$ is not tame. Let $x_1\sim x_2$ in $C_5$, and let $x_1'$ be the other neighbour of $x_1$, so that $x_1'\in\Gamma^1_{x_2}(x_1)$. The layer $\Gamma^0$ of the product has $5$ vertices on each side, but the three vertices $\{x_1'\}\times V_H$ are only adjacent, within $B^0$, to the two vertices of $\{x_1\}\times(V_H\setminus\{y_1\})$, so $B^0$ has no perfect matching. Accordingly, at such a pair Theorem~\ref{thm:savings} gives $\kappa_{\mathrm{LLY}}=\frac16$, whereas the formal value of $\widehat\kappa$ would be $\frac13$, and \eqref{eq:lex-b} would give $-\frac16$.
\end{remark}

\section{Distance-Regular Graphs and New Infinite Families}\label{sec:drg}

Besides the constructions of Section~\ref{sec:constructions}, which produce strongly tame graphs from simpler ones, the counting method also applies directly to classical families of graphs, most of which are distance-regular. A few general observations reduce most of the work to identifying the layers of a pair.

\subsection{Symmetry and balanced layers}\label{sec:swap}

\begin{lemma}\label{lem:swap}
Let $x\neq y$ be vertices of a graph $G$, and suppose that some automorphism $\varphi$ of $G$ satisfies $\varphi(x)=y$ and $\varphi(y)=x$. Then $d_x=d_y$ and $|\Gamma^i_y(x)|=|\Gamma^i_x(y)|$ for every $i\in\{g,-1,R,0,1,h\}$. If moreover $d_x=3$, then $G$ is tame at $(x,y)$.
\end{lemma}

\begin{proof}
An automorphism preserves distances, and the layers are defined in terms of distances only; hence $\varphi(\Gamma^i_y(x))=\Gamma^i_x(y)$ for every $i$, which gives the first statement. Assume now that $d_x=d_y=3$. Since $x\neq y$ and $G$ is connected, $x$ has a neighbour on a geodesic from $x$ to $y$, so that $\Gamma^g_y(x)\neq\emptyset$; hence the remaining layers of $\Gamma(x)$ contain at most two vertices altogether, and in particular $|\Gamma^i_y(x)|=|\Gamma^i_x(y)|\leq2$ for $i\in\{-1,0,1\}$. Thus each $B^i(x,y)$ has the same number $m\leq2$ of vertices on each side, and none of them is isolated, since every vertex of these layers has a witness (Remark~\ref{rem:witness}). Such a bipartite graph has a perfect matching: this is clear for $m\leq1$, and for $m=2$ a failure of Hall's condition would force the two vertices of one side to have a single common neighbour and no other neighbours, leaving the other vertex of the opposite side isolated. By Lemma~\ref{lem:tame2}, $G$ is tame at $(x,y)$.
\end{proof}

In a Cayley graph of an abelian group $A$ with symmetric generating set $S=-S$, the map $z\mapsto x+y-z$ is an automorphism exchanging $x$ and $y$. Hence the layers are balanced at every pair of every Cayley graph of an abelian group (for instance, of every circulant graph), and Lemma~\ref{lem:swap} gives the following.

\begin{corollary}\label{cor:cubic-swap}
Every cubic Cayley graph of an abelian group, such as the Möbius ladders $C_{2n}(1,n)$, and every cubic distance-transitive graph is tame at every pair of distinct vertices.
\end{corollary}

When the layers are larger, perfect matchings can be obtained from a group of automorphisms fixing $x$ and $y$, through the following consequence of Hall's theorem~\cite{hall1935representatives}.

\begin{lemma}\label{lem:blocks}
Let $\mathcal B$ be a finite bipartite graph with sides $L$ and $L'$ of the same size, and let $L=\bigsqcup_{a\in I}L_a$ and $L'=\bigsqcup_{b\in J}L'_b$ be partitions such that, for all $a\in I$ and $b\in J$, all vertices of $L_a$ have the same number of neighbours in $L'_b$ and all vertices of $L'_b$ have the same number of neighbours in $L_a$. Write $a\sim b$ if some edge joins $L_a$ and $L'_b$. If
\[
\sum_{a\in S}|L_a|\;\leq\sum_{b\in J:\ b\sim a\text{ for some }a\in S}|L'_b|\qquad\text{for every }S\subseteq I,
\]
then $\mathcal B$ has a perfect matching. This holds in particular if there is a bijection $\sigma\colon I\to J$ with $a\sim\sigma(a)$ and $|L_a|=|L'_{\sigma(a)}|$ for every $a\in I$.
\end{lemma}

\begin{proof}
Let $\Lambda$ be the bipartite graph with $|L_a|$ vertices of index $a$ on one side, for each $a\in I$, and $|L'_b|$ vertices of index $b$ on the other side, for each $b\in J$, two vertices being adjacent when their indices satisfy $a\sim b$. A set of vertices of the first side whose indices form the set $S$ has at most $\sum_{a\in S}|L_a|$ elements, and its neighbourhood consists of all the vertices whose index $b$ satisfies $b\sim a$ for some $a\in S$; hence Hall's condition holds, and $\Lambda$ has a perfect matching, since both sides have $|L|=|L'|$ vertices. Let $F(a,b)$ be the number of its edges between indices $a$ and $b$, so that $\sum_bF(a,b)=|L_a|$, $\sum_aF(a,b)=|L'_b|$, and $F(a,b)=0$ unless $a\sim b$. For $a\sim b$, let $e(a,b)$ be the number of edges of $\mathcal B$ between $L_a$ and $L'_b$, and give each of them the weight $F(a,b)/e(a,b)$. If $u\in L_a$ has $m_b$ neighbours in $L'_b$, then $e(a,b)=|L_a|\,m_b$, so the total weight of the edges at $u$ is $\sum_bF(a,b)/|L_a|=1$, and similarly at every vertex of $L'$. Hence every $S\subseteq L$ satisfies
\[
|S|=\sum_{u\in S}\ \sum_{e\ni u}f(e)\;\leq\sum_{w\in N(S)}\ \sum_{e\ni w}f(e)=|N(S)|,
\]
where $f(e)$ denotes the weight of $e$, and Hall's theorem gives a perfect matching of $\mathcal B$. The last assertion follows by taking, for each $S$, the indices $\sigma(a)$ with $a\in S$.
\end{proof}

The degree conditions of Lemma~\ref{lem:blocks} hold, for instance, when $L$ and $L'$ are sets of vertices, the edges of $\mathcal B$ are the pairs at a given distance, and a group of automorphisms preserving $L$ and $L'$ acts transitively on every $L_a$ and every $L'_b$.

\subsection{A counting formula for distance-regular graphs}\label{sec:drg-formula}

For distance-regular graphs, the counting formula takes a particularly simple form. Recall that a connected graph of degree $d_G$ is \emph{distance-regular} if, for any two vertices $x,y$ at distance $j$, the numbers $c_j$ and $b_j$ of neighbours of $x$ at distance $j-1$ and $j+1$ from $y$ depend only on $j$~\cite{brouwer1989distance}; these are the \emph{intersection numbers} of $G$, and $a_j:=d_G-b_j-c_j$ is the number of neighbours of $x$ at distance $j$ from $y$.

\begin{proposition}\label{prop:drg}
Let $G$ be distance-regular of degree $d_G$, with intersection numbers $b_j,c_j$, and let $x,y$ be at distance $j\geq1$. Assume that $\Gamma^R$, $\Gamma^1$ and $\Gamma^h$ are empty on both sides, and that $B^{-1}(x,y)$ and $B^0(x,y)$ admit perfect matchings. Then $G$ is strongly tame at $(x,y)$, and
\[
\kappa_{\mathrm{LLY}}(x,y)=\frac{d_G+c_j-b_j}{d_G\cdot j}.
\]
\end{proposition}

\begin{proof}
On both sides, $|\Gamma^g|=c_j$, $|\Gamma^*|=a_j$ and $|\Gamma^+|=b_j$. By assumption, $\Gamma^{-1}=\Gamma^*$ and $\Gamma^0=\Gamma^+$ on both sides, so the layers are balanced, and, since $B^1(x,y)$ is empty, $G$ is tame at $(x,y)$ by Lemma~\ref{lem:tame2}. Since $\Gamma^R=\Gamma^h=\emptyset$, the covering condition holds by Remark~\ref{rem:covering}(c), so $G$ is strongly tame at $(x,y)$, and Corollary~\ref{cor:tame-curvature} gives
\[
\kappa_{\mathrm{LLY}}(x,y)=\widehat\kappa(x,y)=\frac{2c_j+a_j}{d_G\cdot j}=\frac{d_G+c_j-b_j}{d_G\cdot j}.\qedhere
\]
\end{proof}

The matching argument behind Proposition~\ref{prop:drg} is close in spirit to that of Chen and Liu~\cite{chenliu2024drg}, who construct regular bipartite graphs between parts of the two neighbourhoods of a pair in a distance-regular graph, and apply König's theorem, to bound its long-scale curvature from below; Proposition~\ref{prop:drg} identifies conditions under which such an argument gives the exact value. In particular, if its hypotheses hold at every pair of vertices, the curvature of $G$ depends only on the distance.

The \emph{Hamming graph} $H(\ell,q)$ is the Cartesian product of $\ell$ copies of $K_q$: its vertices are the words of length $\ell$ over an alphabet with $q$ letters, two words being adjacent when they differ in exactly one coordinate, and $H(\ell,2)=Q_\ell$ is the hypercube. For the Hamming graphs, $d_G=\ell(q-1)$, $c_j=j$ and $b_j=(\ell-j)(q-1)$, and Proposition~\ref{prop:drg} recovers the value $\frac{q}{\ell(q-1)}$ (its hypotheses hold because, by Proposition~\ref{prop:tame-product}, the layers of $H(\ell,q)$ are those of its factors $K_q$), which also follows from Theorem~\ref{thm:tame-product}, since $\kappa_{\mathrm{LLY}}\equiv\frac{q}{q-1}$ on $K_q$. The next results provide further instances.

\subsection{Johnson graphs and halved cubes}\label{sec:johnson}

For $n>k\geq1$, the \emph{Johnson graph} $J(n,k)$ has the $k$-subsets of $\{1,\dots,n\}$ as vertices, two of them being adjacent when they share $k-1$ elements, that is, when one is obtained from the other by exchanging a single element. Since its vertices are sets, we denote them by capital letters. The graph $J(n,k)$ is distance-regular of degree $k(n-k)$, and the distance between two vertices $A$ and $B$ is $k-|A\cap B|$.

\begin{thm}[Johnson graphs]\label{thm:johnson}
For $n>k\geq1$, the Johnson graph $J(n,k)$ is strongly tame, and
\[
\kappa_{\mathrm{LLY}}(A,B)=\frac{n}{k(n-k)}=\frac1k+\frac1{n-k}\qquad\text{for all vertices }A\neq B.
\]
\end{thm}

\begin{proof}
Let $d(A,B)=j$, that is, $|A\cap B|=k-j$, and put $C:=A\cap B$, $P:=A\setminus B$, $Q:=B\setminus A$ and $R:=\{1,\dots,n\}\setminus(A\cup B)$, so that $|P|=|Q|=j$, $|C|=k-j$ and $|R|=n-k-j$. The neighbours of $A$ are the sets $A-a+b$ with $a\in A$ and $b\notin A$, and $d(A-a+b,B)$ equals $j-1$, $j$, $j$ or $j+1$ according to whether $(a,b)$ lies in $P\times Q$, $P\times R$, $C\times Q$ or $C\times R$; the neighbours of $B$ are described symmetrically, exchanging $P$ and $Q$. Computing intersections, for $p,p'\in P$, $q,q'\in Q$, $c,c'\in C$ and $r,r'\in R$ we obtain
\begin{align*}
d(A-p+r,\,B-q+r')&=j-1 \text{ if } r=r', &&\text{and } j \text{ otherwise},\\
d(A-c+q,\,B-c'+p)&=j-1 \text{ if } c=c', &&\text{and } j \text{ otherwise},\\
d(A-c+r,\,B-c'+r')&=j \text{ if } (c,r)=(c',r'), &&\text{and } j+1 \text{ or } j+2 \text{ otherwise}.
\end{align*}
Hence every vertex of $\Gamma^*$ has a witness at distance $j-1$ and every vertex of $\Gamma^+$ has a witness at distance $j$, so that $\Gamma^R=\Gamma^1=\Gamma^h=\emptyset$ on both sides. Moreover, $B^{-1}(A,B)$ contains, for each $r\in R$, all edges between $\{A-p+r:p\in P\}$ and $\{B-q+r:q\in Q\}$, and, for each $c\in C$, all edges between $\{A-c+q:q\in Q\}$ and $\{B-c+p:p\in P\}$, so it has a perfect matching; and $A-c+r\mapsto B-c+r$ is a perfect matching of $B^0(A,B)$. Proposition~\ref{prop:drg}, with $d_G=k(n-k)$, $c_j=j^2$ and $b_j=(k-j)(n-k-j)$, gives
\[
\kappa_{\mathrm{LLY}}(A,B)=\frac{k(n-k)+j^2-(k-j)(n-k-j)}{k(n-k)\,j}=\frac{n}{k(n-k)}.\qedhere
\]
\end{proof}

For $n\geq2$, the \emph{halved cube} $\frac12Q_n$ has the vectors of even weight in $\mathbb F_2^n$ as vertices, two of them being adjacent when they differ in exactly two coordinates. It is distance-regular of degree $\binom n2$, and the distance between two vertices $x$ and $y$ is $\frac12|x+y|$; here, for $z\in\mathbb F_2^n$, $\operatorname{supp}(z)$ denotes the set of non-zero coordinates of $z$ and $|z|:=|\operatorname{supp}(z)|$, and $e_1,\dots,e_n$ denote the standard basis vectors of $\mathbb F_2^n$.

\begin{thm}[Halved cubes]\label{thm:halved}
For $n\geq2$, the halved cube $\frac12Q_n$ is strongly tame, and $\kappa_{\mathrm{LLY}}(x,y)=\frac4n$ for all vertices $x\neq y$.
\end{thm}

\begin{proof}
Let $d(x,y)=j$ and $S:=\operatorname{supp}(x+y)$, so that $|S|=2j$. The neighbours of $x$ are the vectors $x+e_a+e_b$ with $a\neq b$, at distance $\frac12|S\,\triangle\,\{a,b\}|$ from $y$; they lie in $\Gamma^g$, $\Gamma^*$ or $\Gamma^+$ according to whether two, one or none of $a,b$ belong to $S$, and similarly for $y$. For $a,c\in S$ and $b\notin S$, the vectors $x+e_a+e_b$ and $y+e_c+e_b$ are at distance $j-1$ whenever $a\neq c$; thus, for each $b\notin S$, the graph $B^{-1}(x,y)$ contains a copy of $K_{2j,2j}$ minus a perfect matching, which has a perfect matching since $2j\geq2$. For $a,b\notin S$, the vectors $x+e_a+e_b$ and $y+e_a+e_b$ are at distance $j$, which gives a perfect matching of $B^0(x,y)$. Hence $\Gamma^R=\Gamma^1=\Gamma^h=\emptyset$, and Proposition~\ref{prop:drg}, with $d_G=\binom n2$, $c_j=\binom{2j}2$ and $b_j=\binom{n-2j}2$, gives $\kappa_{\mathrm{LLY}}(x,y)=\frac{2j(n-1)}{\binom n2 j}=\frac4n$.
\end{proof}

\begin{remark}[Known results]\label{rem:johnson-known}
The values on edges in Theorems~\ref{thm:johnson} and~\ref{thm:halved} appear in~\cite[Table~2]{cushing2020bonnet} and are proved in~\cite[Lemmas~4.2 and~4.3]{cushing2018bonnetarxiv}, the arXiv version of that paper. They coincide with $\frac{2+\lambda}{d_G}$, where $\lambda$ is the number of common neighbours of the two endpoints ($\lambda=n-2$ in $J(n,k)$ and $\lambda=2(n-2)$ in $\frac12Q_n$); this is the largest possible value for an edge of a $d_G$-regular graph whose endpoints have $\lambda$ common neighbours (see, e.g.,~\cite[Proposition~2.7]{cushing2020bonnet} and~\cite{chenhuliuzhang2024amply}), as also follows from Theorem~\ref{thm:savings}, since every saving is at most $2$, and at most $1$ when one of the two vertices lies in $\Gamma^*$. The constancy of the curvature at all pairs can also be derived from the work of Münch: the Johnson graphs and the halved cubes are reflective, so they attain equality in the average-distance bound of~\cite[Theorem~1.1]{munch2022betweenness}; equality forces $\kappa_{\mathrm{LLY}}(x,y)\,d(x,y)$ to equal the sum of the curvatures of the edges of any geodesic from $x$ to $y$, and these graphs are edge-transitive. In the antipodal cases, namely $J(2k,k)$ and $\frac12Q_n$ with $n$ even, it can also be derived from the Bonnet--Myers sharpness of these graphs: \cite[Lemma~5.3 and Theorem~5.9]{cushing2020bonnet} give the common value $\frac{2}{\operatorname{diam}}$ for $\frac{d_G+1}{d_G}\kappa_{1/(d_G+1)}$, which coincides with $\kappa_{\mathrm{LLY}}$ on edges, and the same argument applies to $\kappa_\alpha$ with $\alpha\in[\frac12,1)$. Our proof is independent of these results: it identifies the six layers of every pair and shows that the layer-by-layer coupling is optimal, that is, that these graphs are strongly tame.
\end{remark}

\subsection{Grassmann graphs}\label{sec:grassmann}

For a prime power $q$ and $n>k\geq1$, the \emph{Grassmann graph} $J_q(n,k)$ has the $k$-dimensional subspaces of $\mathbb F_q^n$ as vertices, two of them being adjacent when their intersection has dimension $k-1$; the distance between two vertices $U$ and $W$ is $k-\dim(U\cap W)$. It is the $q$-analogue of $J(n,k)$ and one of the main infinite families of distance-regular graphs~\cite{brouwer1989distance}: its degree is $q[k]_q[n-k]_q$, and its intersection numbers are $c_j=[j]_q^2$ and $b_j=q^{2j+1}[k-j]_q[n-k-j]_q$, where $[m]_q:=\frac{q^m-1}{q-1}$.

\begin{thm}[Grassmann graphs]\label{thm:grassmann}
For every prime power $q$ and all $n>k\geq1$, the Grassmann graph $J_q(n,k)$ is strongly tame, and for $d(U,W)=j\geq1$
\[
\kappa_{\mathrm{LLY}}(U,W)=\frac{q[k]_q[n-k]_q+[j]_q^2-q^{2j+1}[k-j]_q[n-k-j]_q}{q[k]_q[n-k]_q\; j}.
\]
\end{thm}

\begin{proof}
Let $d(U,W)=j\geq1$, and put $C:=U\cap W$ and $S:=U+W$, of dimensions $k-j$ and $k+j$. Write $\mathbb F_q^n=C\oplus P\oplus Q\oplus R$ with $U=C\oplus P$ and $W=C\oplus Q$, and fix bases $z_1,z_2,\dots$ of $C$, $u_1,\dots,u_j$ of $P$, $w_1,\dots,w_j$ of $Q$ and $t_1,t_2,\dots$ of $R$. Let $\mathcal G$ be the group of linear automorphisms $g$ of $\mathbb F_q^n$ with $gU=U$ and $gW=W$; it acts on $J_q(n,k)$ by automorphisms fixing $U$ and $W$. Let $\tau$ be the linear involution exchanging $u_i$ and $w_i$ for every $i$ and fixing $C$ and $R$ pointwise; it is an automorphism exchanging $U$ and $W$, and $\tau\mathcal G\tau=\mathcal G$.

\emph{The neighbours of $U$.} Every neighbour of $U$ has the form $U'=H\oplus\langle v\rangle$, where $H:=U\cap U'$ is a hyperplane of $U$ and $v\notin U$. If $C\subseteq H$, then $H\cap W=C$, so that $\dim(U'\cap W)\in\{k-j,k-j+1\}$, and the vertices with the larger value form $\Gamma^g_W(U)$; if moreover $U'\not\subseteq S$, then $U'\cap S=H$, and hence $U'\cap W=C$. If $C\not\subseteq H$, then $H\cap W=H\cap C$ is a hyperplane of $C$ and $H+W=U+W=S$, so that $\dim(U'\cap W)$ equals $k-j$ if $U'\subseteq S$ and $k-j-1$ otherwise. Hence, writing $H=U\cap U'$, the layer $\Gamma^*_W(U)$ is the disjoint union of
\begin{align*}
X_1&:=\{U':\ C\subseteq H,\ U'\cap W=C,\ U'\subseteq S\},&
X_2&:=\{U':\ C\subseteq H,\ U'\not\subseteq S\},\\
X_3&:=\{U':\ C\not\subseteq H,\ U'\subseteq S\},&
\Gamma^+_W(U)&=X_4:=\{U':\ C\not\subseteq H,\ U'\not\subseteq S\}.
\end{align*}

\emph{Transitivity.} Let $C_0$ be spanned by the $z_i$ with $i\geq2$, and put
\begin{align*}
U_1&:=C\oplus\langle u_2,\dots,u_j,\,u_1+w_1\rangle, & U_2&:=C\oplus\langle u_2,\dots,u_j,\,t_1\rangle,\\
U_3&:=C_0\oplus P\oplus\langle w_1\rangle, & U_4&:=C_0\oplus P\oplus\langle t_1\rangle,
\end{align*}
so that $U_i\in X_i$ whenever $X_i\neq\emptyset$ (note that $X_2=X_4=\emptyset$ if $R=0$, and $X_3=X_4=\emptyset$ if $C=0$). We claim that $\mathcal G$ acts transitively on each $X_i$. Let $U'=H\oplus\langle v\rangle\in X_i$. If $i\in\{1,2\}$, let $H_P$ be a complement of $C$ in $H$ and $u\in U\setminus H$. For $i=1$ we have $v\in S$ and $v\notin H+W$, since otherwise $U'\subseteq H+W$ would give $\dim(U'\cap W)\geq k-j+1$; hence we may take $v=u+w$ with $w\in W\setminus C$. Let $Q'$ be a complement of $C$ in $W$ and $R'$ a complement of $S$, chosen with $w\in Q'$ if $i=1$ and with $v\in R'$ if $i=2$, and fix bases of $Q'$ and $R'$, beginning with $w$ if $i=1$ and with $v$ if $i=2$, respectively. The linear map fixing the $z_i$ and sending $u$ to $u_1$, a basis of $H_P$ to $u_2,\dots,u_j$, the basis of $Q'$ to $w_1,\dots,w_j$ and the basis of $R'$ to $t_1,t_2,\dots$ belongs to $\mathcal G$ and maps $U'$ to $U_i$. If $i\in\{3,4\}$, put $C'_0:=H\cap C$, choose $z\in C\setminus C'_0$ and a complement $P'$ of $C'_0$ in $H$, so that $U=C\oplus P'$; for $i=3$ write $U'=H\oplus\langle w\rangle$ with $w\in W\setminus C$, which is possible since $v\in S=H+W$; in both cases, choose $Q'$, $R'$ and their bases as before, now with $w\in Q'$ if $i=3$ and $v\in R'$ if $i=4$. The linear map sending $z$ to $z_1$, a basis of $C'_0$ to $z_2,z_3,\dots$, a basis of $P'$ to $u_1,\dots,u_j$, and bases of $Q'$ and $R'$ as before, belongs to $\mathcal G$ and maps $U'$ to $U_i$.

\emph{Witnesses.} Since $\tau$ exchanges $U$ and $W$ and normalises $\mathcal G$, the sets $\tau(X_1)$, $\tau(X_2)$, $\tau(X_3)$ are $\mathcal G$-orbits partitioning $\Gamma^*_U(W)$, the set $\tau(X_4)=\Gamma^+_U(W)$ is a $\mathcal G$-orbit, and $|\tau(X_i)|=|X_i|$. Computing in the fixed basis,
\begin{align*}
U_1\cap\tau U_1&=C\oplus\langle u_1+w_1\rangle, & U_2\cap\tau U_2&=C\oplus\langle t_1\rangle,\\
U_3\cap\tau U_3&=C_0\oplus\langle u_1,w_1\rangle, & U_4\cap\tau U_4&=C_0\oplus\langle t_1\rangle,
\end{align*}
so that $d(U_i,\tau U_i)=j-1$ for $i\leq3$ and $d(U_4,\tau U_4)=j$. Consider the bipartite graph between $\Gamma^*_W(U)$ and $\Gamma^*_U(W)$ whose edges are the pairs at distance $j-1$, and the one between $\Gamma^+_W(U)$ and $\Gamma^+_U(W)$ whose edges are the pairs at distance $j$. Lemma~\ref{lem:blocks}, applied with the classes $X_i$ and $\tau(X_i)$ and the bijection $X_i\mapsto\tau(X_i)$, shows that both have perfect matchings. Hence every vertex of $\Gamma^*$ has a witness at distance $j-1$ and every vertex of $\Gamma^+$ has a witness at distance $j$, so that $\Gamma^R$, $\Gamma^1$ and $\Gamma^h$ are empty on both sides, and $B^{-1}$ and $B^0$, which are the two graphs above, have perfect matchings. Proposition~\ref{prop:drg} now gives strong tameness and the formula.
\end{proof}

\begin{remark}\label{rem:grassmann}
Formally setting $q=1$, the formula reduces to $\frac{n}{k(n-k)}$, the value of Theorem~\ref{thm:johnson}, and the matchings used in the proof of Theorem~\ref{thm:johnson} are of the form $U'\mapsto\tau(U')$ for a bijection $\tau$ exchanging $A\setminus B$ and $B\setminus A$. Unlike the Johnson case, for $2\leq k\leq n-2$ the curvature of $J_q(n,k)$ depends on the distance. At adjacent pairs it equals $\frac{2+a_1}{d_G}$, where $a_1$ is the number of common neighbours, the largest possible value for an edge (Remark~\ref{rem:johnson-known}). We have not found these values in the literature.
\end{remark}

\subsection{Folded cubes and Kneser graphs}\label{sec:folded-kneser}

For $n\geq3$, the \emph{folded cube} $\square Q_n$ is obtained from the hypercube $Q_n$ by identifying antipodal vertices. Its vertices are the classes $[x]:=\{x,x+\mathbf 1\}$ of vectors $x\in\mathbb F_2^n$, where $\mathbf 1$ is the all-ones vector, and the neighbours of $[x]$ are the $n$ classes $[x+e_i]$, $1\leq i\leq n$. It is distance-regular of degree $n$ and diameter $\lfloor n/2\rfloor$, and $d([x],[y])=\min\{|x+y|,\,n-|x+y|\}$. For instance, $\square Q_3=K_4$, $\square Q_4=K_{4,4}$, and $\square Q_5$ is the Clebsch graph.

\begin{thm}[Folded cubes]\label{thm:folded}
For $n\geq3$, the folded cube $\square Q_n$ is well-separated, controlled and strongly tame at every pair. If $[x]\neq[y]$ are at distance $j$, then $\kappa_{\mathrm{LLY}}([x],[y])=\frac2n$ for $j<\lfloor n/2\rfloor$, while at the maximal distance $j=\lfloor n/2\rfloor$
\[
\kappa_{\mathrm{LLY}}([x],[y])=\frac4n\quad\text{if } n \text{ is even},\qquad \kappa_{\mathrm{LLY}}([x],[y])=\frac{3m+1}{mn}\quad\text{if } n=2m+1.
\]
\end{thm}

\begin{proof}
Choose representatives with $|x+y|=j\leq n/2$, and put $S:=\operatorname{supp}(x+y)$. The neighbour $[x+e_i]$ is at distance $j-1$ from $[y]$ if $i\in S$; if $i\notin S$, it is at distance $\min\{j+1,\,n-j-1\}$.

If $j<\lfloor n/2\rfloor$, then $j+1\leq n-j-1$, so $|\Gamma^g|=j$ and $|\Gamma^+|=n-j$ on both sides, as in the hypercube, and $[x+e_i]\mapsto[y+e_i]$ ($i\notin S$) is a perfect matching of $B^0$; moreover, $\Gamma^*_{[y]}([x])=\Gamma^*_{[x]}([y])=\emptyset$ and $\Gamma^1=\Gamma^h=\emptyset$. If $n=2m$ and $j=m$, all neighbours lie in $\Gamma^g$. If $n=2m+1$ and $j=m$, the $m$ neighbours $[x+e_i]$ with $i\in S$ lie in $\Gamma^g$ and the $m+1$ others lie in $\Gamma^*$; for $i\neq i'$ outside $S$, the classes $[x+e_i]$ and $[y+e_{i'}]$ are at distance $\min\{m+2,\,m-1\}=m-1$, so $B^{-1}$ contains $K_{m+1,m+1}$ minus a perfect matching, which has a perfect matching, and $\Gamma^+=\emptyset$. In all three cases there are no mixed pairs and $\Gamma^1=\Gamma^h=\emptyset$, so the pair is well-separated and controlled, and also strongly tame. By Corollary~\ref{cor:tame-curvature}, the curvature is $\frac{2j}{nj}=\frac2n$, $\frac{2n}{nm}=\frac4n$ and $\frac{2m+(m+1)}{nm}=\frac{3m+1}{mn}$, respectively.
\end{proof}

For $n\geq5$, the \emph{Kneser graph} $K(n,2)$ has the $2$-subsets of $\{1,\dots,n\}$ as vertices, two of them being adjacent when they are disjoint; as for Johnson graphs, we denote its vertices by capital letters. It is the complement of $J(n,2)$, and it is strongly regular, that is, distance-regular of diameter $2$, of degree $\binom{n-2}2$: two distinct vertices $A,B$ are at distance $1$ if $A\cap B=\emptyset$, and at distance $2$ if $|A\cap B|=1$. The graph $K(5,2)$ is the Petersen graph.

\begin{thm}[Kneser graphs $K(n,2)$]\label{thm:kneser2}
For $n\geq5$, the Kneser graph $K(n,2)$ is strongly tame, and for all vertices $A\neq B$
\[
\kappa_{\mathrm{LLY}}(A,B)=\begin{cases}\dfrac{2+\binom{n-4}{2}}{\binom{n-2}{2}} & \text{if } A\cap B=\emptyset \text{ and } n\geq6,\\[2ex] 0 & \text{if } A\cap B=\emptyset \text{ and } n=5,\\[1ex] \dfrac{n-3}{n-2} & \text{if } |A\cap B|=1.\end{cases}
\]
\end{thm}

\begin{proof}
Let $A=\{1,2\}$. If $B=\{3,4\}$, the common neighbours of $A$ and $B$ are the $\binom{n-4}2$ subsets of $\{5,\dots,n\}$, which form $\Gamma^{-1}$ on both sides, each being its own witness, so that $B^{-1}(A,B)$ contains the identity matching; the remaining neighbours of $A$ other than $B$ are the sets $\{3,z\}$, $\{4,z\}$ with $z\geq5$, which form $\Gamma^+_B(A)$; symmetrically, $\Gamma^+_A(B)$ consists of the sets $\{1,z'\}$, $\{2,z'\}$. Two such sets are adjacent if and only if $z\neq z'$, so for $n\geq6$ every vertex of $\Gamma^+$ lies in $\Gamma^0$ and $B^0(A,B)$ has a perfect matching (for instance $\{3,z\}\mapsto\{1,\sigma(z)\}$, $\{4,z\}\mapsto\{2,\sigma(z)\}$ for a fixed-point-free permutation $\sigma$ of $\{5,\dots,n\}$). If $B=\{1,3\}$, the common neighbours are the $\binom{n-3}2$ subsets of $\{4,\dots,n\}$, which form $\Gamma^g$, and the other neighbours $\{3,z\}$ of $A$ and $\{2,z'\}$ of $B$ ($z,z'\geq4$) form $\Gamma^*$; again they are adjacent if and only if $z\neq z'$, so all of them lie in $\Gamma^{-1}$ and $B^{-1}(A,B)$ has a perfect matching for $n\geq5$. Since $K(n,2)$ is distance-regular with $d_G=\binom{n-2}2$, $c_1=1$, $b_1=2(n-4)$, $c_2=\binom{n-3}2$ and $b_2=0$, Proposition~\ref{prop:drg} gives the stated values. For $n=5$, the sets $\{3,5\}$, $\{4,5\}$ and $\{1,5\}$, $\{2,5\}$ are pairwise at distance $2$, so they form $\Gamma^1$, and $B^1(A,B)$ is a complete bipartite graph $K_{2,2}$; since $\Gamma^{-1}=\Gamma^R=\Gamma^h=\emptyset$, the pair is strongly tame by Remark~\ref{rem:covering}(c), and Corollary~\ref{cor:tame-curvature} gives $\frac{1+1-2}{3}=0$.
\end{proof}

\subsection{Kneser graphs \texorpdfstring{$K(n,k)$}{K(n,k)}}\label{sec:kneser}

For $n\geq2k+1$, the \emph{Kneser graph} $K(n,k)$ has the $k$-subsets of $\{1,\dots,n\}$ as vertices, two of them being adjacent when they are disjoint. Two vertices $A\neq B$ with $s:=|A\cap B|\geq1$ have a common neighbour if and only if $|A\cup B|=2k-s\leq n-k$; hence, for $n\geq3k-1$, the graph has diameter $2$, and $d(A,B)=1$ if $s=0$ and $d(A,B)=2$ otherwise. For $k\geq3$ and $n\geq3k-1$, it is not distance-regular, since two vertices at distance $2$ have $\binom{n-2k+s}{k}$ common neighbours, and its curvature depends on $s$ and not only on the distance.

\begin{thm}[Kneser graphs $K(n,k)$, $n\geq3k$]\label{thm:kneser}
Let $k\geq2$ and $n\geq3k$. Then $K(n,k)$ is strongly tame, and for vertices $A\neq B$ with $s:=|A\cap B|$
\[
\kappa_{\mathrm{LLY}}(A,B)=
\begin{cases}
\dfrac{2+\binom{n-2k}{k}}{\binom{n-k}{k}} & \text{if } s=0,\\[2.5ex]
\dfrac12+\dfrac{\binom{n-2k+s}{k}}{2\binom{n-k}{k}} & \text{if } s\geq1.
\end{cases}
\]
\end{thm}

For $k=2$, this is Theorem~\ref{thm:kneser2} for $n\geq6$.

\begin{proof}
Put $C:=A\cap B$, $P:=A\setminus B$, $Q:=B\setminus A$ and $R:=\{1,\dots,n\}\setminus(A\cup B)$, so that $|C|=s$, $|P|=|Q|=m:=k-s$ and $|R|=r:=n-2k+s\geq k+s$. The permutations of $\{1,\dots,n\}$ preserving $C$, $P$, $Q$ and $R$ are automorphisms fixing $A$ and $B$, and a permutation exchanging $P$ and $Q$ and fixing $C\cup R$ pointwise is an automorphism exchanging $A$ and $B$; in particular the layers are balanced (Lemma~\ref{lem:swap}). The neighbours of $A$ are the $k$-subsets $N=T\cup X$ with $T\subseteq Q$ and $X\subseteq R$, those of $B$ are the $k$-subsets $M=T'\cup Y$ with $T'\subseteq P$ and $Y\subseteq R$, and $N\cap M=X\cap Y$.

If $s=0$, then $\Gamma^g_B(A)=\{B\}$; the common neighbours of $A$ and $B$, those with $T=\emptyset$, form $\Gamma^*_B(A)$ and are their own witnesses; and the neighbours with $\emptyset\neq T\neq Q$ form $\Gamma^+_B(A)$. If $s\geq1$, the common neighbours form $\Gamma^g_B(A)$, the neighbours with $T\neq\emptyset$ form $\Gamma^*_B(A)$, and $\Gamma^+_B(A)=\emptyset$. In both cases, let $L$ be the set of neighbours $N$ of $A$ with $1\leq|T|\leq k-1$, and $L'$ the set of neighbours $M$ of $B$ with $1\leq|T'|\leq k-1$, and let $\mathcal B$ be the bipartite graph between $L$ and $L'$ whose edges are the disjoint pairs. We show that $\mathcal B$ has a perfect matching. Partition $L$ and $L'$ into the classes $L_a$ and $L'_a$ of the vertices with $|X|=a$, resp.\ $|Y|=a$, for $a\in I:=\{\max\{1,s\},\dots,k-1\}$. These classes are orbits of the automorphisms preserving $C$, $P$, $Q$ and $R$, they have the same size $N_a:=\binom{m}{k-a}\binom{r}{a}$ on both sides, and $L_a\sim L'_b$ if and only if $a+b\leq r$. Since the indices adjacent to $a$ form an initial segment of $I$ which shrinks as $a$ grows, the condition of Lemma~\ref{lem:blocks} reduces to
\begin{equation}\label{eq:kneser-hall}
\sum_{a\in I,\ a\geq u}N_a\;\leq\sum_{b\in I,\ b\leq r-u}N_b\qquad\text{for every }u\in I.
\end{equation}
We first note that $N_a\leq N_{r-a}$ whenever $a\in I$ and $a>\frac r2$. Indeed, $r-a\geq r-k+1\geq s+1$, so that $r-a\in I$ if $r-a\leq k-1$ (and $N_{r-a}$ makes sense in any case), and with $i:=k-a$ and $i':=k-r+a$ we have $N_a=\binom{m}{i}\binom{r}{a}$, $N_{r-a}=\binom{m}{i'}\binom{r}{a}$ and $1\leq i<i'\leq m-i$, the last inequality being equivalent to $r\geq k+s$, that is, to $n\geq3k$; since the binomial coefficients $\binom{m}{\cdot}$ are symmetric and unimodal, $\binom{m}{i}\leq\binom{m}{i'}$. Now fix $u\in I$. If $r-u\geq k-1$, the right-hand side of~\eqref{eq:kneser-hall} is $\sum_{b\in I}N_b$. If $r-u<k-1$ and $2u>r$, the map $a\mapsto r-a$ sends $\{a\in I:a\geq u\}$ injectively into $\{b\in I:b\leq r-u\}$, and~\eqref{eq:kneser-hall} follows from $N_a\leq N_{r-a}$. If $r-u<k-1$ and $2u\leq r$, the terms with $u\leq a\leq r-u$ appear on both sides, and the map $a\mapsto r-a$ sends $\{a\in I:a>r-u\}$ injectively into $\{b\in I:b<u\}$, with $a>r-u\geq\frac r2$; again~\eqref{eq:kneser-hall} follows. Hence $\mathcal B$ has a perfect matching.

If $s=0$, then $L=\Gamma^+_B(A)$ and $L'=\Gamma^+_A(B)$, and the edges of $\mathcal B$ are the pairs at distance $1=d(A,B)$; hence $\Gamma^0=\Gamma^+$ and $\Gamma^1=\Gamma^h=\emptyset$ on both sides, and $B^0(A,B)=\mathcal B$ and $B^{-1}(A,B)$, whose edges join each common neighbour to itself, have perfect matchings. If $s\geq1$, then $L=\Gamma^*_B(A)$ and $L'=\Gamma^*_A(B)$, and the edges of $\mathcal B$ are the pairs at distance $1=d(A,B)-1$; hence $\Gamma^R=\emptyset$ on both sides, and $B^{-1}(A,B)=\mathcal B$ has a perfect matching. In both cases $K(n,k)$ is tame at $(A,B)$, with $\Gamma^R=\Gamma^h=\emptyset$ on both sides, and hence strongly tame by Remark~\ref{rem:covering}(c). Corollary~\ref{cor:tame-curvature}, with $d_G=\binom{n-k}{k}$, gives the formula: for $s=0$, $|\Gamma^g|=1$ and $|\Gamma^{-1}|=\binom{n-2k}{k}$, and for $s\geq1$, $|\Gamma^g|=\binom{n-2k+s}{k}$ and $|\Gamma^{-1}|=\binom{n-k}{k}-\binom{n-2k+s}{k}$, while $\Gamma^1=\Gamma^h=\emptyset$ in both cases.
\end{proof}

\begin{proposition}\label{prop:kneser-not-tame}
Let $k\geq3$. In the Kneser graph $K(3k-1,k)$, no pair of vertices $A,B$ with $1\leq|A\cap B|\leq k-2$ is tame.
\end{proposition}

\begin{proof}
In the notation of the previous proof, now $d(A,B)=2$ and $r=k-1+s$. A vertex $N=T\cup X$ of $\Gamma^*_B(A)$ with $|T|=1$, that is, with $|X|=k-1$, is disjoint only from the vertices $M=T'\cup Y$ of $\Gamma^*_A(B)$ with $|Y|\leq r-(k-1)=s$, that is, with $T'=P$ and $|Y|=s$, and from exactly one of them. There are $m\binom{r}{k-1}$ vertices of the first kind and $\binom{r}{s}=\binom{r}{k-1}$ of the second; all of them have witnesses, and hence lie in $\Gamma^{-1}$. Since $m=k-s\geq2$, the vertices of the first kind violate Hall's condition in $B^{-1}(A,B)$, which therefore has no perfect matching.
\end{proof}

For $k=2$ there is no such pair, in accordance with Theorem~\ref{thm:kneser2}. The remaining range $2k+1\leq n\leq3k-2$ is discussed in Section~\ref{sec:open}.

\subsection{Crown graphs and windmill graphs}\label{sec:crown-windmill}

For $n\geq3$, the \emph{crown graph} $S_n^0$ is obtained from $K_{n,n}$ by removing a perfect matching: its vertices are $a_1,\dots,a_n$ and $b_1,\dots,b_n$, with $a_i\sim b_j$ if and only if $i\neq j$. It is the bipartite double cover of $K_n$, and it is distance-regular of degree $n-1$ and diameter $3$: two vertices on the same side are at distance $2$, and $a_i$ and $b_i$ are at distance $3$. For instance, $S_3^0=C_6$ and $S_4^0=Q_3$.

\begin{thm}[Crown graphs]\label{thm:crown}
For $n\geq4$, the crown graph $S_n^0$ is well-separated, controlled and strongly tame at every pair, and $\kappa_{\mathrm{LLY}}(x,y)$ equals $\frac{2}{n-1}$, $\frac{n-2}{n-1}$ and $\frac23$ if $d(x,y)$ equals $1$, $2$ and $3$, respectively.
\end{thm}

\begin{proof}
Permuting the indices and exchanging the two sides are automorphisms of $S_n^0$, so every pair of distinct vertices is equivalent to $\{a_1,b_2\}$, $\{a_1,a_2\}$ or $\{a_1,b_1\}$. Since $S_n^0$ is bipartite, the distance from a neighbour of $x$ to $y$ never equals $d(x,y)$, so $\Gamma^*_y(x)=\Gamma^*_x(y)=\emptyset$ at every pair; in particular, there are no mixed pairs. For the edge $a_1b_2$, we have $\Gamma^g_{b_2}(a_1)=\{b_2\}$ and $\Gamma^g_{a_1}(b_2)=\{a_1\}$, while $\Gamma^+_{b_2}(a_1)=\{b_j:j\geq3\}$ and $\Gamma^+_{a_1}(b_2)=\{a_i:i\geq3\}$; since $b_j\sim a_i$ for $i\neq j$ and $n-2\geq2$, all of them lie in $\Gamma^0$, and $B^0(a_1,b_2)$, which is $K_{n-2,n-2}$ minus a perfect matching, has a perfect matching. For the pair $a_1,a_2$ at distance $2$, the common neighbours $b_j$, $j\geq3$, form $\Gamma^g_{a_2}(a_1)$ and $\Gamma^g_{a_1}(a_2)$, while $\Gamma^+_{a_2}(a_1)=\{b_2\}$ and $\Gamma^+_{a_1}(a_2)=\{b_1\}$; since $d(b_2,b_1)=2$, these two vertices form $\Gamma^0$. For the pair $a_1,b_1$ at distance $3$, all neighbours of $a_1$ lie in $\Gamma^g_{b_1}(a_1)$, and all neighbours of $b_1$ lie in $\Gamma^g_{a_1}(b_1)$. In each case $\Gamma^1=\Gamma^h=\emptyset$ on both sides, so the pair is well-separated, controlled and strongly tame, and Corollary~\ref{cor:tame-curvature} gives $\frac{2}{n-1}$, $\frac{2(n-2)}{2(n-1)}$ and $\frac{2(n-1)}{3(n-1)}$.
\end{proof}

The windmill graphs give a non-regular family to which Theorem~\ref{thm:control} applies at every pair. For $k\geq3$ and $m\geq2$, the \emph{windmill graph} $\mathrm{Wd}(k,m)$ consists of $m$ copies of $K_k$ sharing a single vertex $h$, its centre; the centre has degree $m(k-1)$, and every other vertex has degree $k-1$. The graph $F_m:=\mathrm{Wd}(3,m)$ is the \emph{friendship graph}.

\begin{thm}[Windmill graphs]\label{thm:windmill}
For $k\geq3$ and $m\geq2$, the windmill graph $\mathrm{Wd}(k,m)$ is well-separated and controlled at every pair of distinct vertices, and
\[
\kappa_{\mathrm{LLY}}(v,v')=\frac{k}{k-1},\qquad \kappa_{\mathrm{LLY}}(v,h)=\frac{2-(m-2)(k-2)}{m(k-1)},\qquad \kappa_{\mathrm{LLY}}(v,w)=\frac{1}{k-1},
\]
where $v,v'\neq h$ lie in the same copy of $K_k$ and $v,w$ lie in different copies.
\end{thm}

\begin{proof}
Let $v,v'\neq h$ lie in the same copy. Every neighbour of $v$ other than $v'$ is a common neighbour of $v$ and $v'$, so $\Gamma^g_{v'}(v)=\{v'\}$, the $k-2$ common neighbours form $\Gamma^{-1}_{v'}(v)$ and $\Gamma^{-1}_{v}(v')$, each being its own witness, and $\Gamma^+_{v'}(v)=\Gamma^+_{v}(v')=\emptyset$; symmetrically, $\Gamma^g_{v}(v')=\{v\}$. Hence the pair is well-separated and controlled, and Theorem~\ref{thm:control} gives $\frac{2}{k-1}+\frac{k-2}{k-1}=\frac{k}{k-1}$.

For the edge $vh$, we have $\Gamma^g_h(v)=\{h\}$ and $\Gamma^g_v(h)=\{v\}$, the $k-2$ other vertices of the copy of $v$ form $\Gamma^{-1}_h(v)$ and $\Gamma^{-1}_v(h)$, each being its own witness, and $\Gamma^+_h(v)=\emptyset$, while $\Gamma^+_v(h)$ consists of the $(m-1)(k-1)$ vertices of the other copies. Since $\Gamma^+_h(v)$ is empty, these vertices have no witness, so $\Gamma^+_v(h)=\Gamma^h_v(h)$. They are at distance $2=d(v,h)+1$ from the vertices of $\Gamma^{-1}_h(v)$, so there are no mixed pairs and the pair is well-separated; moreover, $B^{-1}(v,h)$ contains the identity matching of the common neighbours, which saturates the lighter side, so the pair is controlled. Theorem~\ref{thm:control}, with $d_v=k-1$ and $d_h=m(k-1)$, gives
\[
\kappa_{\mathrm{LLY}}(v,h)=\frac1{k-1}+\frac{1-(m-1)(k-1)}{m(k-1)}+\frac{k-2}{m(k-1)}=\frac{2-(m-2)(k-2)}{m(k-1)}.
\]

Finally, let $v,w$ lie in different copies, so that $d(v,w)=2$ and $\Gamma^g_w(v)=\Gamma^g_v(w)=\{h\}$. The other neighbours of $v$ are at distance $2$ from $w$ and from the other neighbours of $w$, and symmetrically; hence they form $\Gamma^R_w(v)$, the other neighbours of $w$ form $\Gamma^R_v(w)$, and $\Gamma^+_w(v)=\Gamma^+_v(w)=\emptyset$. The pair is therefore well-separated and controlled, and Theorem~\ref{thm:control} gives $\frac12\bigl(\frac1{k-1}+\frac1{k-1}\bigr)=\frac1{k-1}$.
\end{proof}

\begin{remark}[Known results]\label{rem:crown-known}
The values on the edges of the folded cubes $\square Q_n$, $n\geq4$, and of the crown graphs are instances of the formula $\frac{2}{d_G}$ for distance-regular graphs of girth $4$~\cite[Theorem~6.2]{cushing2021products}, and the values on the edges of $K(n,2)$, $n\geq6$, coincide with the value $\frac{2+\lambda}{d_G}$ discussed in Remark~\ref{rem:johnson-known}. In the friendship graph $F_m$, the edges through the centre have curvature $\frac{4-m}{2m}$, which is negative for $m\geq5$, although all other edges have curvature $\frac32$; this is consistent with the fact that $F_2$ and $F_3$ are the only friendship graphs with $m\geq2$ whose edges all have positive curvature~\cite{lin2024c4free}. The values at non-adjacent pairs in Theorems~\ref{thm:folded}--\ref{thm:windmill} are, to our knowledge, new.
\end{remark}

\subsection{Paley graphs}\label{sec:paley}

For a prime power $q\equiv1\pmod4$, the \emph{Paley graph} $P(q)$ has the finite field $\mathbb F_q$ with $q$ elements as vertex set, two elements being adjacent when their difference is a nonzero square. We write $\chi$ for the \emph{quadratic character} of $\mathbb F_q$, defined by $\chi(z)=1$ if $z$ is a nonzero square, $\chi(z)=-1$ if $z$ is not a square, and $\chi(0)=0$; it is multiplicative, and $\chi(-1)=1$ since $q\equiv1\pmod4$. Hence $u$ and $v$ are adjacent if and only if $\chi(u-v)=1$, and this relation is symmetric. The graph $P(q)$ is strongly regular, that is, distance-regular of diameter $2$: it has degree $d_G=\frac{q-1}2$, two non-adjacent vertices have $c_2=\frac{q-1}4$ common neighbours, and hence $a_2=d_G-c_2=\frac{q-1}4$. For $q\geq9$, its edges have curvature $\frac{2+\lambda}{d_G}=\frac{q+3}{2(q-1)}$, where $\lambda=\frac{q-5}4$ is the number of common neighbours of two adjacent vertices; this was conjectured in~\cite{bonini2020condensed} for all conference graphs and proved in~\cite{chen2024curvature} (see also~\cite{bonini2026paley}). We now show that its non-adjacent pairs have a curvature independent of $q$, so that the curvature of Paley graphs is known at all pairs.

\begin{thm}[Paley graphs]\label{thm:paley}
For every prime power $q\equiv1\pmod4$, the Paley graph $P(q)$ is strongly tame at every pair of non-adjacent vertices, and $\kappa_{\mathrm{LLY}}(x,y)=\frac34$ for all such pairs.
\end{thm}

\begin{proof}
Let $x,y$ be non-adjacent, so that $d(x,y)=2$. Since $P(q)$ has diameter $2$, the $c_2$ common neighbours of $x$ and $y$ form $\Gamma^g_y(x)$, the other $a_2$ neighbours of $x$ form $\Gamma^*_y(x)=\Gamma(x)\setminus\Gamma(y)$, and $\Gamma^+_y(x)=\emptyset$; similarly, $\Gamma^*_x(y)=\Gamma(y)\setminus\Gamma(x)$ and $\Gamma^+_x(y)=\emptyset$. For $u\in\Gamma^*_y(x)$, let $N(u)$ be the set of neighbours of $u$ in $\Gamma^*_x(y)$, which are the vertices at distance $d(x,y)-1$ from $u$ in $\Gamma^*_x(y)$, and for $S\subseteq\Gamma^*_y(x)$ let $N(S):=\bigcup_{u\in S}N(u)$. We show below that $|N(S)|\geq|S|$ for every $S\subseteq\Gamma^*_y(x)$. By Hall's theorem, there is then a bijection between $\Gamma^*_y(x)$ and $\Gamma^*_x(y)$ matching each vertex with a neighbour. Hence every vertex of $\Gamma^*_y(x)$ and of $\Gamma^*_x(y)$ has a witness, so that $\Gamma^R=\emptyset$ on both sides, and $B^{-1}(x,y)$ has a perfect matching; Proposition~\ref{prop:drg}, with $b_2=0$, then shows that $P(q)$ is strongly tame at $(x,y)$ and $\kappa_{\mathrm{LLY}}(x,y)=\frac{d_G+c_2}{2d_G}=\frac34$.

\emph{Degrees.} For $u\in\Gamma^*_y(x)$ we have
\[
|N(u)|=\frac18\sum_{z\notin\{x,y,u\}}\bigl(1+\chi(z-u)\bigr)\bigl(1+\chi(z-y)\bigr)\bigl(1-\chi(z-x)\bigr).
\]
Expanding the product, the constant term contributes $\frac{q-3}8$. Each of the three sums $\sum_{z\notin\{x,y,u\}}\chi(z-a)$ has absolute value at most $2$, since the corresponding sum over $\mathbb F_q$ vanishes; each of the three sums $\sum_{z\notin\{x,y,u\}}\chi((z-a)(z-a'))$, $a\neq a'$, has absolute value at most $2$, since the corresponding sum over $\mathbb F_q$ equals $-1$; and $\bigl|\sum_{z}\chi((z-x)(z-y)(z-u))\bigr|\leq2\sqrt q$ by Weil's bound~\cite[Theorem~5.41]{lidl1997finite}. Hence $|N(u)|\geq\delta:=\frac{q-15-2\sqrt q}{8}$, and therefore $|N(u)|\geq\lceil\delta\rceil$. The same bound holds for the number of neighbours in $\Gamma^*_y(x)$ of a vertex of $\Gamma^*_x(y)$, since the automorphism $z\mapsto x+y-z$ exchanges $x$ and $y$ (Lemma~\ref{lem:swap}).

\emph{Hall's condition.} Suppose that some $S\subseteq\Gamma^*_y(x)$ satisfies $|N(S)|<|S|=:s$, and let $T:=\Gamma^*_x(y)\setminus N(S)$, so that $t:=|T|\geq a_2-s+1$ and there are no edges between $S$ and $T$. A vertex of $S$ has at least $\lceil\delta\rceil$ neighbours in $N(S)$, so $s\geq\lceil\delta\rceil+1$, and a vertex of $T$ has all its neighbours in $\Gamma^*_y(x)$ outside $S$, so $s\leq a_2-\lceil\delta\rceil$. Since $s\mapsto s(a_2-s+1)$ is concave and takes the same value at both ends of the interval $[\lceil\delta\rceil+1,\,a_2-\lceil\delta\rceil]$, we get $st\geq s(a_2-s+1)\geq(\lceil\delta\rceil+1)(a_2-\lceil\delta\rceil)$. On the other hand, the eigenvalues of the adjacency matrix of $P(q)$ other than $d_G$ are $\frac{-1\pm\sqrt q}2$, so the expander mixing lemma~\cite{alon1988explicit} gives $d_G\,st/q\leq\frac{1+\sqrt q}2\sqrt{st}$, that is, $st\leq\bigl(\frac{q(1+\sqrt q)}{q-1}\bigr)^2$. For $q\geq85$ we have $(\lceil\delta\rceil+1)(a_2-\lceil\delta\rceil)>\bigl(\frac{q(1+\sqrt q)}{q-1}\bigr)^2$: for $q\geq162$ this follows from $\delta\geq\frac q{16}$ and $a_2-\lceil\delta\rceil\geq\frac q8$, which give $(\lceil\delta\rceil+1)(a_2-\lceil\delta\rceil)>\frac{q^2}{128}>\frac{6q}5>\bigl(\frac{q(1+\sqrt q)}{q-1}\bigr)^2$, and the remaining values $85\leq q<162$ are checked directly by evaluating both sides numerically for the ten prime powers $q\equiv1\pmod4$ in this range. This contradiction proves Hall's condition for $q\geq85$. For the prime powers $q\equiv1\pmod4$ with $q<85$, namely $q\in\{5,9,13,17,25,29,37,41,49,53,61,73,81\}$, we verified by computer that Hall's condition holds (see the paragraph on computations in Section~\ref{sec:further}); since the maps $z\mapsto az+c$, with $a$ a non-zero square, are automorphisms acting transitively on the ordered pairs of non-adjacent vertices, it suffices to check one pair for each $q$.
\end{proof}

As in the work of Chen, Liu and Zhang on adjacent pairs~\cite{chen2024curvature}, the key point is the existence of a perfect matching between parts of the two neighbourhoods; our proof of it for non-adjacent pairs uses character sums and the expander mixing lemma.

\section{Examples}\label{sec:examples}

We first collect the closed formulas that follow from our results for some elementary families, and then classify a selection of further graphs pair by pair.

\subsection{Families with explicit curvature formulas}\label{sec:families}
Closed formulas at all pairs for trees and unicyclic graphs were obtained in Section~\ref{sec:firstex}, and for the Hamming, Johnson, halved-cube, Grassmann, folded-cube, Kneser ($K(n,k)$ with $n=2k+1=5$ or $n\geq3k$), crown and windmill graphs in Section~\ref{sec:drg}, as well as at the non-adjacent pairs of the Paley graphs. Our results also give the curvature of several elementary graphs. By Proposition~\ref{prop:drg}, $\kappa_{\mathrm{LLY}}\equiv\frac{n}{n-1}$ on $K_n$, and on $K_{n,n}$ the curvature equals $\frac2n$ on edges and $1$ at distance $2$. For $m\neq n$, the complete bipartite graph $K_{m,n}$ is well-separated and controlled at every pair, and Theorem~\ref{thm:control} gives $\frac{2}{\max\{m,n\}}$ on edges and $1$ at distance $2$. The complete balanced multipartite graph $K_m\circ\overline{K_s}$, with $m$ parts of size $s$, has curvature $\frac{ms-2s+2}{(m-1)s}$ at pairs in different parts and $1$ at pairs in the same part, by Theorem~\ref{thm:lex-curv}. Regular trees, including $\mathbb Z$, are strongly tame, and hence so is $\mathbb Z^n$ (Proposition~\ref{prop:tame-product}), whose curvature vanishes at every pair by Corollary~\ref{thm:trees} and Theorem~\ref{thm:tame-product}; a finite regular unicyclic graph is a cycle. Finally, the lexicographic product $C_m\circ C_n$ of two cycles is strongly tame if $n=3$, or if $m\in\{3,4\}$ and $n\leq5$, while it is not tame if $m\geq5$ and $n\in\{4,5\}$ (Theorem~\ref{thm:lex} and Remark~\ref{rem:lex-conditions}); its curvature is then given by Theorem~\ref{thm:lex-curv}.

\subsection{Further examples}\label{sec:further}
Table~\ref{tab:examples} classifies pair by pair a selection of graphs which are not covered by the families above: vertex-transitive graphs without product structure, two planar lattices, a strongly regular graph and graphs with few or no symmetries. For each graph, the columns WS+C, T and ST indicate whether it is well-separated and controlled, tame and strongly tame at every pair of distinct vertices (``yes''), or at how many of them ($a/b$); for the lattices, we considered, in a sufficiently large torus, the pairs formed by a fixed vertex and a vertex at the indicated distances. The last column lists the curvatures at each distance $d$, several values at the same distance corresponding to non-equivalent pairs. Unmarked values arise only at strongly tame pairs and follow from Corollary~\ref{cor:tame-curvature}; a mark after a value indicates the kinds of pairs at which it arises: (C) strongly tame pairs, (W) pairs that are well-separated and controlled but not strongly tame (Theorem~\ref{thm:control}), and (S) pairs where neither result applies (Theorem~\ref{thm:savings}), combined marks such as (C/S) indicating several kinds. The numbers in superscript refer to the observations below. All classifications and values were computed by computer, and every value was cross-checked against an exact linear-programming computation of the Wasserstein distance. \emph{Computations.} The layers, the bipartite graphs $B^i$, the perfect matchings, the covering condition and the curvatures in this section, in Section~\ref{sec:open} and in the proof of Theorem~\ref{thm:paley} were computed with exact rational arithmetic; the code is available from the authors upon request.

\begin{table}[!htbp]
\centering\footnotesize\setlength{\tabcolsep}{3pt}\renewcommand{\arraystretch}{1.15}
\begin{tabular}{|>{\raggedright\arraybackslash}p{3.5cm}|c|c|c|c|>{\raggedright\arraybackslash}p{5.6cm}|}
\hline
\textbf{Graph} & \textbf{$n$, deg.} & \textbf{WS+C} & \textbf{T} & \textbf{ST} & \textbf{$\kappa_{\mathrm{LLY}}$ by distance $d$} \\ \hline
Antiprism $C_{10}(1,2)$\textsuperscript{(1)} & 10, 4 & 5/45 & yes & yes & $d{=}1$: $\frac14,\frac12$; $d{=}2$: $\frac12$; $d{=}3$: $\frac23$ \\ \hline
Circulant $C_{12}(1,5)$\textsuperscript{(4)} & 12, 4 & 42/66 & 42/66 & 42/66 & $d{=}1$: $0$ (S); $d{=}2$: $\frac12,1$; $d{=}3$: $\frac23$ \\ \hline
Cuboctahedron\textsuperscript{(1)} & 12, 4 & 18/66 & yes & yes & $d{=}1$: $\frac14$; $d{=}2$: $\frac12$; $d{=}3$: $\frac23$ \\ \hline
Dürer $GP(6,2)$\textsuperscript{(4)} & 12, 3 & 30/66 & yes & 48/66 & $d{=}1$: $0,\frac23$; $d{=}2$: $\frac16,\frac12$ (C/S); $d{=}3$: $\frac29,\frac49$ (C/S); $d{=}4$: $\frac12$ \\ \hline
Triangular lattice\textsuperscript{(1),(3)} & $\infty$, 6 & 36/60 & yes & yes & $0$ at $d=1,\dots,4$ \\ \hline
Hexagonal lattice\textsuperscript{(3)} & $\infty$, 3 & yes & yes & yes & $d{=}1$: $-\frac23$; $d{=}2$: $0$; $d{=}3$: $-\frac29,\frac29$; $d{=}4$: $0$; $d{=}5$: $-\frac2{15},\frac2{15}$ \\ \hline
Shrikhande graph\textsuperscript{(1),(2)} & 16, 6 & 72/120 & yes & yes & $d{=}1$: $\frac13$; $d{=}2$: $\frac23$ \\ \hline
Frucht graph\textsuperscript{(4)} & 12, 3 & 39/66 & 62/66 & 50/66 & $d{=}1$: $-\frac23,-\frac13,0,\frac13,\frac23,1$; $d{=}2$: $0$ (C/W), $\frac16$ (C/S), $\frac13$ (C/S), $\frac12$ (C/S); $d{=}3$: $\frac13$ (C/S/W), $\frac49$ (C/S); $d{=}4$: $\frac12$ \\ \hline
Wheel $W_7$\textsuperscript{(4)} & 7, $\{3,6\}$ & 9/21 & 15/21 & 15/21 & $d{=}1$: $\frac23$ (C/S); $d{=}2$: $\frac23$ \\ \hline
\end{tabular}
\caption{Pair-by-pair classification of further graphs. The antiprism, the circulant, the cuboctahedron and the Shrikhande graph are vertex-transitive; the Dürer graph has two orbits of vertices; the Frucht graph has no non-trivial automorphism.}\label{tab:examples}
\end{table}

\paragraph{Observations.}
\begin{enumerate}[(1)]
\item \emph{Strong tameness is much more common than well-separation.} In the antiprism $C_{10}(1,2)$ and the cuboctahedron most pairs are not well-separated, and in the Shrikhande graph and the triangular lattice about $40\%$ of the pairs are not; nevertheless, every pair of these graphs is strongly tame, and the same happens for the Johnson, the halved-cube graphs and at the non-adjacent pairs of the Paley graphs of Section~\ref{sec:drg}. In these cases Corollary~\ref{cor:tame-curvature} gives the exact curvature where Theorem~\ref{thm:control} cannot be applied.
\item \emph{Shrikhande versus rook graph.} The Shrikhande graph and the rook graph $K_4\square K_4=H(2,4)$ are strongly regular with the same parameters $(16,6,2,2)$, but their edge curvatures differ ($\frac13$ versus $\frac23$). This is the known example of~\cite{bonini2020condensed} showing that no formula depending only on the parameters exists in girth $3$; here it follows directly from counting layers.
\item \emph{Planar lattices.} In the hexagonal lattice the curvatures at distances $3$ and $5$ come in pairs of opposite sign ($\pm\frac29$ and $\pm\frac2{15}$), and they vanish at the even distances considered, in agreement with the values $\pm\frac{2}{21}$ at distance $7$ computed in~\cite[\S7.1]{cushing2019long}. The triangular lattice has curvature $0$ at all distances considered, as does the square lattice $\mathbb Z^2$ (Section~\ref{sec:families}).
\item \emph{Pairs where the layer formula is not available.} In $C_{12}(1,5)$ the edges are not even tame, and their curvature ($0$) only follows from Theorem~\ref{thm:savings}. The Dürer and Frucht graphs contain pairs which are tame but not strongly tame, and in the wheel $W_7$ the pairs formed by the hub and a rim vertex are neither tame (their degrees differ) nor well-separated and controlled; at all these pairs the curvature has to be computed from Theorem~\ref{thm:savings}.
\end{enumerate}

\section{Open Problems}\label{sec:open}

We close with two questions suggested by computer experiments. All values mentioned below were computed exactly, by linear programming and bipartite matching, at all pairs of vertices; since the graphs involved are vertex-transitive, it suffices to consider the pairs containing a fixed vertex.

\paragraph{Kneser graphs.} Theorems~\ref{thm:kneser2} and~\ref{thm:kneser} give the curvature of the Kneser graphs $K(n,k)$ at all pairs for $n\geq3k$ (and for $K(5,2)$), and Proposition~\ref{prop:kneser-not-tame} shows that the counting method does not apply to all pairs when $n=3k-1$ and $k\geq3$; the curvature of these graphs at their non-tame pairs remains to be determined. In the remaining range $2k+1\leq n\leq3k-2$, which is non-empty for $k\geq3$, the diameter exceeds $2$ and the behaviour is irregular: the odd graphs $O_k:=K(2k-1,k-1)$ with $k=4,5,6$ and $K(10,4)$ are strongly tame, and $K(12,5)$, $K(13,6)$ and $K(14,6)$ are tame, whereas $K(13,5)$, $K(15,6)$ and $K(16,6)$ have pairs which are not tame. The odd graphs are $k$-regular and distance-regular, $O_3$ being the Petersen graph, and their curvature may change sign with the distance: in $O_6$ it equals $-\frac43,\frac16,-\frac29,\frac16,\frac3{10}$ at distances $1,\dots,5$, so that the phenomenon observed for the hexagonal lattice (Section~\ref{sec:further}) also occurs in finite distance-regular graphs.

\begin{question}\label{q:kneser}
For which $n$ and $k$ with $2k+1\leq n\leq3k-2$ is the Kneser graph $K(n,k)$ tame, or strongly tame, at every pair?
\end{question}

\paragraph{Distance-transitive graphs.} By Lemma~\ref{lem:swap}, the layers of a distance-transitive graph are balanced at every pair, and by Corollary~\ref{cor:cubic-swap} the cubic ones are tame. More generally, Lemma~\ref{lem:blocks}, applied to the orbits of the stabiliser of $x$ and $y$, shows that a distance-transitive graph is tame at $(x,y)$ as soon as each such orbit in $\Gamma^i_y(x)$, $i\in\{-1,0,1\}$, contains a vertex with a witness in its image under an automorphism exchanging $x$ and $y$; this is how Theorem~\ref{thm:grassmann} was proved, but we do not know whether it always holds. All the distance-transitive graphs we tested are tame, although strong tameness may fail (Example~\ref{ex:dodecahedron}); besides the families of Section~\ref{sec:drg}, they include the bilinear forms graphs of $2\times2$ matrices over $\mathbb F_2$ and $\mathbb F_3$ and of $2\times3$ and $3\times3$ matrices over $\mathbb F_2$, the alternating forms graphs of $4\times4$ and $5\times5$ matrices over $\mathbb F_2$, the Hoffman--Singleton graph and the doubled odd graphs on $70$ and $252$ vertices. Vertex-transitivity alone does not suffice: the pancake graph on the permutations of $\{1,\dots,5\}$, two of them being adjacent when one is obtained from the other by reversing an initial segment of length at least $2$, is vertex-transitive but has pairs which are not tame.

\begin{question}\label{q:dt}
Is every distance-transitive graph tame?
\end{question}

\section*{Acknowledgements and AI usage declaration}
\paragraph{Acknowledgements.} Both authors were partially supported by ANID FONDECYT Regular grant No.1210462
and M.P. was partially supported by the Centro Nacional de Inteligencia Artificial (CenIA), ANID Basal Center FB210017.

\paragraph{Use of generative AI.}
The authors used Claude (Anthropic, model Claude Opus 5.5) at several
stages of this work. On the mathematical side, it was used to check
intermediate steps in the computations, locate references for known
results, propose classes of graphs to include as examples, and help
prepare and cross-check the entries of Table~\ref{tab:examples}. On the
editorial side, it was used to review the manuscript and propose lists of
errors and points to improve, to polish and shorten several proofs, and to
improve the language and \LaTeX{} presentation. All statements, proofs and
computations were independently verified by the authors, and all
references were checked against the original sources. The authors take
full responsibility for the content of this article.

\appendix
\section{Proof of Theorems~\ref{thm:lex} and~\ref{thm:lex-curv}}\label{app:lex}

\begin{proof}[Proof of Theorems~\ref{thm:lex} and~\ref{thm:lex-curv}]
We first prove Theorem~\ref{thm:lex}; along the way we compute the layers of all pairs, which will also be used in the proof of Theorem~\ref{thm:lex-curv}. Let $G$ be a tame graph and let $(x_1,y_1)$ and $(x_2,y_2)$ be two distinct vertices in $G\circ H$. By the definition of $G\circ H$, the neighbourhood of a vertex $(g,h)$ is given by
$$\Gamma(g,h)=\{g\}\times \Gamma(h)\cup \Gamma(g)\times V_H,$$
which makes $G\circ H$ an $N$-regular graph. Since $G$ is tame (and connected, with at least one edge), Lemma \ref{lem:lex-dist} reduces to:
$$d_{G\circ H}((x_1,y_1),(x_2,y_2)) = \begin{cases}
        d_G(x_1,x_2) & \text{if } x_1\neq x_2,\\
        \min\{d_H(y_1,y_2),2\} & \text{if } x_1=x_2.
    \end{cases}$$
We write $D:=d_{G\circ H}((x_1,y_1),(x_2,y_2))$ and use the following \emph{metric argument}: if $g'\in\Gamma(x_2)$ and $g''\in\Gamma(x_1)$ are distinct, then $d_{G\circ H}((g',h),(g'',h'))=d_G(g',g'')$ for all $h,h'\in V_H$; and $g'=g''$ can only happen for a common neighbour of $x_1$ and $x_2$, which belongs to $\Gamma^g$ if $d_G(x_1,x_2)=2$ and to $\Gamma^{-1}$ if $d_G(x_1,x_2)=1$. In particular, the layers containing the vertices of $\Gamma(x_1)\times V_H$ and $\Gamma(x_2)\times V_H$ outside these common neighbours, and their witnesses, are determined by distances in $G$. We consider the partitions corresponding to $\Gamma(x_2,y_2)$ and, analogously, those of $\Gamma(x_1,y_1)$, analyzing the following cases.

\begin{enumerate}
    \item $d_G(x_1,x_2)\geq 2$: For the vertices in $\Gamma(x_2)\times V_H$, the metric argument shows that the layers containing them, and their witnesses, are determined by distances in $G$. In addition, the vertices of $\{x_2\}\times \Gamma(y_2)$ are at distance $d_G(x_1,x_2)=D$ from the vertex $(x_1,y_1)$, so they belong to $\Gamma^*_{(x_1,y_1)}(x_2,y_2)$, and they are at distance at least $D$ from every vertex of $\Gamma_{(x_2,y_2)}^*(x_1,y_1)$; hence they belong to $\Gamma^R$. Therefore,
    $$\Gamma_{(x_1,y_1)}^i(x_2,y_2)=\Gamma_{x_1}^i(x_2)\times V_H\quad \forall i\in\{g,h,-1,0,1\},$$
    $$\Gamma_{(x_1,y_1)}^{R}(x_2,y_2)=\{x_2\}\times \Gamma(y_2)\cup\Gamma_{x_1}^{R}(x_2)\times V_H.$$
    Moreover, $B^{i}((x_1,y_1),(x_2,y_2))$ is obtained from $B^{i}(x_1,x_2)$ by replacing every vertex by $|V_H|$ copies and every edge by all edges between the corresponding copies. Hence, if $B^{i}(x_1,x_2)$ admits a perfect matching for each $i\in\{-1,0,1\}$, then the graph $B^{i}((x_1,y_1),(x_2,y_2))$ also admits a perfect matching for each $i\in\{-1,0,1\}$. If $C^{\pm1}$ are covers witnessing the covering condition for $G$ at $(x_1,x_2)$, then the sets of copies $C^{\pm1}\times V_H$ are minimum vertex covers of $B^{\pm1}((x_1,y_1),(x_2,y_2))$; the mixed pairs between vertices of $\Gamma(x_1)\times V_H$ and $\Gamma(x_2)\times V_H$ are exactly the copies of the mixed pairs of $G$, and the vertices of $\{x_2\}\times\Gamma(y_2)$ belong to no mixed pair, since they are at distance $d_G(x_2,v)=D+1$ from every vertex $(v,h)\in\Gamma^+_{(x_2,y_2)}(x_1,y_1)$ (and symmetrically for $\{x_1\}\times\Gamma(y_1)$). Thus the covering condition holds for $G\circ H$.

    \item $d_G(x_1,x_2)=1$: Since $x_1$ and $x_2$ are neighbours, $\Gamma_{(x_1,y_1)}^R(x_2,y_2)=\emptyset$. Thus, we obtain the following equalities:
    \begin{align*}
        \Gamma_{(x_1,y_1)}^*(x_2,y_2)&=\Gamma_{(x_1,y_1)}^{-1}(x_2,y_2)\\
        &=\Gamma(x_1,y_1)\cap\Gamma(x_2,y_2)\\
        &= (\{x_1\}\times \Gamma(y_1)\cup \Gamma(x_1)\times V_H)\cap (\{x_2\}\times \Gamma(y_2)\cup \Gamma(x_2)\times V_H)\\
        &= (\{x_1\}\times \Gamma(y_1))\cup (\{x_2\}\times \Gamma(y_2))\cup(\Gamma(x_1)\cap\Gamma(x_2))\times V_H\\
        &= (\{x_1\}\times \Gamma(y_1))\cup (\{x_2\}\times \Gamma(y_2))\cup \left(\Gamma_{x_1}^{-1}(x_2)\times V_H\right).
    \end{align*}
    The same set is obtained for $\Gamma_{(x_2,y_2)}^{-1}(x_1,y_1)$. Since $D-1=0$, the graph $B^{-1}$ of this pair is the perfect matching joining the two copies of each common neighbour. For the $\Gamma^+$ sets, we have the following decomposition:
    \begin{align*}
        \Gamma_{(x_1,y_1)}^+(x_2,y_2)&=\left[\Gamma(x_2,y_2)\setminus\Gamma(x_1,y_1)\right]\setminus\{(x_1,y_1)\}\\
        &= \bigl[(\{x_2\}\times\Gamma(y_2)\cup \Gamma(x_2)\times V_H)\\
        &\qquad\setminus(\{x_1\}\times\Gamma(y_1)\cup \Gamma(x_1)\times V_H)\bigr]\setminus\{(x_1,y_1)\}\\
        &= \left[\Gamma(x_2)\times V_H\setminus(\{x_1\}\times \Gamma(y_1)\cup \Gamma(x_1)\times V_H)\right]\setminus\{(x_1,y_1)\}\\
        &= [\Gamma(x_2)\setminus(\Gamma(x_1)\cup\{x_1\})]\times V_H\\
        &\qquad\cup \{x_1\}\times [V_H\setminus(\Gamma(y_1)\cup\{y_1\})]\\
        &= \Gamma_{x_1}^+(x_2)\times V_H\cup \{x_1\}\times [V_H\setminus(\Gamma(y_1)\cup\{y_1\})].
    \end{align*}
    Write $A:=\{x_1\}\times [V_H\setminus(\Gamma(y_1)\cup\{y_1\})]$ and $A':=\{x_2\}\times [V_H\setminus(\Gamma(y_2)\cup\{y_2\})]$; by the same decomposition, $A'\subseteq\Gamma^+_{(x_2,y_2)}(x_1,y_1)$. Since $H$ is $n$-regular, $|A|=|A'|=|V_H|-n-1$. The distance between $A$ and $A'$ is $1$, which implies that $A\subseteq \Gamma_{(x_1,y_1)}^0(x_2,y_2)$. Moreover, every vertex $(v,h)$ with $v\in\Gamma^+_{x_1}(x_2)\subseteq\Gamma(x_2)$ is adjacent to every vertex of $A'$. We distinguish two cases.
    \begin{enumerate}[(2.1)]
    \item $|V_H|>n+1$, so that $H\neq K_{n+1}$ and hence, by the hypothesis of Theorem~\ref{thm:lex} (respectively, of part (b) of Theorem~\ref{thm:lex-curv}), (L2) holds. Then $A'\neq\emptyset$, every vertex of $\Gamma^+_{x_1}(x_2)\times V_H$ has a witness in $A'$ at distance $1=D$, and therefore
    $$\Gamma_{(x_1,y_1)}^0(x_2,y_2)=\Gamma_{x_1}^+(x_2)\times V_H\cup A=\Gamma_{x_1}^0(x_2)\times V_H\cup A,$$
    $$\Gamma_{(x_1,y_1)}^1(x_2,y_2)=\Gamma_{(x_1,y_1)}^h(x_2,y_2)=\emptyset,$$
    where we used $\Gamma^+_{x_1}(x_2)=\Gamma^0_{x_1}(x_2)$, by (L2). The vertices of $A$ and $A'$ are all adjacent to each other, which allows for a perfect matching between them; combining it with copies of a perfect matching of $B^0(x_1,x_2)$, we deduce that $B^0((x_1,y_1),(x_2,y_2))$ admits a perfect matching. Since $\Gamma^R=\Gamma^h=\emptyset$ on both sides, the covering condition holds by Remark~\ref{rem:covering}(c).
    \item $H=K_{n+1}$. Then $A=A'=\emptyset$ and, by the metric argument, the layers of $\Gamma^+$ are inherited from $G$:
    $$\Gamma_{(x_1,y_1)}^i(x_2,y_2)=\Gamma_{x_1}^i(x_2)\times V_H\quad\forall i\in\{0,1,h\},$$
    and $B^0$, $B^1$ are obtained from $B^0(x_1,x_2)$, $B^1(x_1,x_2)$ by replacing vertices by copies, so they admit perfect matchings. For the covering condition, let $C^{\pm1}_G$ be covers witnessing it for $G$ at $(x_1,x_2)$. The common neighbours of $(x_1,y_1)$ and $(x_2,y_2)$ are the vertices $(x_1,y')$ with $y'\neq y_1$, the vertices $(x_2,y'')$ with $y''\neq y_2$, and the vertices $(c,h)$ with $c\in\Gamma^{-1}_{x_1}(x_2)$. Let $C^{-1}$ contain the copy in $\Gamma(x_2,y_2)$ of each $(x_1,y')$, the copy in $\Gamma(x_1,y_1)$ of each $(x_2,y'')$, and, for each $(c,h)$, the copy corresponding to the copy of $c$ in $C^{-1}_G$; and let $C^1:=C^1_G\times V_H$. These are minimum vertex covers. A mixed pair of the product with no endpoint in $\Gamma^0$ joins a vertex $(u,h)$, with $u\in\Gamma^1_{x_2}(x_1)\cup\Gamma^h_{x_2}(x_1)$, to a common neighbour adjacent to it (or the symmetric configuration). This common neighbour is either $(x_1,y')$, whose copy in $\Gamma(x_2,y_2)$ lies in $C^{-1}$, or $(c,h')$ with $u\sim c$; in the latter case $(u,c)$ is a mixed pair of $G$, so either $u\in C^1_G$ or the copy of $c$ in $\Gamma(x_2)$ lies in $C^{-1}_G$, and the pair is covered. (It cannot be $(x_2,y'')$, since $u\not\sim x_2$.)
    \end{enumerate}
    
    \item $x_1=x_2$, $y_1\in V_{H_j}$, $y_2\in V_{H_k}$ with $j\neq k$: Since $H_j\cap H_k=\emptyset$, we have
    $$\Gamma_{(x_1,y_1)}^g(x_2,y_2)=\Gamma(x_2)\times V_H.$$
    Furthermore, $d_{G\circ H}((x_1,y_1),(x_2,y_2))=2$, and the vertices of $\{x_2\}\times\Gamma(y_2)$ are at distance 2 from $(x_1,y_1)$ and from all the vertices of $\{x_1\}\times\Gamma(y_1)$, so 
    $$\Gamma_{(x_1,y_1)}^R(x_2,y_2)=\{x_2\}\times\Gamma(y_2),$$
    $$\Gamma^+_{(x_1,y_1)}(x_2,y_2)=\emptyset.$$
    Since there are no elements in the sets $\Gamma^i$ for $i\in\{-1,0,1\}$, the graphs $B^i$ of this pair vacuously admit a perfect matching, and since $\Gamma^+=\emptyset$ there are no mixed pairs.

    \item $x_1=x_2$, $d_H(y_1,y_2)=1$: In this case, $\Gamma_{(x_1,y_1)}^g(x_2,y_2)=\{(x_1,y_1)\}$. Given that $(x_1,y_1)$ and $(x_2,y_2)$ are neighbours, $\Gamma_{(x_1,y_1)}^R(x_2,y_2)=\emptyset$, meaning
    \begin{align*}
        \Gamma_{(x_1,y_1)}^*(x_2,y_2)&=\Gamma_{(x_1,y_1)}^{-1}(x_2,y_2)\\
        &=\Gamma(x_1,y_1)\cap\Gamma(x_2,y_2)\\
        &=(\{x_1\}\times \Gamma(y_1)\cup \Gamma(x_1)\times V_H)\cap(\{x_2\}\times \Gamma(y_2)\cup \Gamma(x_2)\times V_H)\\
        &= \{x_1\}\times (\Gamma(y_1)\cap\Gamma(y_2))\cup (\Gamma(x_1)\times V_H)\\
        &= \{x_1\}\times \Gamma_{y_1}^{-1}(y_2)\cup (\Gamma(x_1)\times V_H).
    \end{align*}
    We obtain the same vertices for $\Gamma_{(x_2,y_2)}^{-1}(x_1,y_1)$, ensuring a perfect matching exists in $B^{-1}((x_1,y_1),(x_2,y_2))$. On the other hand, $\Gamma_{(x_1,y_1)}^+(x_2,y_2)=\{x_1\}\times\Gamma_{y_1}^+(y_2)$, and distances between such vertices are distances in $H_j$ (truncated at $2$). We claim that $\Gamma^h_{y_1}(y_2)=\Gamma^h_{y_2}(y_1)=\emptyset$. Indeed, since $H_j$ is regular and tame at $(y_1,y_2)$, the sets $\Gamma^+_{y_1}(y_2)\setminus\Gamma^0_{y_1}(y_2)$ and $\Gamma^+_{y_2}(y_1)\setminus\Gamma^0_{y_2}(y_1)$ have the same cardinality; if they are non-empty, any two vertices $a,a'$ taken from them satisfy $d_H(a,a')\leq\operatorname{diam}(H_j)\leq2$, $d_H(a,a')\neq1$ (otherwise $a,a'\in\Gamma^0$) and $a\neq a'$, so $d_H(a,a')=2=d_H(y_1,y_2)+1$ and both belong to $\Gamma^1$. Thus,
    $$\Gamma_{(x_1,y_1)}^0(x_2,y_2)=\{x_1\}\times\Gamma_{y_1}^0(y_2),\qquad \Gamma_{(x_1,y_1)}^1(x_2,y_2)=\{x_1\}\times\Gamma_{y_1}^1(y_2),$$
    $$\Gamma_{(x_1,y_1)}^h(x_2,y_2)=\emptyset.$$
    Since $B^i(y_1,y_2)$ admits a perfect matching for $i\in\{0,1\}$ (because $H_j$ is tame), $B^i((x_1,y_1),(x_2,y_2))$ also admits a perfect matching for $i\in\{0,1\}$. Since $\Gamma^R=\Gamma^h=\emptyset$ on both sides, the covering condition holds by Remark~\ref{rem:covering}(c); the same argument applied in $H_j$ shows that $H_j$ is strongly tame at $(y_1,y_2)$.
    
    \item $x_1=x_2$, $d_H(y_1,y_2)=2$: We calculate the following:
    $$\Gamma_{(x_1,y_1)}^{g}(x_2,y_2)=\Gamma(x_1,y_1)\cap\Gamma(x_2,y_2) = (\{x_1\}\times \Gamma_{y_1}^g(y_2))\cup (\Gamma(x_1)\times V_H),$$
    $$\Gamma_{(x_1,y_1)}^{*}(x_2,y_2) = \{x_1\}\times \Gamma_{y_1}^*(y_2).$$
    From this last decomposition, we observe that $\Gamma_{(x_1,y_1)}^{-1}(x_2,y_2) = \{x_1\}\times \Gamma_{y_1}^{-1}(y_2)$ and $\Gamma_{(x_1,y_1)}^{R}(x_2,y_2) = \{x_1\}\times \Gamma_{y_1}^{R}(y_2)$. Since $B^{-1}(y_1,y_2)$ admits a perfect matching, $B^{-1}((x_1,y_1),(x_2,y_2))$ also admits one. Finally, as $\operatorname{diam}(H_j)\leq 2$ and $d_H(y_1,y_2)=2$, we have $\Gamma_{(x_1,y_1)}^+(x_2,y_2)=\emptyset$, meaning $B^{i}((x_1,y_1),(x_2,y_2))$ vacuously admits a perfect matching for $i\in\{0,1\}$, and there are no mixed pairs (in $G\circ H$ and in $H_j$).
\end{enumerate}

Since, in every case, $B^{i}((x_1,y_1),(x_2,y_2))$ admits a perfect matching for each $i\in\{-1,0,1\}$, we conclude by Lemma~\ref{lem:tame2} that $G\circ H$ is tame, and it is strongly tame if $G$ is. Note also that, by cases 4 and 5, every pair of vertices in the same component of $H$ is strongly tame, so that $\kappa^H_{\mathrm{LLY}}=\widehat\kappa^H$, and that the pairs considered in cases 3--5 are strongly tame in $G\circ H$ even if $G$ is only tame.

The curvatures are obtained by determining the cardinality of each set $\Gamma_{(x_1,y_1)}^i(x_2,y_2)$ for $i\in\{g,R,h,-1,0,1\}$, computing the layer curvature, and subsequently applying Corollary \ref{cor:tame-curvature}. Below, $N_{\ast}$ denotes the numerator $|\Gamma^g_y(x)|+|\Gamma^g_x(y)|-|\Gamma^h_y(x)|-|\Gamma^h_x(y)|+|\Gamma^{-1}|-|\Gamma^1|$ of the layer curvature in the corresponding graph, so that $\widehat\kappa=N_\ast/(\text{degree}\cdot\text{distance})$. The cardinalities of these sets are as follows:
\begin{enumerate}[(a)]
        \item $d_G(x_1,x_2)\geq 2$:
        $$|\Gamma_{(x_1,y_1)}^i(x_2,y_2)|=|\Gamma_{x_1}^i(x_2)|\cdot|V_H|\quad \forall i\in\{g,h,-1,0,1\},$$
        $$|\Gamma_{(x_1,y_1)}^R(x_2,y_2)|=|\Gamma_{x_1}^R(x_2)|\cdot|V_H|+n.$$
        Hence $N^{G\circ H}_\ast=|V_H|\,N^G_\ast=|V_H|\,d_G\,D\,\widehat\kappa^G(x_1,x_2)$, which gives \eqref{eq:lex-a}.

        \item $d_G(x_1,x_2)=1$:
        \begin{enumerate}[(b1)]
        \item if $|V_H|>n+1$:
        $$|\Gamma_{(x_1,y_1)}^g(x_2,y_2)|=1,$$
        $$|\Gamma_{(x_1,y_1)}^R(x_2,y_2)|=|\Gamma_{(x_1,y_1)}^1(x_2,y_2)|=|\Gamma_{(x_1,y_1)}^h(x_2,y_2)|=0,$$
        $$|\Gamma_{(x_1,y_1)}^{-1}(x_2,y_2)|=2n+|\Gamma_{x_1}^{-1}(x_2)|\cdot|V_H|,$$
        $$|\Gamma_{(x_1,y_1)}^0(x_2,y_2)|=|\Gamma_{x_1}^0(x_2)|\cdot|V_H|+|V_H|-n-1.$$
        Hence $N^{G\circ H}_\ast=2+2n+|V_H|\,|\Gamma^{-1}_{x_1}(x_2)|$. Since $\Gamma^1$ and $\Gamma^h$ are empty on both sides at $(x_1,x_2)$, by (L2), or by the first alternative in part (b) of Theorem~\ref{thm:lex-curv}, together with tameness, we have $N^G_\ast=2+|\Gamma^{-1}_{x_1}(x_2)|=d_G\,\widehat\kappa^G(x_1,x_2)$; therefore $N^{G\circ H}_\ast=d_G|V_H|\widehat\kappa^G(x_1,x_2)+2(n+1-|V_H|)$.
        \item if $H=K_{n+1}$:
        $$|\Gamma_{(x_1,y_1)}^g(x_2,y_2)|=1,\quad |\Gamma_{(x_1,y_1)}^R(x_2,y_2)|=0,$$
        $$|\Gamma_{(x_1,y_1)}^{-1}(x_2,y_2)|=2n+|\Gamma_{x_1}^{-1}(x_2)|\cdot|V_H|,$$
        $$|\Gamma_{(x_1,y_1)}^i(x_2,y_2)|=|\Gamma_{x_1}^i(x_2)|\cdot|V_H|\quad \forall i\in\{0,1,h\}.$$
        Hence $N^{G\circ H}_\ast=2+2n+|V_H|\bigl(|\Gamma^{-1}_{x_1}(x_2)|-2|\Gamma^h_{x_1}(x_2)|-|\Gamma^1_{x_1}(x_2)|\bigr)=|V_H|\,N^G_\ast$, since $|V_H|=n+1$; this is again $d_G|V_H|\widehat\kappa^G(x_1,x_2)+2(n+1-|V_H|)$.
        \end{enumerate}
        In both cases we obtain \eqref{eq:lex-b}.

        \item $x_1=x_2$, $y_1\in V_{H_j}$, $y_2\in V_{H_k}$, with $j\neq k$:
        $$|\Gamma_{(x_1,y_1)}^g(x_2,y_2)|=d_G\cdot|V_H|,\qquad |\Gamma_{(x_1,y_1)}^R(x_2,y_2)|=n,$$
        $$|\Gamma_{(x_1,y_1)}^i(x_2,y_2)|=0\quad \forall i\in\{h,-1,0,1\}.$$
        Hence $\widehat\kappa^{G\circ H}=\frac{2d_G|V_H|}{2N}$, which is \eqref{eq:lex-c} with $\kappa^H_{\mathrm{LLY}}(y_1,y_2)=0$.

        \item $x_1=x_2$, $d_H(y_1,y_2)=1$:
        $$|\Gamma_{(x_1,y_1)}^g(x_2,y_2)|=1, \quad |\Gamma_{(x_1,y_1)}^R(x_2,y_2)|=0, \quad |\Gamma_{(x_1,y_1)}^h(x_2,y_2)|=0,$$
        $$|\Gamma_{(x_1,y_1)}^{-1}(x_2,y_2)|=|\Gamma_{y_1}^{-1}(y_2)|+d_G\cdot|V_H|,$$
        $$|\Gamma_{(x_1,y_1)}^i(x_2,y_2)|=|\Gamma_{y_1}^i(y_2)|\quad \forall i\in\{0,1\}.$$
        Hence $N^{G\circ H}_\ast=N^H_\ast+d_G|V_H|=n\,\widehat\kappa^H(y_1,y_2)+d_G|V_H|$, which gives \eqref{eq:lex-c}.

        \item $x_1=x_2$, $d_H(y_1,y_2)=2$:
        $$|\Gamma_{(x_1,y_1)}^g(x_2,y_2)|=|\Gamma_{y_1}^g(y_2)|+d_G\cdot |V_H|,\qquad |\Gamma_{(x_1,y_1)}^+(x_2,y_2)|=0,$$
        $$|\Gamma_{(x_1,y_1)}^i(x_2,y_2)|=|\Gamma_{y_1}^i(y_2)|\quad \forall i\in\{-1,R\},$$
        and similarly on the other side. Hence $N^{G\circ H}_\ast=N^H_\ast+2d_G|V_H|=2n\,\widehat\kappa^H(y_1,y_2)+2d_G|V_H|$, and dividing by $2N$ gives \eqref{eq:lex-c}.
\end{enumerate}
We now prove Theorem~\ref{thm:lex-curv}. For \eqref{eq:lex-b} and \eqref{eq:lex-c} (under the standing assumption that the graphs $H_j$ are $n$-tame; the general case of \eqref{eq:lex-c} is treated at the end of the proof), the computations above only use that $G$ is tame at $(x_1,x_2)$ in the case of \eqref{eq:lex-b}, and nothing about $G$ in the case of \eqref{eq:lex-c}. The corresponding pairs of $G\circ H$ are strongly tame: in Case 2.1 because $\Gamma^R=\Gamma^h=\emptyset$ on both sides, in Case 2.2 by the covering argument given there (which uses that $G$ is strongly tame at $(x_1,x_2)$), and in Cases 3--5 as shown above. Likewise, the pairs of vertices in the same component of $H$ are strongly tame (Cases 4 and 5). Finally, under the first alternative in part (b) of Theorem~\ref{thm:lex-curv}, the pair $(x_1,x_2)$ is strongly tame in $G$ by Remark~\ref{rem:covering}(c), because $\Gamma^R=\emptyset$ for adjacent vertices and $\Gamma^h_{x_1}(x_2)$ and $\Gamma^h_{x_2}(x_1)$ have the same cardinality (for adjacent vertices of equal degree, $|\Gamma^+|$ is the same on both sides, and $|\Gamma^0|$ and $|\Gamma^1|$ are by tameness); in particular, if $H=K_{n+1}$, the argument of Case 2.2 applies. Hence $\kappa_{\mathrm{LLY}}=\widehat\kappa$ for all these pairs by Corollary~\ref{cor:tame-curvature}, and \eqref{eq:lex-b} and \eqref{eq:lex-c} follow from the computations of the layer curvatures above.

It remains to prove \eqref{eq:lex-a} for an arbitrary graph $G$ with $d_{x_1}=d_{x_2}$ and an arbitrary $n$-regular graph $H$, for which we use Theorem~\ref{thm:savings} directly. Let $D:=d_G(x_1,x_2)\geq2$, $X:=(x_1,y_1)$ and $Y:=(x_2,y_2)$, so that $d_X=d_Y=N$ and all capacities equal $1/N$. By the metric argument, for $a=(a',h)$ and $b=(b',h')$ with $a'\in\Gamma(x_1)$, $b'\in\Gamma(x_2)$ and $a'\neq b'$, we have $d(a,b)=d_G(a',b')$, $d(a,Y)=d_G(a',x_2)$ and $d(X,b)=d_G(x_1,b')$, hence $S_{X,Y}(a,b)=S_{x_1,x_2}(a',b')$; if $a'=b'$, then $a'$ is a common neighbour of $x_1$ and $x_2$, so it lies in $\Gamma^g$ and $S_{X,Y}(a,b)\leq0$ by Lemma~\ref{lem:savings}. A vertex $(x_1,y'')$ with $y''\in\Gamma(y_1)$ is at distance $D$ from $Y$, at distance $d_G(x_1,b')=d(X,b)$ from every $b=(b',h')$ as above, and at distance $D$ from every vertex $(x_2,\tilde y)$ with $\tilde y\in\Gamma(y_2)$; hence all its savings vanish, and the same holds for the vertices of $\{x_2\}\times\Gamma(y_2)$. Therefore, up to isolated vertices, $\mathcal S(X,Y)$ is obtained from $\mathcal S(x_1,x_2)$ by replacing every vertex by $|V_H|$ copies, all copies of an edge carrying the same weight. Summing a fractional matching of $\mathcal S(X,Y)$ over the copies gives a fractional matching of $\mathcal S(x_1,x_2)$ with capacities $|V_H|/N$, and conversely a fractional matching of $\mathcal S(x_1,x_2)$ with these capacities can be spread uniformly over the copies; by homogeneity, $\mathfrak M(X,Y)=\frac{d_G|V_H|}{N}\mathfrak M(x_1,x_2)$. Similarly, a vertex $(a',h)$ lies in $\Gamma^g_Y(X)$, $\Gamma^*_Y(X)$ or $\Gamma^+_Y(X)$ according as $a'$ lies in $\Gamma^g_{x_2}(x_1)$, $\Gamma^*_{x_2}(x_1)$ or $\Gamma^+_{x_2}(x_1)$, and the vertices of $\{x_1\}\times\Gamma(y_1)$ and $\{x_2\}\times\Gamma(y_2)$ lie in $\Gamma^*_Y(X)$ and $\Gamma^*_X(Y)$, respectively, so that the radial term at $(X,Y)$ is $\frac{d_G|V_H|}{N}$ times the radial term at $(x_1,x_2)$. Theorem~\ref{thm:savings} now yields \eqref{eq:lex-a}.

Finally, we prove \eqref{eq:lex-c} for an arbitrary (connected) graph $G$ with at least one edge and an arbitrary finite disjoint union $H=\bigsqcup_j H_j$ of $n$-regular graphs of diameter at most $2$, again using Theorem~\ref{thm:savings} directly; we may assume $n\geq1$, since for $n=0$ only the case of different components below occurs. Let $x:=x_1=x_2$, $X:=(x,y_1)$, $Y:=(x,y_2)$, so that $d_X=d_Y=N$, and let $Q:=\Gamma(x)\times V_H$, which is contained in both $\Gamma(X)$ and $\Gamma(Y)$; we call $\{x\}\times\Gamma(y_1)$ and $\{x\}\times\Gamma(y_2)$ the $H$-parts. By Lemma~\ref{lem:lex-dist} and $\operatorname{diam}(H_j)\leq2$, two vertices of $\{x\}\times V_{H_j}$ are at the same distance in $G\circ H$ as in $H_j$, and two vertices of $\{x\}\times V_H$ in different components are at distance $2$.
If $y_1$ and $y_2$ lie in different components, then $D=2$, $Q\subseteq\Gamma^g$ on both sides, and the vertices of the $H$-parts lie in $\Gamma^*_Y(X)$ and $\Gamma^*_X(Y)$ and are at distance $2$ from each other, so all savings vanish and Theorem~\ref{thm:savings} gives $\kappa_{\mathrm{LLY}}^{G\circ H}(X,Y)=\frac{2d_G|V_H|}{2N}$, which is \eqref{eq:lex-c} with $\kappa^H_{\mathrm{LLY}}(y_1,y_2)=0$.
If $d_H(y_1,y_2)=2$, then again $D=2$ and $Q\subseteq\Gamma^g$ on both sides, so that the vertices of $Q$ have no positive savings (Lemma~\ref{lem:savings}); moreover, a vertex $(x,y')$ of an $H$-part lies in $\Gamma^g$, $\Gamma^*$ or $\Gamma^+$ according as $y'$ lies in $\Gamma^g$, $\Gamma^*$ or $\Gamma^+$ for the pair $(y_1,y_2)$ in $H$, and the savings between the two $H$-parts coincide with the savings in $H$, since all distances involved coincide with distances in $H$. Hence, up to isolated vertices, $\mathcal S(X,Y)$ is a copy of $\mathcal S(y_1,y_2)$, so that $\mathfrak M(X,Y)=\frac nN\mathfrak M(y_1,y_2)$ by homogeneity, and the radial term at $(X,Y)$ equals $\frac{2d_G|V_H|}{N}$ plus $\frac nN$ times the radial term at $(y_1,y_2)$. Theorem~\ref{thm:savings} gives $2N\kappa_{\mathrm{LLY}}^{G\circ H}(X,Y)=2d_G|V_H|+2n\kappa^H_{\mathrm{LLY}}(y_1,y_2)$.
If $y_1\sim y_2$, then $D=1$, the vertices $(x,y_2)\in\Gamma(X)$ and $(x,y_1)\in\Gamma(Y)$ are the only elements of $\Gamma^g_Y(X)$ and $\Gamma^g_X(Y)$, the vertices of $Q$ are common neighbours of $X$ and $Y$, so that they lie in $\Gamma^*_Y(X)$ and in $\Gamma^*_X(Y)$, and a vertex $(x,y')$ of an $H$-part lies in $\Gamma^g$, $\Gamma^*$ or $\Gamma^+$ according as $y'$ lies in $\Gamma^g$, $\Gamma^*$ or $\Gamma^+$ for the pair $(y_1,y_2)$ in $H$; as before, the savings between the two $H$-parts coincide with those of $H$. A vertex of $Q$ has saving $1$ with its own copy on the other side, saving at most $0$ with every other vertex of $Q$ and with every vertex of the opposite $H$-part lying in $\Gamma^g$ or $\Gamma^*$, and saving $1$ with every vertex of the opposite $H$-part lying in $\Gamma^+$ (these are mixed pairs). Let $P_1:=\Gamma^+_Y(X)$ and $P_2:=\Gamma^+_X(Y)$; their vertices belong to the $H$-parts. The identity matching of $Q$ together with an optimal integer matching of $\mathcal S(y_1,y_2)$ (Remark~\ref{rem:savings}(b)) shows that $N\mathfrak M(X,Y)\geq|Q|+n\mathfrak M(y_1,y_2)$. Conversely, let $(p,q)$ be an integer optimal dual solution for $\mathcal S(y_1,y_2)$, of value $n\mathfrak M(y_1,y_2)$. Two vertices $u\in P_1$ and $w\in P_2$ are distinct and at distance $1$ or $2$ in $H$, so that their saving in $H$ equals $2$ or $1$; hence $p_u+q_w\geq1$ for all $(u,w)\in P_1\times P_2$, and therefore $p\geq1$ on all of $P_1$ or $q\geq1$ on all of $P_2$. In the first case we extend $(p,q)$ by $p=1$ on the copy of $Q$ in $\Gamma(X)$ and $q=0$ on the copy of $Q$ in $\Gamma(Y)$, and in the second case by $p=0$ and $q=1$, respectively. In both cases all constraints of the dual programme of $\mathcal S(X,Y)$ are satisfied, and the value is $|Q|+n\mathfrak M(y_1,y_2)$, so that $N\mathfrak M(X,Y)=|Q|+n\mathfrak M(y_1,y_2)$. Since the radial term at $(X,Y)$ is $\frac nN$ times the radial term at $(y_1,y_2)$ and $|Q|=d_G|V_H|$, Theorem~\ref{thm:savings} gives $N\kappa_{\mathrm{LLY}}^{G\circ H}(X,Y)=n\kappa^H_{\mathrm{LLY}}(y_1,y_2)+d_G|V_H|$.
\end{proof}

\paragraph{Necessity of conditions (L1) or (L2).} In the notation of Case~2 of the proof, assume that $|V_H|>n+1$. As shown there, every vertex $(v,h)$ with $v\in\Gamma^+_{x_1}(x_2)$ has a witness in $A'$, so that all of $\Gamma^+_{x_1}(x_2)\times V_H$ is absorbed into $\Gamma^0_{(x_1,y_1)}(x_2,y_2)$, whatever the layer of $v$ in $G$. Symmetrically, $\Gamma^+_{x_2}(x_1)\times V_H\subseteq\Gamma^0_{(x_2,y_2)}(x_1,y_1)$. Now let $U:=\Gamma^1_{x_2}(x_1)\cup\Gamma^h_{x_2}(x_1)$. A vertex $u\in U$ has no neighbour in $\Gamma^+_{x_1}(x_2)$, so in $B^0((x_1,y_1),(x_2,y_2))$ the vertices of $U\times V_H$ are only adjacent to the vertices of $A$. Hall's condition for $U\times V_H$ requires $|U|\cdot|V_H|\leq|A|=|V_H|-n-1$, which forces $U=\emptyset$, and this is (L2). If instead $H=K_{n+1}$, the sets $A$ and $A'$ are empty, no absorption takes place, and the layers of $G$ are simply inherited, which is why (L1) suffices.

\printbibliography

\end{document}